\documentclass[a4paper]{article}

\usepackage{amsfonts}
\usepackage{amsmath}
\usepackage{amssymb}
\usepackage{amsthm}
\usepackage{enumitem}
\usepackage{geometry}
\usepackage{float}
\usepackage{pdflscape}
\usepackage{setspace}
\usepackage{tikz-cd}
\usetikzlibrary{arrows.meta}
\usepackage[hidelinks]{hyperref}

\theoremstyle{definition}
\newtheorem{dfn}{Definition}[section]

\theoremstyle{plain}
\newtheorem{lem}[dfn]{Lemma}
\newtheorem{prop}[dfn]{Proposition}
\newtheorem{thm}[dfn]{Theorem}
\newtheorem{cor}[dfn]{Corollary}
\newtheorem*{thm*}{Theorem}

\theoremstyle{remark}
\newtheorem{rem}[dfn]{Remark}

\numberwithin{equation}{section}

\newcommand{\vct}[1]{%
  \begin{smallmatrix}#1\end{smallmatrix}%
}

\newcommand{\mobj}[2]{%
  \left[
    #1
    \!\rightarrow\!
    #2
  \right]%
}

\newcommand{\mobjj}[3]{%
  \left[
    \vct{#1}
    \!\rightarrow\!
    \vct{#2}
    \!\rightarrow\!
    \vct{#3}
  \right]%
}

\title{
    Extended Stable Categories:\\
    An Application to Indecomposable-Finiteness of\\
    Extended Module Categories of Selfinjective Algebras
}
\author{Naoya Hiramae}
\date{}

\begin{document}

\maketitle

\renewcommand{\thefootnote}{\fnsymbol{footnote}}
\footnote[0]{\emph{Address.} \textsc{Department of Science Communication, Tokyo University of Science}\\
\hspace*{18mm}\textsc{1-3, Kagurazaka, Shinjuku-ku, Tokyo, 162-8601, Japan}}
\footnote[0]{\emph{E-mail address.} \texttt{hiramae@rs.tus.ac.jp}}
\renewcommand{\thefootnote}{\arabic{footnote}}

\begin{abstract}
We study extended stable categories of Frobenius abelian categories, which generalize the ordinary stable category, and apply them to the representation theory of selfinjective algebras. We realize them as stable quotients of extended module categories with relative Frobenius extriangulated structures, and show that their triangle equivalence classes depend only on the number of degrees in which cohomology is allowed to be nonzero. We establish a semiorthogonal decomposition of them into copies of the ordinary stable category and lift tilting objects of ordinary stable categories to ones of extended stable categories. In particular, we obtain an extended version of Happel's equivalence for repetitive algebras. We also develop extriangulated covering methods that preserve Auslander--Reiten components and apply them to push-down functors. As an application, for each integer $m\geq2$, we classify the finite-dimensional selfinjective algebras over an algebraically closed field whose $m$-extended module categories have finitely many isoclasses of indecomposable objects.
\end{abstract}

\tableofcontents

\section{Introduction}

An extended module category is an intermediate framework between the module category and the bounded derived category. For a positive integer $m$ and a finite-dimensional algebra $\Lambda$, the $m$-extended module category is the full subcategory of the bounded derived category $D^b(\mathrm{mod}\,\Lambda)$ defined by
$$D^{[-m+1,0]}(\mathrm{mod}\,\Lambda)=\{X\in D^b(\mathrm{mod}\,\Lambda)\mid H^i(X)=0\text{ for all }i\notin[-m+1,0]\}.$$
The $1$-extended module category is precisely the ordinary module category $\mathrm{mod}\,\Lambda$, and every bounded complex belongs, after a shift, to an $m$-extended module category for some $m$. The $m$-extended module category is an extension-closed full subcategory of $D^b(\mathrm{mod}\,\Lambda)$ and hence carries a natural extriangulated structure. It has been studied in connection with silting theory, torsion pairs and Auslander--Reiten theory (see \cite{G,Z,MP}). The key feature of the $m$-extended module category is that it admits almost split conflations that can be computed explicitly (see \cite[Definition 3.7 and Theorem 3.12]{Z} and \cite[Corollary 1.3 and Section 4]{MP}). This allows us to develop Auslander--Reiten theory in the $m$-extended module category. This contrasts with the bounded derived category of a finite-dimensional algebra of infinite global dimension, which does not admit almost split triangles in general (see \cite[Introduction]{HKR}, for example).\\
\indent The stable module category of a selfinjective algebra is a triangulated category obtained by factoring out projective modules. Its triangulated structure provides a way to study modules through syzygies, extensions and Auslander--Reiten theory. In this paper, we study a triangulated quotient of an extended module category when the underlying abelian category is Frobenius. We expect that this triangulated structure helps clarify the properties of the $m$-extended module category. Our construction is based on the stable derived category introduced by Wheeler \cite{W1,W2} and studied further by Beligiannis \cite{B}. For a Frobenius abelian category $\mathcal{A}$, we consider the relative Frobenius extriangulated structure on its bounded derived category $D^b(\mathcal{A})$ consisting of triangles that induce short exact sequences in every cohomological degree. Its projective-injective objects are precisely the cohomology-projective complexes, namely those whose cohomologies are all projective. The resulting stable quotient is the stable derived category $\underline{D}^b(\mathcal{A})$. For a nonempty finite subset $\mathcal{S}\subset\mathbb{Z}$, this construction restricts to the extension-closed full subcategory
$$D^{\mathcal{S}}(\mathcal{A}):=\{X\in D^b(\mathcal{A})\mid H^i(X)=0\text{ for all }i\notin\mathcal{S}\},$$
and gives a triangulated category $\underline{D}^{\mathcal{S}}(\mathcal{A})$. In particular, we call $\underline{D}^{[-m+1,0]}(\mathcal{A})$ the \emph{$m$-extended stable category} of $\mathcal{A}$. For $m=1$, it is the ordinary stable category $\underline{\mathcal{A}}$.\\
\indent In Section 2, we describe the structure of the extended stable category. First, we show that the triangle equivalence class of $\underline{D}^\mathcal{S}(\mathcal{A})$ depends only on the cardinality of $\mathcal{S}$.

\begin{thm}[Theorem \ref{thm:extstequiv}]\label{thm:introextstequiv}
Let $\mathcal{A}$ be a Frobenius abelian category and $\mathcal{S},\mathcal{S}'\subset\mathbb{Z}$ nonempty finite subsets of the same cardinality. Then there exists a triangle equivalence
$$\underline{D}^{\mathcal{S}}(\mathcal{A})\simeq\underline{D}^{\mathcal{S}'}(\mathcal{A}).$$
\end{thm}

\noindent Moreover, if $\mathcal{S}=\{a_1<\cdots<a_m\}$, there exists a semiorthogonal decomposition
$$\underline{D}^{\mathcal{S}}(\mathcal{A})
=\underline{\mathcal{A}}[-a_1]*\cdots*\underline{\mathcal{A}}[-a_m]$$
(Proposition \ref{prop:sod}). Thus, an extended stable category is assembled from finitely many copies of the ordinary stable category $\underline{\mathcal{A}}$. When $\underline{\mathcal{A}}$ has a tilting object, we can describe the structure of $\underline{D}^{\mathcal{S}}(\mathcal{A})$ explicitly.

\begin{thm}[Theorem \ref{thm:main}]
Let $\mathcal{A}$ be a Frobenius abelian category, $\mathcal{S}\subset\mathbb{Z}$ a nonempty finite subset of cardinality $m$, and suppose that $\underline{\mathcal{A}}$ has a tilting object $T$. Then there exists a triangle equivalence
$$\bigl(\underline{D}^{\mathcal{S}}(\mathcal{A})\bigr)^\natural
\simeq K^b(\mathrm{proj}\,U_m(\mathrm{End}_{\underline{\mathcal{A}}}(T))),$$
where $(-)^\natural$ denotes idempotent completion and $U_m(\mathrm{End}_{\underline{\mathcal{A}}}(T))$ is the $m\times m$ upper triangular matrix algebra over $\mathrm{End}_{\underline{\mathcal{A}}}(T)$.
\end{thm}

\noindent For a finite-dimensional algebra $B$ of finite global dimension, Happel's equivalence for its repetitive algebra $\widehat B$ gives the required tilting object. Hence, we obtain the following extended version of Happel's equivalence.

\begin{cor}[Corollary \ref{cor:extendedHappel}]\label{cor:introextendedHappel}
Let $k$ be a field, $B$ a finite-dimensional $k$-algebra of finite global dimension, and $\mathcal{S}\subset\mathbb{Z}$ a nonempty finite subset of cardinality $m$. Then there exists a triangle equivalence
$$\underline{D}^{\mathcal{S}}(\mathrm{mod}\,\widehat B)
\simeq D^b(\mathrm{mod}(B\otimes_k k\vec A_m)),$$
where $\vec A_m$ is an equioriented quiver of type $A_m$.
\end{cor}

\noindent We also show that an ideal quotient of the 2-extended module category of $\mathcal{A}$ is equivalent to the module category of $\underline{\mathcal{A}}$.

\begin{thm}[Theorem \ref{thm:twoextendedfunctorcategory}]\label{thm:introtwoextended}
Let $\mathcal A$ be a Frobenius abelian category with skeletally small stable category. Let $\mathcal A[1]\oplus\mathcal A$ denote the full subcategory of $D^{[-1,0]}(\mathcal A)$ consisting of objects $A[1]\oplus B$ with $A,B\in\mathcal A$. Then there exists an equivalence
$$D^{[-1,0]}(\mathcal A)/[\mathcal A[1]\oplus\mathcal A]
\simeq\mathrm{mod}\,\underline{\mathcal A},$$
where $\mathrm{mod}\,\underline{\mathcal A}$ is the category of finitely presented contravariant functors from $\underline{\mathcal A}$ to the category of abelian groups.
\end{thm}

\noindent For representation-finite selfinjective algebras, Theorem \ref{thm:introtwoextended} relates indecomposable-finiteness of the $2$-extended module category to representation-finiteness of the stable Auslander algebra.\\
\indent The remaining part of the paper is devoted to determining when the $m$-extended module category of a finite-dimensional selfinjective algebra $\Lambda$ over an algebraically closed field is indecomposable-finite. Since derived equivalent selfinjective algebras have equivalent $m$-extended stable categories (Proposition \ref{prop:dereq}) and since indecomposable-finiteness of the $m$-extended module category is equivalent to that of the $m$-extended stable category, indecomposable-finiteness of $m$-extended module categories is invariant under derived equivalence. Thus, it suffices to consider representatives of derived equivalence classes. By decomposing into blocks and excluding the semisimple case, we may also assume that $\Lambda$ is connected and non-semisimple. For $m=1$, this is ordinary representation-finiteness; the classification of representation-finite selfinjective algebras up to derived equivalence was obtained by Asashiba \cite{A1}. For $m=2$, Theorem \ref{thm:introtwoextended} reduces the problem to representation-finiteness of stable Auslander algebras. Using \cite[Theorem 7.8]{HM} and treating the nonstandard case separately, we show that $D^{[-1,0]}(\mathrm{mod}\,\Lambda)$ is indecomposable-finite if and only if $\Lambda$ is representation-finite and the tree type of its stable Auslander--Reiten quiver is $A_1,A_2,A_3$ or $A_4$ (Proposition \ref{prop:2extfinite}).\\
\indent For $m\geq3$, it therefore suffices to consider these four tree types. By \cite{A1}, such an algebra is derived equivalent to an orbit algebra $\widehat{kQ}/\langle\phi\rangle$, where $Q$ is a quiver of type $A_n$ with $1\leq n\leq4$ and $\phi$ is an admissible automorphism of the repetitive algebra $\widehat{kQ}$. We may thus replace $\Lambda$ by this orbit algebra. To study the orbit algebra $\widehat{kQ}/\langle\phi\rangle$, we use the $m$-extended stable category of $\widehat{kQ}$, whose structure is described by Corollary \ref{cor:introextendedHappel}. More precisely, we have a triangle equivalence
$$\underline{D}^{[-m+1,0]}(\mathrm{mod}\,\widehat{kQ})\simeq D^b(\mathrm{mod}\,R_{n,m}),\qquad R_{n,m}:=k\vec A_n\otimes_k k\vec A_m.$$
We can therefore study the $m$-extended stable category $\underline{D}^{[-m+1,0]}(\mathrm{mod}\,\widehat{kQ})$ through the representation theory of $R_{n,m}$. We then use the push-down functors
$$p_*:D^{[-m+1,0]}(\mathrm{mod}\,\widehat{kQ})\longrightarrow D^{[-m+1,0]}(\mathrm{mod}(\widehat{kQ}/\langle\phi\rangle)),$$
$$\underline{p_*}:\underline{D}^{[-m+1,0]}(\mathrm{mod}\,\widehat{kQ})\longrightarrow \underline{D}^{[-m+1,0]}(\mathrm{mod}(\widehat{kQ}/\langle\phi\rangle))$$
to transfer the finiteness and infiniteness criteria to the $m$-extended module category of $\widehat{kQ}/\langle\phi\rangle$.\\
\indent The precovering results needed for this passage are developed in Sections 3 and 4. In Section 3, we study exact functors between extriangulated categories that are $G$-precoverings. Bautista and Liu \cite[Theorem 4.7]{BL} show that Galois $G$-coverings preserve Auslander--Reiten components. However, the definition of a Galois $G$-covering requires density, which is too strong an assumption in our setting. We therefore give a criterion for exact and $G$-precovering functors to preserve Auslander--Reiten components, replacing the density assumption with preservation of indecomposable objects, Auslander--Reiten translations, sink morphisms at projectives and source morphisms at injectives.

\begin{thm}[Theorem \ref{thm:imageARcomponent}]\label{thm:introimageARcomponent}
    Assume that $\mathcal{C}$ and $\mathcal{D}$ are Krull-Schmidt extriangulated categories with almost split extensions and that $\mathcal{D}$ is Hom-finite. Denote the Auslander--Reiten translations of $\mathcal{C}$ and $\mathcal{D}$ by $\tau_\mathcal{C}$ and $\tau_\mathcal{D}$, respectively. Let $G$ be a torsion-free group acting on $\mathcal{C}$ by automorphisms and let $F:\mathcal{C}\to\mathcal{D}$ be an exact and $G$-precovering functor. Assume the following conditions:
    \begin{enumerate}
        \item $F$ preserves indecomposable objects.
        \item For every indecomposable non-projective object $C\in\mathcal{C}$, $F(\tau_{\mathcal{C}}C)\cong\tau_{\mathcal{D}}(FC)$.
        \item For every indecomposable projective object $P\in\mathcal{C}$, there exists a sink morphism $v:E\rightarrow P$, and $F(v)$ is a sink morphism in $\mathcal{D}$.
        \item For every indecomposable injective object $I\in\mathcal{C}$, there exists a source morphism $u:I\rightarrow E$, and $F(u)$ is a source morphism in $\mathcal{D}$.
    \end{enumerate}
    Then, $F$ preserves the Auslander--Reiten components.
\end{thm}

In Section 4, we show that the push-down functors $p_*$ and $\underline{p_*}$ are exact and $G$-precovering functors (Theorem \ref{thm:extendedpushdown}). Moreover, they satisfy the assumptions in Theorem \ref{thm:introimageARcomponent}, and hence preserve Auslander--Reiten components (Propositions \ref{prop:pushdownARcomponents} and \ref{prop:stablepushdownARcomponents}). By applying this result, we obtain the following criterion for indecomposable-finiteness of $D^{[-m+1,0]}(\mathrm{mod}\,\widehat{kQ}/\langle\phi\rangle)$.

\begin{prop}[Proposition \ref{prop:Dynkinpushdowndense}]\label{prop:introDynkinpushdowndense}
    Assume that $\underline{D}^{[-m+1,0]}(\mathrm{mod}\,\widehat{kQ})$ is triangle equivalent to the bounded derived category of a path algebra of Dynkin type. Then the push-down functor $p_*$ is dense and $D^{[-m+1,0]}(\mathrm{mod}\,\widehat{kQ}/\langle\phi\rangle)$ is indecomposable-finite.
\end{prop}

\noindent We also establish a criterion for indecomposable-infiniteness of extended module categories $D^{[-m+1,0]}(\mathrm{mod}\,\widehat{kQ}/\langle\phi\rangle)$.

\begin{prop}[Proposition \ref{prop:pushdowninfinite}]\label{prop:intropushdowninfinite}
    Assume that $\underline{D}^{[-m+1,0]}(\mathrm{mod}\,\widehat{kQ})$ is triangle equivalent to the bounded derived category of a representation-infinite finite-dimensional algebra. Then $D^{[-m+1,0]}(\mathrm{mod}\,\widehat{kQ}/\langle\phi\rangle)$ is indecomposable-infinite.
\end{prop}

\indent By Propositions \ref{prop:introDynkinpushdowndense} and \ref{prop:intropushdowninfinite}, we can determine the indecomposable-finiteness of the $m$-extended module category $D^{[-m+1,0]}(\mathrm{mod}\,\widehat{kQ}/\langle\phi\rangle)$ from the derived equivalence class of $R_{n,m}$, which is discussed in Section 5. We obtain the following classification result.

\begin{thm}[= Theorem \ref{thm:classification}]\label{thm:introclassification}
Let $\Lambda$ be a finite-dimensional connected non-semisimple selfinjective algebra over an algebraically closed field, and let $m\geq2$. Then $D^{[-m+1,0]}(\mathrm{mod}\,\Lambda)$ is indecomposable-finite if and only if $\Lambda$ is representation-finite and its stable Auslander--Reiten quiver has one of the following tree types:
\begin{center}
\begin{tabular}{c|c}
$m$ & Tree type \\ \hline
$2$ & $A_1,A_2,A_3,A_4$ \\
$3,4$ & $A_1,A_2$ \\
$m\geq5$ & $A_1$
\end{tabular}
\end{center}
\end{thm}

\noindent At the end of Section 5, we present examples of Auslander--Reiten quivers of extended module categories of repetitive algebras.

\medskip
\noindent\textbf{Notation.} Unless explicitly stated otherwise, $k$ is a commutative ring, all categories and functors are $k$-linear, and all subcategories are full. All modules are right modules. For a finite-dimensional algebra $\Lambda$, $\mathrm{mod}\,\Lambda$ denotes the category of finite-dimensional $\Lambda$-modules. For a category $\mathcal X$ and objects $X,Y\in\mathcal X$, we denote by $\mathcal X(X,Y)$ the $k$-module of morphisms from $X$ to $Y$. For an additive category $\mathcal X$ and an additive subcategory $\mathcal U\subseteq\mathcal X$, $[\mathcal U]$ denotes the ideal of morphisms factoring through objects of $\mathcal U$, and $\mathcal{X}/[\mathcal{U}]$ denotes the ideal quotient. For a Krull--Schmidt category $\mathcal X$, $\mathrm{ind}\,\mathcal X$ denotes a set of representatives of its indecomposable isoclasses, identified with the corresponding set of isoclasses when taking group orbits. We also use $\mathrm{ind}\,\mathcal X$ to denote the full subcategory consisting of all indecomposable objects of $\mathcal X$. We call $\mathcal{X}$ indecomposable-finite if $\#\mathrm{ind}\,\mathcal{X}<\infty$. We call $\mathcal X$ Hom-finite if $\mathcal X(X,Y)$ is finitely generated as a $k$-module for all $X,Y\in\mathcal X$.\\
\indent All complexes are cochain complexes and written as
$$X=(X^i,d^i)_{i\in\mathbb{Z}}=(\cdots\xrightarrow{d^{i-1}}X^i\xrightarrow{d^i} X^{i+1}\xrightarrow{d^{i+1}}\cdots).$$
For an additive category $\mathcal X$, we write $C(\mathcal X)$ and $K(\mathcal X)$ for its category of complexes and its homotopy category, and $C^b(\mathcal X)$ and $K^b(\mathcal X)$ for their respective subcategories of bounded complexes. For an abelian category $\mathcal A$, $D(\mathcal A)$ denotes its derived category and $D^b(\mathcal A)$ the subcategory of objects with bounded cohomology. The symbol $[1]$ denotes the shift functor on $C(\mathcal{X}),K(\mathcal{X})$ and $D(\mathcal{A})$. For integers $a\leq b$, $[a,b]$ denotes the integer interval $\{a,a+1,\ldots,b\}$. For a triangulated category $\mathcal{T}$ and its subcategories $\mathcal U$ and $\mathcal V$, we denote by $\mathcal U*\mathcal V$ the subcategory of objects $X$ admitting a triangle $U\to X\to V\to\Sigma U$ with $U\in\mathcal U$ and $V\in\mathcal V$, where $\Sigma$ is its suspension.

\medskip
\noindent\textbf{Use of AI.} During the preparation of this paper, the author used ChatGPT 6 Astra to assist with drafting and revising text, checking mathematical arguments, and searching for references. The author takes full responsibility for the statements and proofs in the paper.

\section{Stable derived categories and extended stable categories}

\noindent The (bounded) \emph{stable derived category} of a finite-dimensional selfinjective algebra was introduced in \cite{W1}, and it was shown to carry a triangulated structure in \cite{W2}. Moreover, it was proved in \cite{W1} that derived equivalent finite-dimensional selfinjective algebras have equivalent bounded stable derived categories. Later, it was shown by a simpler argument that these results also hold for selfinjective Artin algebras in \cite{B}.\\
\indent In this section, we first define the (unbounded) stable derived category of a Frobenius abelian category, i.e., an abelian category with enough projectives and enough injectives, where the classes of projectives and injectives coincide. Then, by looking at some triangulated subcategories of the stable derived category, we obtain the \emph{$m$-extended stable categories} for a positive integer $m$, which generalize the ordinary stable categories ($=$ 1-extended stable categories). Further, we will show that any tilting object in the stable categories can be lifted to one in the extended stable categories.\\
\indent Throughout this section, let $\mathcal{A}$ be a Frobenius abelian category and denote by $\mathcal{P}$ the subcategory of $\mathcal{A}$ consisting of projectives, by $\underline{\mathcal{A}}$ the stable category $\mathcal{A}/[\mathcal{P}]$ of $\mathcal{A}$, and by $\Omega:\underline{\mathcal{A}}\rightarrow\underline{\mathcal{A}}$ the syzygy functor. Note that the stable category $\underline{\mathcal{A}}$ is a triangulated category with the suspension functor $\Omega^{-1}$.

\subsection{The definition of stable derived categories and extended stable categories}

\noindent In this subsection, we define stable derived categories and extended stable categories by constructing a relative Frobenius extriangulated structure on the unbounded derived category $D(\mathcal{A})$ of $\mathcal{A}$.\\
\indent We regard $D(\mathcal{A})$ as an extriangulated category $(D(\mathcal{A}),\mathbb{E},\mathfrak{s})$ in a natural way (see \cite[Proposition 3.22]{NP}). For each $A,C\in D(\mathcal{A})$, we define a subgroup $\mathbb{F}(C,A)$ of $\mathbb{E}(C,A)=D(\mathcal{A})(C,A[1])$ by
$$\mathbb{F}(C,A):=\{\delta\in\mathbb{E}(C,A)\mid H^i(\delta):H^i(C)\rightarrow H^{i+1}(A)\textrm{ is zero for any }i\in\mathbb{Z}\}.$$

\noindent By considering the long exact sequence of cohomologies, it can be shown that for $\delta\in\mathbb{E}(C,A)$ with $\mathfrak{s}(\delta)=[A\rightarrow B\rightarrow C]$, the following conditions are equivalent:
\begin{itemize}
    \item $\delta\in\mathbb{F}$;
    \item the induced sequence $0\rightarrow H^i(A)\rightarrow H^i(B)\rightarrow H^i(C)\rightarrow 0$ is exact for all $i$;
    \item the induced morphism $H^i(A)\rightarrow H^i(B)$ is monic for all $i$;
    \item the induced morphism $H^i(B)\rightarrow H^i(C)$ is epic for all $i$.
\end{itemize}

\noindent So, $\mathbb{F}$ defines a closed additive subfunctor of $\mathbb{E}$, and hence $(D(\mathcal{A}),\mathbb{F},\mathfrak{s}|_\mathbb{F})$ is an extriangulated category (see \cite[Definition 3.10 and Proposition 3.16]{HLN}). We denote by $\mathcal{P}_\mathbb{F}=\mathcal{P}_\mathbb{F}(D(\mathcal{A}))$ (resp. $\mathcal{I}_\mathbb{F}=\mathcal{I}_\mathbb{F}(D(\mathcal{A}))$) the subcategory of $D(\mathcal{A})$ consisting of the projective (resp. injective) objects of $(D(\mathcal{A}),\mathbb{F},\mathfrak{s}|_\mathbb{F})$.

\begin{dfn}\label{dfn:cohomologyprojective}
    A complex $A\in D(\mathcal{A})$ is said to be \emph{cohomology-projective} if $H^i(A)$ is projective for every integer $i$. 
\end{dfn}

\begin{lem}\label{lem:projectivecohomologysummand}
    Let $A\in D(\mathcal{A})$.
    \begin{enumerate}
        \item For each integer $i$, let $P^i$ be a projective direct summand of $H^i(A)$. Then the complex
        $$P:=(P^i,0)_{i\in\mathbb{Z}}=\bigoplus_{i\in\mathbb{Z}}P^i[-i]$$ is a direct summand of $A$ in $D(\mathcal{A})$.
        \item The complex $A$ is cohomology-projective if and only if it is isomorphic in $D(\mathcal{A})$ to a complex of projectives with zero differentials. In this case, it is isomorphic to a complex
        $$(H^i(A),0)_{i\in\mathbb{Z}}=\bigoplus_{i\in\mathbb{Z}}H^i(A)[-i].$$
    \end{enumerate}
\end{lem}
\begin{proof}
    (a) Choose morphisms $j^i:P^i\rightarrow H^i(A)$ and $p^i:H^i(A)\rightarrow P^i$ with $p^ij^i=1_{P^i}$. Since $P^i$ is projective, there exists $a^i:P^i\rightarrow Z^i(A)$ such that $j^i=(P^i\xrightarrow{a^i}Z^i(A)\twoheadrightarrow H^i(A))$. Since $P^i$ is also injective, there exists $b^i:A^i\rightarrow P^i$ such that $(Z^i(A)\twoheadrightarrow H^i(A)\xrightarrow{p^i}P^i)=(Z^i(A)\hookrightarrow A^i\xrightarrow{b^i}P^i)$. Let $s^i=(P^i\xrightarrow{a^i}Z^i(A)\hookrightarrow A^i)$. Then we have $d_A^is^i=0$ and $b^id_A^{i-1}=0$, so $(s^i:P^i\to A^i)_{i\in\mathbb{Z}}$ and $(b^i:A^i\to P^i)_{i\in\mathbb{Z}}$ define morphisms of complexes $s:P\rightarrow A$ and $b:A\rightarrow P$, respectively. Moreover, $b^is^i=p^ij^i=1_{P^i}$ for every $i$, and hence $bs=1_P$, which proves (a).\\
    $$
    \begin{tikzcd}
      A^{i-1} \ar[rr,"d_A^{i-1}"] \ar[rd] & & A^i \ar[rr,"d_A^i"] \ar[dd,dashed,"b^i"] & & A^{i+1} \\
       & Z^i(A) \ar[ru,hook] \dar[two heads] & & & \\
       & H^i(A) \rar[shift right=.5mm,"p^i"'] & P^i \lar[shift right=.5mm,"j^i"'] \ar[lu,dashed,"a^i"'] & &
    \end{tikzcd}
    $$
    (b) It follows immediately from (a).
\end{proof}

\begin{lem}\label{lem:cpproj}
    Cohomology-projective complexes are in both $\mathcal{P}_\mathbb{F}$ and $\mathcal{I}_\mathbb{F}$.
\end{lem}
\begin{proof}
    By Lemma \ref{lem:projectivecohomologysummand}, we can take a cohomology-projective complex of the form $P=(P^i,0)_{i\in\mathbb{Z}}$. Fix an arbitrary complex $X$ and consider a homomorphism
    $$H:C(\mathcal{A})(P,X)\to \prod_{i\in\mathbb{Z}}\mathcal{A}(P^i,H^i(X))\quad(f\mapsto (H^i(f))_{i\in\mathbb{Z}}).$$
    The homomorphism $H$ is surjective since every family of morphisms $P^i\rightarrow H^i(X)$ lifts to a morphism of complexes $P\rightarrow X$ by projectivity of $P^i$. Moreover, for $f\in C(\mathcal{A})(P,X)$, it follows that $H(f)=0$ if and only if $f$ is null-homotopic. Therefore, $H$ induces a natural isomorphism
    $$K(\mathcal{A})(P,X)\cong\prod_{i\in\mathbb{Z}}\mathcal{A}(P^i,H^i(X)).$$
    In particular, $K(\mathcal{A})(P,Z)=0$ for every acyclic complex $Z$. Hence, the canonical map $K(\mathcal{A})(P,X)\rightarrow D(\mathcal{A})(P,X)$ is an isomorphism (see \cite[Proposition 1.4]{Sp}, for example). By injectivity of $P^i$, we also have the dual assertions. Thus, we obtain natural isomorphisms
    \begin{equation}\label{eq:cohomologyprojectiveHom}
        D(\mathcal{A})(P,X)\cong\prod_{i\in\mathbb{Z}}\mathcal{A}(P^i,H^i(X)),\quad D(\mathcal{A})(X,P)\cong\prod_{i\in\mathbb{Z}}\mathcal{A}(H^i(X),P^i).
    \end{equation}
    For an $\mathfrak{s}|_\mathbb{F}$-conflation $A\rightarrow B\rightarrow C$, the sequences $0\rightarrow H^i(A)\rightarrow H^i(B)\rightarrow H^i(C)\rightarrow0$ are exact for all $i$. By projectivity and injectivity of $P^i$, respectively, (\ref{eq:cohomologyprojectiveHom}) shows that
    $$D(\mathcal{A})(P,B)\rightarrow D(\mathcal{A})(P,C),
    \qquad D(\mathcal{A})(B,P)\rightarrow D(\mathcal{A})(A,P)$$
    are surjective. Hence, $P\in\mathcal{P}_\mathbb{F}\cap\mathcal{I}_\mathbb{F}$.
\end{proof}

\begin{lem}\label{lem:cpcover}
    For any $A\in D(\mathcal{A})$, the following hold.
    \begin{enumerate}
        \item There exists a cohomology-projective complex $P\in D(\mathcal{A})$ and an $\mathfrak{s}|_\mathbb{F}$-deflation $P\rightarrow A$.
        \item There exists a cohomology-projective complex $I\in D(\mathcal{A})$ and an $\mathfrak{s}|_\mathbb{F}$-inflation $A\rightarrow I$.
    \end{enumerate}
\end{lem}
\begin{proof}
    We only show (a) since $\mathcal{A}$ is Frobenius and hence (b) can be shown dually. For each integer $i$, choose an epimorphism $\pi^i:P^i\twoheadrightarrow H^i(A)$ with $P^i\in\mathcal{P}$ and put $P:=(P^i,0)_{i\in\mathbb{Z}}$. By (\ref{eq:cohomologyprojectiveHom}), the family $(\pi^i)_{i\in\mathbb{Z}}$ determines a morphism $f:P\rightarrow A$ in $D(\mathcal{A})$ with $H^i(f)=\pi^i$ for every $i$. Since each $H^i(f)$ is epic, $f$ is an $\mathfrak{s}|_\mathbb{F}$-deflation.
\end{proof}

\begin{prop}\label{prop:cpFrobenius}
    Both subcategories $\mathcal{P}_\mathbb{F}$ and $\mathcal{I}_\mathbb{F}$ coincide with the subcategory of $D(\mathcal{A})$ consisting of the cohomology-projective complexes. In particular, $(D(\mathcal{A}),\mathbb{F},\mathfrak{s}|_\mathbb{F})$ is a Frobenius extriangulated category (see \cite[Definition 7.1]{NP} for the definition).
\end{prop}
\begin{proof}
    By Lemma \ref{lem:cpproj}, every cohomology-projective complex belongs to both $\mathcal{P}_\mathbb{F}$ and $\mathcal{I}_\mathbb{F}$. Conversely, let $A\in\mathcal{P}_\mathbb{F}$. By Lemma \ref{lem:cpcover} (a), there exists an $\mathfrak{s}|_\mathbb{F}$-deflation $p:P\rightarrow A$ with $P$ cohomology-projective. Since $A\in\mathcal{P}_\mathbb{F}$, $p$ has a section. Thus, $H^i(A)$ is a direct summand of the projective object $H^i(P)$ for every $i$, so $A$ is cohomology-projective. The argument for $\mathcal{I}_\mathbb{F}$ is dual. Finally, by Lemma \ref{lem:cpcover}, the extriangulated category $(D(\mathcal{A}),\mathbb{F},\mathfrak{s}|_\mathbb{F})$ has enough projectives and enough injectives.
\end{proof}

\noindent By \cite[Corollary 7.4]{NP}, the stable category of $(D(\mathcal{A}),\mathbb{F},\mathfrak{s}|_\mathbb{F})$ is a triangulated category.

\begin{dfn}
    \begin{enumerate}
        \item The stable category $D(\mathcal{A})/[\mathcal{P}_\mathbb{F}]$ of $(D(\mathcal{A}),\mathbb{F},\mathfrak{s}|_\mathbb{F})$ is called the (unbounded) \emph{stable derived category} of $\mathcal{A}$, denoted by $\underline{D}(\mathcal{A})$. We denote by $\Omega_{cp}$ its syzygy functor with respect to cohomology-projectives. Its suspension functor is $\Omega^{-1}_{cp}$. We denote by $\underline{D}^b(\mathcal{A})$ the subcategory of $\underline{D}(\mathcal{A})$ consisting of objects isomorphic to bounded complexes and call it the bounded stable derived category of $\mathcal{A}$. Since it is closed under $\Omega_{cp}^{\pm}$ and taking cones, it is triangulated.
        \item Since the cohomology functor $H^i:D(\mathcal{A})\rightarrow\mathcal{A}$ sends cohomology-projectives to projectives and $\mathfrak{s}|_\mathbb{F}$-conflations to short exact sequences, it induces a triangle functor $\underline{D}(\mathcal{A})\rightarrow\underline{\mathcal{A}}$, denoted by $\underline{H}^i$. Since the shift functor $[1]:D(\mathcal{A})\rightarrow D(\mathcal{A})$ preserves cohomology-projectives and $\mathfrak{s}|_\mathbb{F}$-conflations, it induces a triangle autoequivalence of $\underline{D}(\mathcal{A})$, denoted by the same symbol $[1]$.
        \item For a nonempty subset $\mathcal{S}$ of $\mathbb{Z}$, we define a subcategory $\underline{D}^\mathcal{S}(\mathcal{A})$ of $\underline{D}(\mathcal{A})$ by
        $$\underline{D}^\mathcal{S}(\mathcal{A}):=\{A\in\underline{D}(\mathcal{A})\mid\underline{H}^i(A)=0\text{ for all }i\notin\mathcal{S}\}.$$
        Since $\underline{H}^i$ is a triangle functor, this is a triangulated subcategory. In what follows, we consider only the case where $\mathcal{S}$ is finite. In particular, for a positive integer $m$, we call $\underline{D}^{[-m+1,0]}(\mathcal{A})$ the \emph{$m$-extended stable category} of $\mathcal{A}$. For $m=1$, it coincides with the ordinary stable category $\underline{\mathcal{A}}$ as a triangulated category. We often identify $\underline{\mathcal{A}}$ with $\underline{D}^{\{0\}}(\mathcal{A})$.
        \item We denote by $\underline{K}^b(\mathcal{P})$ the subcategory of $\underline{D}(\mathcal{A})$ consisting of objects isomorphic to bounded complexes of projectives. Since it is closed under $\Omega_{cp}^{\pm}$ and taking cones, it is triangulated. For a nonempty finite subset $\mathcal{S}$ of $\mathbb{Z}$, we define a triangulated subcategory of $\underline{K}^b(\mathcal{P})$ by
        $$\underline{K}^\mathcal{S}(\mathcal{P}):=\{A\in\underline{K}^b(\mathcal{P})\mid\underline{H}^i(A)=0\text{ for all }i\notin\mathcal{S}\}.$$
    \end{enumerate}
\end{dfn}

\begin{rem}\label{rem:boundedstablesupport}
    For a nonempty subset $\mathcal{S}$ of $\mathbb{Z}$, any object of $\underline{D}^\mathcal{S}(\mathcal{A})$ can be represented by a complex $A$ with $H^i(A)=0$ for all $i\notin\mathcal{S}$ by Lemma \ref{lem:projectivecohomologysummand}.\\
    \indent Assume that $\mathcal{S}$ is finite, and let $\mathcal{S}=\{a_1<\cdots<a_m\}$. We define
    $$K^\mathcal{S}(\mathcal{P}):=\{A\in K^b(\mathcal{P})\mid H^i(A)=0\text{ for all }i\notin\mathcal{S}\},$$
    $$D^\mathcal{S}(\mathcal{A}):=\{A\in D^b(\mathcal{A})\mid H^i(A)=0\text{ for all }i\notin\mathcal{S}\}.$$
    Every object of $D^\mathcal{S}(\mathcal{A})$ can be represented by a complex $A$ with $A^i=0$ for $i\notin[a_1,a_m]$. Since $\mathcal{A}$ is Frobenius, the same holds for every object of $K^\mathcal{S}(\mathcal{P})$. For a positive integer $m$, the category $D^{[-m+1,0]}(\mathcal{A})$ is called the \emph{$m$-extended module category} of $\mathcal{A}$ (see \cite[Definition 2.2]{Z}).\\
    \indent The restrictions of $\mathbb{F}$ endow $K^\mathcal{S}(\mathcal{P})$, $D^\mathcal{S}(\mathcal{A})$, $K^b(\mathcal{P})$ and $D^b(\mathcal{A})$ with relative Frobenius extriangulated structures. Their stable categories are naturally triangle equivalent to $\underline{K}^\mathcal{S}(\mathcal{P})$, $\underline{D}^\mathcal{S}(\mathcal{A})$, $\underline{K}^b(\mathcal{P})$ and $\underline{D}^b(\mathcal{A})$, respectively.
\end{rem}

\subsection{Canonical truncation functors}

\noindent In this subsection, we show that the canonical truncation functors induce triangle functors on $\underline{D}(\mathcal{A})$, and that the structure of $\underline{D}^{\mathcal{S}}(\mathcal{A})$ depends only on the cardinality of a finite subset $\mathcal{S}$ of $\mathbb{Z}$.

\begin{dfn}
    Let $i$ be an integer. Define the subcategories $D^{\geq i}(\mathcal{A}),\,D^{\leq i}(\mathcal{A})$ of $D(\mathcal{A})$ by
    $$D^{\geq i}(\mathcal{A}):=\{A\in D(\mathcal{A})\mid H^j(A)=0\text{ for any integer }j<i\},$$
    $$D^{\leq i}(\mathcal{A}):=\{A\in D(\mathcal{A})\mid H^j(A)=0\text{ for any integer }j>i\}.$$
    The \emph{canonical truncation functors} $\sigma^{\geq i}:D(\mathcal{A})\rightarrow D^{\geq i}(\mathcal{A}),\,\sigma^{\leq i}:D(\mathcal{A})\rightarrow D^{\leq i}(\mathcal{A})$ are defined as
    $$
    \begin{tikzcd}
        \sigma^{\geq i}A:=(\cdots \rar & 0 \rar & \mathrm{Cok}\,d^{i-1} \rar["d^i"] & A^{i+1} \rar["d^{i+1}"] & \cdots), \\[-.5cm]
        \sigma^{\leq i}A:=(\cdots \rar["d^{i-2}"] & A^{i-1} \rar["d^{i-1}"] & \mathrm{Ker}\,d^i \rar & 0 \rar & \cdots),
    \end{tikzcd}
    $$
    for a complex $A=(A^i,d^i)$. Recall that, for every $A\in D(\mathcal{A})$, there exists a canonical triangle
    $$\sigma^{\leq i-1}A\xrightarrow{\iota_A}A\xrightarrow{p_A}\sigma^{\geq i}A\rightarrow (\sigma^{\leq i-1}A)[1],$$
    where the canonical morphisms $\iota_A$ and $p_A$ are natural in $A$.
\end{dfn}

\begin{lem}\label{lem:precomp}
    Let $A,B\in D(\mathcal{A})$.
    \begin{enumerate}
        \item If $B\in D^{\geq i-1}(\mathcal{A})$, then the precomposition $-\circ p_A:D(\mathcal{A})(\sigma^{\geq i}A,B)\to D(\mathcal{A})(A,B)$ is injective.
        \item If $B\in D^{\geq i}(\mathcal{A})$, then the precomposition $-\circ p_A:D(\mathcal{A})(\sigma^{\geq i}A,B)\to D(\mathcal{A})(A,B)$ is bijective.
    \end{enumerate}
\end{lem}
\begin{proof}
    Applying the cohomological functor $D(\mathcal{A})(-,B)$ to the canonical triangle
    $$\sigma^{\leq i-1}A\xrightarrow{\iota_A}A\xrightarrow{p_A}\sigma^{\geq i}A\rightarrow (\sigma^{\leq i-1}A)[1],$$
    we obtain the exact sequence
    $$D(\mathcal{A})((\sigma^{\leq i-1}A)[1],B)\to D(\mathcal{A})(\sigma^{\geq i}A,B)\xrightarrow{-\circ p_A}D(\mathcal{A})(A,B)\to D(\mathcal{A})(\sigma^{\leq i-1}A,B).$$
    Since $\sigma^{\leq i-1}A\in D^{\leq i-1}(\mathcal{A})$ and $(\sigma^{\leq i-1}A)[1]\in D^{\leq i-2}(\mathcal{A})$, the assertions hold.
\end{proof}

\begin{prop}\label{prop:truncex}
    For every integer $i$, the canonical truncation functors $\sigma^{\geq i}$ and $\sigma^{\leq i}$ induce exact functors on the extriangulated category $(D(\mathcal{A}),\mathbb{F},\mathfrak{s}|_\mathbb{F})$.
\end{prop}
\begin{proof}
    We only prove the statement for $\sigma^{\geq i}$ since that for $\sigma^{\leq i}$ can be shown dually. Denote by $p_X:X\to\sigma^{\geq i}X$ the canonical morphism for each $X\in D(\mathcal{A})$.\\
    \indent Let $A\xrightarrow{f}B\xrightarrow{g}C\xrightarrow{\delta}A[1]$ be an $\mathfrak{s}|_\mathbb{F}$-conflation. Recall that the associated long exact sequence breaks up into short exact sequences
    $$0\longrightarrow H^j(A)\xrightarrow{H^j(f)}H^j(B)\xrightarrow{H^j(g)}H^j(C)\longrightarrow0$$
    for all $j\in\mathbb{Z}$. Complete $\sigma^{\geq i}f$ to a triangle
    $$\sigma^{\geq i}A\xrightarrow{\sigma^{\geq i}f}\sigma^{\geq i}B\xrightarrow{u}C'\xrightarrow{v}(\sigma^{\geq i}A)[1].$$
    Since $\sigma^{\geq i}A,\sigma^{\geq i}B\in D^{\geq i}(\mathcal{A})$ and $H^i(f):H^i(A)\to H^i(B)$ is monic, the long exact sequence of this triangle shows that $C'\in D^{\geq i}(\mathcal{A})$. Since $p_B\circ f=\sigma^{\geq i}f\circ p_A$ by the naturality of $p$, there exists a morphism $h:C\rightarrow C'$ such that the following diagram is commutative:
    $$
    \begin{tikzcd}
        A \arrow[r, "{f}"] \arrow[d, "{p_A}"'] &
        B \arrow[r, "{g}"] \arrow[d, "{p_B}"'] &
        C \arrow[r, "{\delta}"] \arrow[d, "{h}"'] &
        A[1] \arrow[d, "{p_A[1]}"] \\
        \sigma^{\geq i}A \arrow[r, "{\sigma^{\geq i}f}"'] &
        \sigma^{\geq i}B \arrow[r, "{u}"'] &
        C' \arrow[r, "{v}"'] &
        (\sigma^{\geq i}A)[1].
    \end{tikzcd}
    $$
    For every $j\geq i$, by considering the following commutative diagram between the long exact sequences 
    $$
    \begin{tikzcd}
        H^j(A) \dar["\sim"] \rar & H^j(B) \dar["\sim"] \rar & H^j(C) \dar["H^j(h)"] \rar & H^{j+1}(A) \dar["\sim"] \rar & H^{j+1}(B) \dar["\sim"] \\
        H^j(\sigma^{\geq i}A) \rar & H^j(\sigma^{\geq i}B) \rar & H^j(C') \rar & H^{j+1}(\sigma^{\geq i}A) \rar & H^{j+1}(\sigma^{\geq i}B),
    \end{tikzcd}
    $$
    it follows by the five lemma that $H^j(h):H^j(C)\to H^j(C')$ is an isomorphism. By Lemma \ref{lem:precomp} and the fact that $C'\in D^{\geq i}(\mathcal{A})$, there exists a morphism $\phi:\sigma^{\geq i}C\to C'$ such that $h=\phi\circ p_C$. Since $H^j(h)$ and $H^j(p_C)$ are isomorphisms for $j\geq i$ and both $\sigma^{\geq i}C$ and $C'$ have zero cohomology in degrees $j<i$, the morphism $\phi$ induces an isomorphism on cohomology in every degree. Hence, $\phi$ is an isomorphism in $D(\mathcal{A})$.\\
    \indent We next show that $\phi\circ \sigma^{\geq i}g=u$. By the naturality of $p$, we have 
    $$(\phi\circ \sigma^{\geq i}g)\circ p_B=\phi\circ p_C\circ g=h\circ g=u\circ p_B.$$
    $$
    \begin{tikzcd}
        B \rar["g"] \dar["p_B"'] & C \ar[rd,"h"] \dar["p_C"'] & & \\
        \sigma^{\geq i}B \rar["\sigma^{\geq i}g"'] & \sigma^{\geq i}C \rar["\phi"'] & C'
    \end{tikzcd}
    $$
    Since the precomposition with $p_B$ is bijective by Lemma \ref{lem:precomp}, we have $\phi\circ \sigma^{\geq i}g=u.$ Therefore, by considering the following commutative diagram
    $$
    \begin{tikzcd}
        \sigma^{\geq i}A \rar["\sigma^{\geq i}f"] \dar[equal] & \sigma^{\geq i}B \rar["\sigma^{\geq i}g"] \dar[equal] & \sigma^{\geq i}C \rar["\varepsilon"] \dar["\phi"] & (\sigma^{\geq i}A)[1] \dar[equal] \\
        \sigma^{\geq i}A \rar["\sigma^{\geq i}f"] & \sigma^{\geq i}B \rar["u"] & C' \rar["v"] & (\sigma^{\geq i}A)[1],
    \end{tikzcd}
    $$
    where $\varepsilon:=v\circ\phi$, we obtain a triangle
    $$\sigma^{\geq i}A\xrightarrow{\sigma^{\geq i}f}\sigma^{\geq i}B\xrightarrow{\sigma^{\geq i}g}\sigma^{\geq i}C\xrightarrow{\varepsilon}(\sigma^{\geq i}A)[1].$$
    Its long exact sequence is given by the short exact sequence
    $$0\to H^j(A)\to H^j(B)\to H^j(C)\to0,$$
    for $j\geq i$, while all the cohomologies of $\sigma^{\geq i}A$, $\sigma^{\geq i}B$ and $\sigma^{\geq i}C$ vanish in degrees $j<i$. Hence, the above triangle is again an $\mathfrak{s}|_\mathbb{F}$-conflation.\\
    \indent We now show that $\varepsilon$ depends only on $\delta$. We have
    $$\varepsilon\circ p_C=v\circ\phi\circ p_C=v\circ h=p_A[1]\circ\delta.$$
    Moreover, $\varepsilon$ is the unique morphism $\sigma^{\geq i}C\rightarrow(\sigma^{\geq i}A)[1]$ satisfying this equality since the precomposition with $p_C$ is injective by Lemma \ref{lem:precomp} and the fact that $(\sigma^{\geq i}A)[1]\in D^{\geq i-1}(\mathcal{A})$.\\
    \indent For $\delta\in\mathbb{F}(C,A)$, define $\Gamma_{C,A}(\delta):=\varepsilon.$ By using the above characterization, we show that $\Gamma$ is natural in both variables. Let $\delta'\in\mathbb{F}(C',A')$ and $(a,c):\delta\rightarrow\delta'$ with $a:A\to A',\,c:C\to C'$ be a morphism of $\mathbb{F}$-extensions such that $a[1]\circ\delta=\delta'\circ c.$ By the following commutative diagram
    $$
    \begin{tikzcd}
        \sigma^{\geq i}C' \ar[rrr,"\Gamma_{C',A'}(\delta')"] & & & \left(\sigma^{\geq i}A'\right)[1] \\
         & C' \ar[lu,"p_{C'}"] \rar["\delta'"] & A'[1] \ar[ru,"{p_{A'}[1]}"'] & \\
         & C \uar["c"] \rar["\delta"'] \ar[ld,"p_C"] & A[1] \uar["{a[1]}"'] \ar[rd,"{p_A[1]}"'] & \\
        \sigma^{\geq i}C \ar[uuu,"\sigma^{\geq i}c"] \ar[rrr,"\Gamma_{C,A}(\delta)"'] & & & \left(\sigma^{\geq i}A\right)[1], \ar[uuu,"{\left(\sigma^{\geq i}a\right)[1]}"']
    \end{tikzcd}
    $$
    we have
    $$\left(\sigma^{\geq i}a\right)[1]\circ\Gamma_{C,A}(\delta)\circ p_C=\Gamma_{C',A'}(\delta')\circ\sigma^{\geq i}c\circ p_C.$$
    Since precomposition with $p_C$ is injective by Lemma \ref{lem:precomp} and the fact that $(\sigma^{\geq i}A')[1]\in D^{\geq i-1}(\mathcal{A})$, we obtain
    $$\left(\sigma^{\geq i}a\right)[1]\circ\Gamma_{C,A}(\delta)=\Gamma_{C',A'}(\delta')\circ \sigma^{\geq i}c,$$
    which proves the naturality of $\Gamma$ in both variables.\\
    \indent The uniqueness above shows that $\Gamma$ is $k$-linear. Therefore, $\Gamma:\mathbb{F}(-,-)\to\mathbb{F}\left(\sigma^{\geq i}(-),\sigma^{\geq i}(-)\right)$ is a $k$-linear natural transformation and the pair $(\sigma^{\geq i},\Gamma)$ is an exact functor on the extriangulated category $(D(\mathcal{A}),\mathbb{F},\mathfrak{s}|_\mathbb{F})$.
\end{proof}

\begin{cor}\label{cor:truncex}
    For every integer $i$, the canonical truncation functors $\sigma^{\geq i}$ and $\sigma^{\leq i}$ induce triangle functors on the triangulated category $\underline{D}(\mathcal{A})$.
\end{cor}
\begin{proof}
    By Proposition \ref{prop:truncex}, the canonical truncation functors $\sigma^{\geq i}$ and $\sigma^{\leq i}$ induce exact functors on the Frobenius extriangulated category $(D(\mathcal{A}),\mathbb{F},\mathfrak{s}|_\mathbb{F})$. Since $\sigma^{\geq i}$ and $\sigma^{\leq i}$ preserve cohomology-projectives, they induce triangle functors on its stable quotient $\underline{D}(\mathcal{A})$.
\end{proof}

\begin{rem}
    For $A\in D(\mathcal{A})$, the canonical triangle
    $$\sigma^{\leq i-1}A\xrightarrow{\iota_A}A\xrightarrow{p_A}\sigma^{\geq i}A\rightarrow (\sigma^{\leq i-1}A)[1]$$
    is an $\mathfrak{s}|_\mathbb{F}$-conflation, and hence it induces the canonical triangle in $\underline{D}(\mathcal{A})$
    $$\sigma^{\leq i-1}A\xrightarrow{\iota_A}A\xrightarrow{p_A}\sigma^{\geq i}A\rightarrow \Omega_{cp}^{-1}(\sigma^{\leq i-1}A).$$
\end{rem}

\begin{prop}\label{prop:trunc}
    For integers $a_0<a_1<\cdots<a_m$, the canonical truncation functors $\sigma^{\geq a_1}$ and $\sigma^{\leq a_{m-1}}$ induce triangle equivalences $$\sigma^{\geq a_1}:\underline{K}^{\{a_0,a_1,\ldots,a_m\}}(\mathcal{P})\xrightarrow{\sim}\underline{D}^{\{a_1,a_2,\ldots,a_m\}}(\mathcal{A}),$$
    $$\sigma^{\leq a_{m-1}}:\underline{K}^{\{a_0,a_1,\ldots,a_m\}}(\mathcal{P})\xrightarrow{\sim}\underline{D}^{\{a_0,a_1,\ldots,a_{m-1}\}}(\mathcal{A}).$$
\end{prop}
\begin{proof}
    We only show the assertion for $\sigma^{\geq a_1}$ since that for $\sigma^{\leq a_{m-1}}$ can be proved dually. First, we show that $\sigma^{\geq a_1}$ induces an equivalence
    $$K^{\{a_0,a_1,\ldots,a_m\}}(\mathcal{P})/\left[\mathcal{P}[-a_0]\right]\xrightarrow{\sim}D^{\{a_1,a_2,\ldots,a_m\}}(\mathcal{A}).$$
    We follow the argument of \cite[Proposition 3.1]{G} and give the details in our setting. \\
    \indent For essential surjectivity, let $A\in D^{\{a_1,a_2,\ldots,a_m\}}(\mathcal{A})$ and take a projective resolution $R\rightarrow A$ with $R^j=0$ for $j>a_m$. Let
    $$P=(\cdots\to0\rightarrow R^{a_0}\rightarrow R^{a_0+1}\rightarrow\cdots\rightarrow R^{a_m}\rightarrow0\to\cdots)$$
    be the stupid truncation of $R$ in degrees $[a_0,a_m]$. Then $H^j(P)\cong H^j(A)$ for $j>a_0$, so $P\in K^{\{a_0,a_1,\ldots,a_m\}}(\mathcal{P})$. The natural inclusion $P\rightarrow R$ induces an isomorphism $\sigma^{\geq a_1}P\cong A$.\\
    \indent To prove fullness and faithfulness, let $P,Q\in K^{\{a_0,a_1,\ldots,a_m\}}(\mathcal{P})$. By Remark \ref{rem:boundedstablesupport}, we can assume that both complexes are concentrated in degrees $[a_0,a_m]$. The canonical triangle for $Q$ is
    $$H^{a_0}(Q)[-a_0]\xrightarrow{\iota_Q} Q\xrightarrow{p_Q}\sigma^{\geq a_1}Q\rightarrow H^{a_0}(Q)[1-a_0].$$
    Since $P^j=0$ for every $j<a_0$, we have $D(\mathcal{A})(P,H^{a_0}(Q)[1-a_0])=0$. Applying $D(\mathcal{A})(P,-)$ and using naturality of $p$, we obtain the following commutative diagram
    $$
    \begin{tikzcd}
      D(\mathcal{A})(P,H^{a_0}(Q)[-a_0]) \rar["\iota_Q\circ-"] & K^b(\mathcal{P})(P,Q) \rar["p_Q\circ-"] \ar[rd,"\sigma^{\geq a_1}"'] & D(\mathcal{A})(P,\sigma^{\geq a_1}Q) \rar & 0: \text{exact} \\
       & & D(\mathcal{A})(\sigma^{\geq a_1}P,\sigma^{\geq a_1}Q). \uar["-\circ p_P"'] &
    \end{tikzcd}
    $$
    By Lemma \ref{lem:precomp} (b), the precomposition $-\circ p_P$ is an isomorphism, which proves fullness. From the above diagram, every morphism in the kernel of $\sigma^{\geq a_1}:K^b(\mathcal{P})(P,Q)\to D(\mathcal{A})(\sigma^{\geq a_1}P,\sigma^{\geq a_1}Q)$ factors through $\iota_Q:H^{a_0}(Q)[-a_0]\to Q$.
     Since $K(\mathcal{A})(P,H^{a_0}(Q)[-a_0])\cong D(\mathcal{A})(P,H^{a_0}(Q)[-a_0])$, every morphism $f\in D(\mathcal{A})(P,H^{a_0}(Q)[-a_0])$ factors through the canonical projection $P\rightarrow P^{a_0}[-a_0]$. Thus, the kernel of $\sigma^{\geq a_1}$ is contained in $[\mathcal{P}[-a_0]]$. Conversely, $\sigma^{\geq a_1}$ annihilates $\mathcal{P}[-a_0]$, which proves faithfulness.\\
    \indent By Corollary \ref{cor:truncex}, taking quotients on both sides of the equivalence by cohomology-projectives gives the desired triangle equivalence
    $$\sigma^{\geq a_1}:\underline{K}^{\{a_0,a_1,\ldots,a_m\}}(\mathcal{P})\xrightarrow{\sim}\underline{D}^{\{a_1,a_2,\ldots,a_m\}}(\mathcal{A}).$$
\end{proof}

\begin{thm}\label{thm:extstequiv}
    For nonempty finite subsets $\mathcal{S},\mathcal{S}'\subset\mathbb{Z}$ of the same cardinality, there exists a triangle equivalence $\underline{D}^{\mathcal{S}}(\mathcal{A})\simeq\underline{D}^{\mathcal{S}'}(\mathcal{A})$.
\end{thm}
\begin{proof}
    It suffices to show that for any nonempty finite subset $\mathcal{S}$ of $\mathbb{Z}$ of cardinality $m$, there exists a triangle equivalence $\underline{D}^{\mathcal{S}}(\mathcal{A})\simeq\underline{D}^{[-m+1,0]}(\mathcal{A})$. Let $\mathcal{S}:=\{a_1<a_2<\cdots<a_m\}$. By Proposition \ref{prop:trunc}, we have the following triangle equivalences
    $$\underline{D}^\mathcal{S}(\mathcal{A})=\underline{D}^{\{a_1,a_2,\ldots,a_m\}}(\mathcal{A})\xrightarrow{\left(\sigma^{\leq a_m}\right)^{-1}}\underline{K}^{\{a_1,a_2,\ldots,a_m,a_m+1\}}(\mathcal{P})\xrightarrow{\sigma^{\geq a_2}}\underline{D}^{\{a_2,a_3,\ldots,a_m,a_m+1\}}(\mathcal{A}).$$
    By repeating this procedure, which cuts the leftmost term and adds the new term next to the rightmost term, we can assume that $a_1,a_2,\ldots,a_m$ are consecutive integers. Then the shift functor $[a_m]$ gives the desired triangle equivalence.
\end{proof}

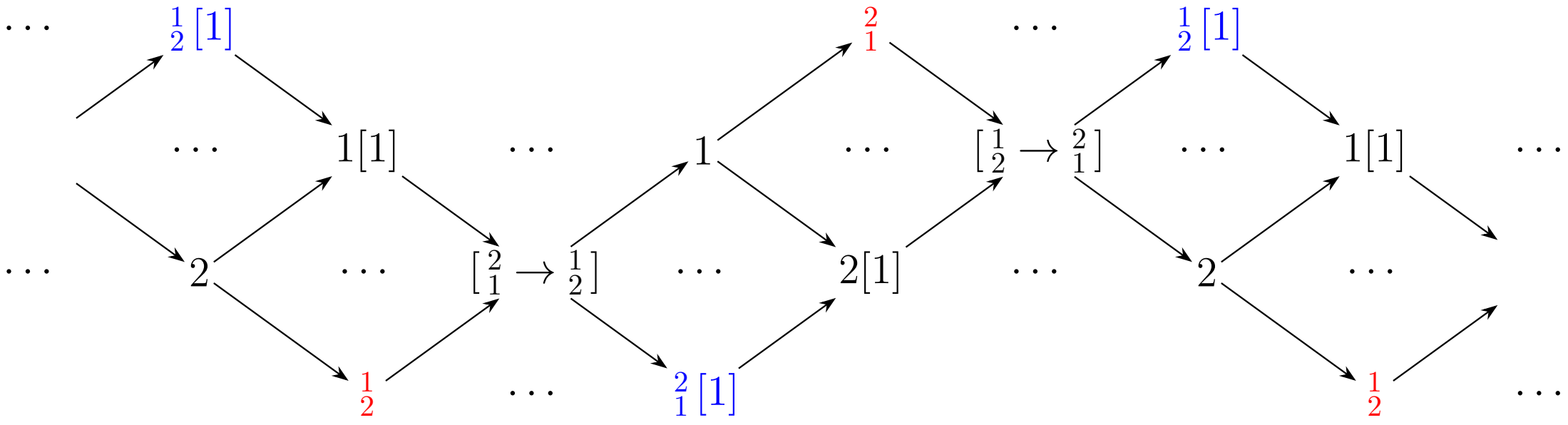
\begin{figure}[H]
\resizebox{\textwidth}{!}{%
\begin{tikzpicture}[
    x=1cm,
    y=1.45cm,
    obj/.style={
        font=\Large,
        inner sep=1.2pt
    },
    arr/.style={
        -{Stealth[length=2.0mm,width=1.4mm]},
        line width=.55pt
    }
]

\node[obj] (U0) at (2,3) {$\textcolor{blue}{\vct{1\\2}[1]}$};
\node[obj] (U1) at (10,3) {$\textcolor{red}{\vct{2\\1}}$};
\node[obj] (U2) at (14,3) {$\textcolor{blue}{\vct{1\\2}[1]}$};
\node[obj] at (0,3) {$\cdots$};
\node[obj] at (12,3) {$\cdots$};

\node[obj] (A0) at (0,2) {};
\node[obj] (A1) at (4,2) {$1[1]$};
\node[obj] (A2) at (8,2) {$1$};
\node[obj] (A3) at (12,2) {$\mobj{\vct{1\\2}}{\vct{2\\1}}$};
\node[obj] (A4) at (16,2) {$1[1]$};
\node[obj] at (2,2) {$\cdots$};
\node[obj] at (6,2)  {$\cdots$};
\node[obj] at (10,2)  {$\cdots$};
\node[obj] at (14,2) {$\cdots$};
\node[obj] at (18,2) {$\cdots$};

\node[obj] (B1) at (2,1) {$2$};
\node[obj] (B2) at (6,1) {$\mobj{\vct{2\\1}}{\vct{1\\2}}$};
\node[obj] (B3) at (10,1) {$2[1]$};
\node[obj] (B4) at (14,1) {$2$};
\node[obj] (B5) at (18,1) {};
\node[obj] at (0,1)  {$\cdots$};
\node[obj] at (4,1)  {$\cdots$};
\node[obj] at (8,1)  {$\cdots$};
\node[obj] at (12,1) {$\cdots$};
\node[obj] at (16,1) {$\cdots$};

\node[obj] (L1) at (4,0) {$\textcolor{red}{\vct{1\\2}}$};
\node[obj] (L2) at (8,0) {$\textcolor{blue}{\vct{2\\1}[1]}$};
\node[obj] (L3) at (16,0) {$\textcolor{red}{\vct{1\\2}}$};
\node[obj] at (6,0)  {$\cdots$};
\node[obj] at (18,0)  {$\cdots$};

\draw[arr, shorten <= 6mm] (A0) -- (B1);
\draw[arr] (B1) -- (A1);
\draw[arr] (A1) -- (B2);
\draw[arr] (B2) -- (A2);
\draw[arr] (A2) -- (B3);
\draw[arr] (B3) -- (A3);
\draw[arr] (A3) -- (B4);
\draw[arr] (B4) -- (A4);
\draw[arr, shorten >= 6mm] (A4) -- (B5);

\draw[arr, shorten <= 6mm] (A0) -- (U0);
\draw[arr] (U0) -- (A1);
\draw[arr] (A2) -- (U1);
\draw[arr] (U1) -- (A3);
\draw[arr] (A3) -- (U2);
\draw[arr] (U2) -- (A4);

\draw[arr] (B1) -- (L1);
\draw[arr] (L1) -- (B2);
\draw[arr] (B2) -- (L2);
\draw[arr] (L2) -- (B3);
\draw[arr] (B4) -- (L3);
\draw[arr, shorten >= 6mm] (L3) -- (B5);

\end{tikzpicture}
}
\caption{The Auslander--Reiten quiver of $D^{[-1,0]}(\mathrm{mod}\,\Lambda)$ (the projectives (resp. injectives) are written in red (resp. blue)).}
\label{fig:nonequiv1}
\end{figure}

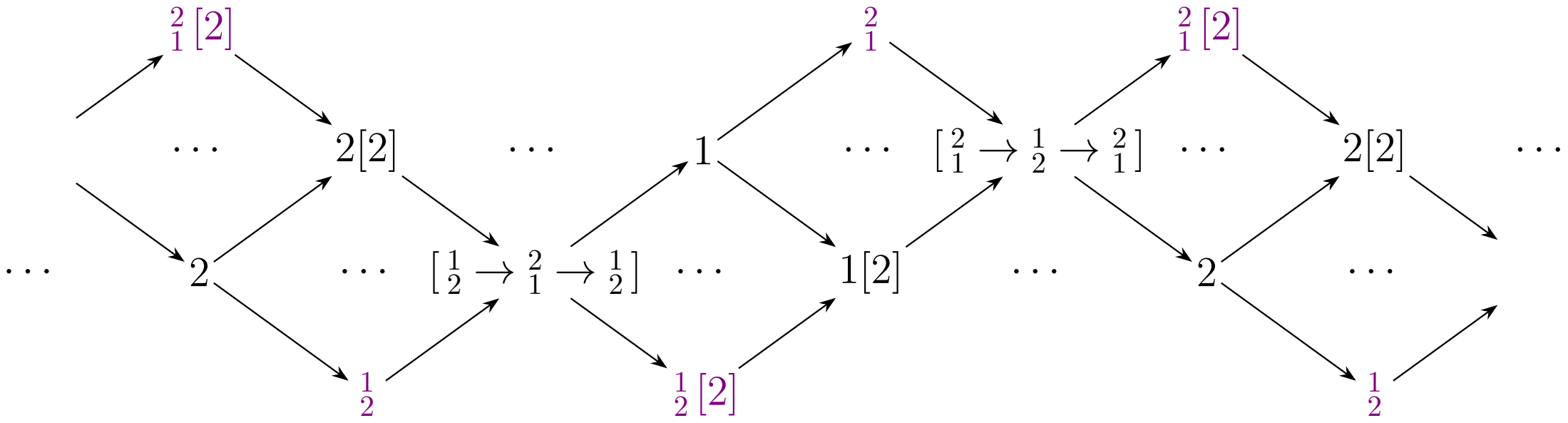
\begin{figure}[H]
\resizebox{\textwidth}{!}{%
\begin{tikzpicture}[
    x=1cm,
    y=1.45cm,
    obj/.style={
        font=\Large,
        inner sep=1.2pt
    },
    arr/.style={
        -{Stealth[length=2.0mm,width=1.4mm]},
        line width=.55pt
    }
]

\node[obj] (U0) at (2,3) {$\textcolor{violet}{\vct{2\\1}[2]}$};
\node[obj] (U1) at (10,3) {$\textcolor{violet}{\vct{2\\1}}$};
\node[obj] (U2) at (14,3) {$\textcolor{violet}{\vct{2\\1}[2]}$};

\node[obj] (A0) at (0,2) {};
\node[obj] (A1) at (4,2) {$2[2]$};
\node[obj] (A2) at (8,2) {$1$};
\node[obj] (A3) at (12,2) {$\mobjj{2\\1}{1\\2}{2\\1}$};
\node[obj] (A4) at (16,2) {$2[2]$};
\node[obj] at (2,2) {$\cdots$};
\node[obj] at (6,2)  {$\cdots$};
\node[obj] at (10,2)  {$\cdots$};
\node[obj] at (14,2) {$\cdots$};
\node[obj] at (18,2) {$\cdots$};

\node[obj] (B1) at (2,1) {$2$};
\node[obj] (B2) at (6,1) {$\mobjj{1\\2}{2\\1}{1\\2}$};
\node[obj] (B3) at (10,1) {$1[2]$};
\node[obj] (B4) at (14,1) {$2$};
\node[obj] (B5) at (18,1) {};
\node[obj] at (0,1)  {$\cdots$};
\node[obj] at (4,1)  {$\cdots$};
\node[obj] at (8,1)  {$\cdots$};
\node[obj] at (12,1) {$\cdots$};
\node[obj] at (16,1) {$\cdots$};

\node[obj] (L1) at (4,0) {$\textcolor{violet}{\vct{1\\2}}$};
\node[obj] (L2) at (8,0) {$\textcolor{violet}{\vct{1\\2}[2]}$};
\node[obj] (L3) at (16,0) {$\textcolor{violet}{\vct{1\\2}}$};

\draw[arr, shorten <= 6mm] (A0) -- (B1);
\draw[arr] (B1) -- (A1);
\draw[arr] (A1) -- (B2);
\draw[arr] (B2) -- (A2);
\draw[arr] (A2) -- (B3);
\draw[arr] (B3) -- (A3);
\draw[arr] (A3) -- (B4);
\draw[arr] (B4) -- (A4);
\draw[arr, shorten >= 6mm] (A4) -- (B5);

\draw[arr, shorten <= 6mm] (A0) -- (U0);
\draw[arr] (U0) -- (A1);
\draw[arr] (A2) -- (U1);
\draw[arr] (U1) -- (A3);
\draw[arr] (A3) -- (U2);
\draw[arr] (U2) -- (A4);

\draw[arr] (B1) -- (L1);
\draw[arr] (L1) -- (B2);
\draw[arr] (B2) -- (L2);
\draw[arr] (L2) -- (B3);
\draw[arr] (B4) -- (L3);
\draw[arr, shorten >= 6mm] (L3) -- (B5);

\end{tikzpicture}
}
\caption{The Auslander--Reiten quiver of $D^{\{-2,0\}}(\mathrm{mod}\,\Lambda)$ (the projective-injectives are written in purple).}
\label{fig:nonequiv2}
\end{figure}

\begin{rem}
For nonempty finite subsets $\mathcal{S},\mathcal{S}'\subset\mathbb{Z}$ of the same cardinality, extended module categories $D^\mathcal{S}(\mathcal{A})$ and $D^{\mathcal{S}'}(\mathcal{A})$ with their usual extriangulated structures need not be equivalent. Letting $\Lambda=k[\begin{tikzcd}
    1 \rar[shift left = 0.5mm,"a"] & \lar[shift left = 0.5mm,"b"] 2
\end{tikzcd}]/(ab,ba)$, for example, extended module categories $D^{[-1,0]}(\mathrm{mod}\,\Lambda)$ and $D^{\{-2,0\}}(\mathrm{mod}\,\Lambda)$ are not equivalent as extriangulated categories, since the former is not Frobenius but the latter is (see Figures~\ref{fig:nonequiv1} and~\ref{fig:nonequiv2}).
\end{rem}

\subsection{Structure of extended stable categories}

\noindent We first establish a semiorthogonal decomposition of $\underline{D}^{\mathcal{S}}(\mathcal{A})$. We then construct a tilting object from one in $\underline{\mathcal{A}}$ and compute its endomorphism algebra.\\
\indent Let $\mathcal{T}$ be a triangulated category and let $\mathcal{U}_1,\ldots,\mathcal{U}_m$ be its triangulated subcategories. Suppose that $\mathcal{T}=\mathcal{U}_1*\cdots*\mathcal{U}_m$. We call this decomposition a \emph{semiorthogonal decomposition} of $\mathcal{T}$ if $\mathcal{T}(\mathcal{U}_i,\mathcal{U}_j)=0$ for all $1\leq i<j\leq m$.

\begin{prop}\label{prop:sod}
    For a nonempty finite subset $\mathcal{S}=\{a_1<a_2<\cdots<a_m\}$ of $\mathbb{Z}$, we have the following semiorthogonal decomposition of $\underline{D}^{\mathcal{S}}(\mathcal{A})$ 
    $$\underline{D}^{\mathcal{S}}(\mathcal{A})=\underline{\mathcal{A}}[-a_1]\ast\underline{\mathcal{A}}[-a_2]\ast\cdots\ast\underline{\mathcal{A}}[-a_m].$$
    In particular, the Grothendieck group of $\underline{D}^{\mathcal{S}}(\mathcal{A})$ is isomorphic to a direct sum of $m$ copies of the Grothendieck group of $\underline{\mathcal{A}}$.
\end{prop}
\begin{proof}
It is obvious that $\underline{D}(\mathcal{A})(\underline{\mathcal{A}}[i],\underline{\mathcal{A}}[j])=0$ if $i>j$. For any $A\in\underline{D}^\mathcal{S}(\mathcal{A})$, we have the canonical triangle
$$\sigma^{\leq a_1}A\to A\to\sigma^{\geq a_1+1}A\to\Omega_{cp}^{-1}(\sigma^{\leq a_1}A).$$
Since $\sigma^{\leq a_1}A\cong \underline{H}^{a_1}(A)[-a_1]$, we have a triangle
$$\underline{H}^{a_1}(A)[-a_1]\to A\to \sigma^{\geq a_1+1}A\to \Omega_{cp}^{-1}(\underline{H}^{a_1}(A)[-a_1]).$$
Since $\underline{H}^j(\sigma^{\geq a_1+1}A)$ vanishes for all $j\notin\{a_2,\ldots,a_m\}$, it follows that $\underline{D}^{\mathcal{S}}=\underline{\mathcal{A}}[-a_1]\ast\underline{D}^{\{a_2,\ldots,a_m\}}$. Therefore, we can show the first assertion inductively.\\
\indent The second assertion follows from the fact that the semiorthogonal decomposition induces the direct sum decomposition of the Grothendieck group (see \cite[Section 4.1]{KKS}, for example).
\end{proof}

\indent By Proposition \ref{prop:sod}, $\underline{D}^{\mathcal{S}}(\mathcal{A})$ is obtained by gluing finitely many copies of the stable category $\underline{\mathcal{A}}$ together. If the stable category $\underline{\mathcal{A}}$ has a tilting object, then we can explicitly describe the structure of $\underline{D}^{\mathcal{S}}(\mathcal{A})$.

\begin{lem}\label{lem:hom}
    Let $a_1,a_2,b_1,b_2$ be integers satisfying $[a_1,\,a_2]\cap[b_1-1,\,b_2-1]=\varnothing$. \linebreak For $A\in\underline{D}^{[a_1,a_2]}(\mathcal{A})$ and $B\in\underline{D}^{[b_1,b_2]}(\mathcal{A})$, we have an isomorphism
    $$\underline{D}(\mathcal{A})(A,B)\cong\underline{D}(\mathcal{A})(A,\Omega_{cp}B[1]),$$
    which is natural in both variables $A$ and $B$.
\end{lem}
\begin{proof}
    By Remark \ref{rem:boundedstablesupport}, we can assume that $H^i(A)=0$ for $i\notin[a_1,a_2]$ and $H^i(B)=0$ for $i\notin[b_1,b_2]$. By Lemma \ref{lem:cpcover}, we can take an $\mathfrak{s}|_\mathbb{F}$-deflation $P\xrightarrow{f} B$ such that $P\in\mathcal{P}_\mathbb{F}$ and $P^i=0$ for any $i\notin[b_1,b_2]$. Then we have a triangle $C\rightarrow P\xrightarrow{f}B\rightarrow C[1]$ in $D(\mathcal{A})$ and $C$ is isomorphic to $\Omega_{cp}B$ in $\underline{D}^{[b_1,b_2]}(\mathcal{A})$. By applying $D(\mathcal{A})(A,-)$ we have an exact sequence 
    $$0\rightarrow\underline{D}(\mathcal{A})(A,B)\rightarrow D(\mathcal{A})(A,C[1])\rightarrow D(\mathcal{A})(A,P[1])$$
    since any morphism in $[\mathcal{P}_\mathbb{F}](A,B)$ factors through $P$. By assumption, it follows that $D(\mathcal{A})(A,C[1])=\underline{D}(\mathcal{A})(A,C[1])\cong\underline{D}(\mathcal{A})(A,\Omega_{cp}B[1])$ and $D(\mathcal{A})(A,P[1])=0$. Therefore, we have an isomorphism $\underline{D}(\mathcal{A})(A,B)\cong\underline{D}(\mathcal{A})(A,\Omega_{cp}B[1])$.\\
    \indent Naturality in $A$ is obvious since the isomorphism is given by postcomposition. For any morphism $g\in\underline{D}(\mathcal{A})(B,B')$, we have the following commutative diagram in $D(\mathcal{A})$
    \begin{equation}\label{eq:comm}
        \begin{tikzcd}
            C \rar \dar["h"] & P \rar \dar & B \rar \dar["g"] & C[1] \dar{h[1]} \\
            C' \rar & P' \rar & B' \rar & C'[1],
    \end{tikzcd}
    \end{equation}
    where $C\cong\Omega_{cp}B$, $C'\cong\Omega_{cp}B'$ and $h=\Omega_{cp}g$ in $\underline{D}(\mathcal{A})$. Hence, we have the following commutative diagram
    $$
    \begin{tikzcd}
        \underline{D}(\mathcal{A})(A,B) \rar["\cong"] \dar["g\circ-"] & \underline{D}(\mathcal{A})(A,\Omega_{cp}B[1]) \dar{\Omega_{cp}g[1]\circ-} \\
        \underline{D}(\mathcal{A})(A,B') \rar["\cong"] & \underline{D}(\mathcal{A})(A,\Omega_{cp}B'[1]),
    \end{tikzcd}
    $$
    which ensures naturality in $B$.
\end{proof}

\begin{cor}\label{cor:hom}
    For any objects $A,B\in\underline{\mathcal{A}}$ and integers $i,j$, we have
    $$\underline{D}(\mathcal{A})(A[i],B[j])=
    \begin{cases}
        \hspace{8mm}0 & (i>j), \\
        \underline{\mathcal{A}}(\Omega^{j-i}A,B) & (i\leq j).
    \end{cases}$$
\end{cor}
\begin{proof}
    It is obvious that $\underline{D}(\mathcal{A})(A[i],B[j])=0$ if $i>j$. When $i\leq j$, by Lemma \ref{lem:hom}, we have
    \begin{align*}
        \underline{D}(\mathcal{A})(A[i],B[j])&\cong\underline{D}(\mathcal{A})(A,B[j-i]) \\
        &\cong\underline{D}(\mathcal{A})(\Omega^{j-i}A,\Omega^{j-i}B[j-i])\\
        &\cong\underline{D}(\mathcal{A})(\Omega^{j-i}A,\Omega^{j-i-1}B[j-i-1])\\
        &\hspace{2mm}\vdots\\
        &\cong\underline{D}(\mathcal{A})(\Omega^{j-i}A,\Omega B[1])\\
        &\cong\underline{D}(\mathcal{A})(\Omega^{j-i}A,B)\\
        &=\underline{\mathcal{A}}(\Omega^{j-i}A,B).
    \end{align*}
\end{proof}

\noindent Recall that a triangulated subcategory is \emph{thick} if it is closed under direct summands. Let $\mathcal{T}$ be a triangulated category with suspension $\Sigma$. An object $T\in\mathcal{T}$ is called a \emph{tilting object} if $\mathcal{T}(T,\Sigma^iT)=0$ for all $i\neq0$ and the smallest thick subcategory containing $T$ is $\mathcal{T}$.

\begin{prop}\label{prop:tilt}
     Let $\mathcal{S}=\{a_1<a_2<\cdots<a_m\}$ be a nonempty finite subset of $\mathbb{Z}$. If the stable category $\underline{\mathcal{A}}$ admits a tilting object $T\in\underline{\mathcal{A}}$, then $\underline{D}^{\mathcal{S}}(\mathcal{A})$ also has a tilting object $\bigoplus^{m}_{i=1}\Omega^{-a_i}T[-a_i]\in\underline{D}^{\mathcal{S}}(\mathcal{A})$.
\end{prop}
\begin{proof}
    We first show that $\underline{D}(\mathcal{A})\left(\bigoplus^{m}_{i=1}\Omega^{-a_i}T[-a_i],\,\Omega_{cp}^\ell\bigoplus^{m}_{i=1}\Omega^{-a_i}T[-a_i]\right)=0$ for any integer $\ell\neq0$. Since $\Omega_{cp}^\ell\bigoplus^{m}_{i=1}\Omega^{-a_i}T[-a_i]=\bigoplus^{m}_{i=1}\Omega^{-a_i+\ell}T[-a_i]$, it suffices to show
    $$\underline{D}(\mathcal{A})(\Omega^{-a_i}T[-a_i],\,\Omega^{-a_j+\ell}T[-a_j])=0$$
    for any integers $1\leq i,j\leq m$ and $\ell\neq0$. By Corollary \ref{cor:hom}, we have
    \begin{align*}
        \underline{D}(\mathcal{A})(\Omega^{-a_i}T[-a_i],\,\Omega^{-a_j+\ell}T[-a_j])&=
        \begin{cases}
            \hspace{10mm}0 & (i<j) \\
            \underline{\mathcal{A}}(\Omega^{-a_j}T,\Omega^{-a_j+\ell}T) & (i\geq j)
        \end{cases}\\
        &=\begin{cases}
            \hspace{7mm}0 & (i<j) \\
            \underline{\mathcal{A}}(T,\Omega^\ell T) & (i\geq j).
        \end{cases}
    \end{align*}
    Since $T\in\underline{\mathcal{A}}$ is tilting, it follows that $\underline{\mathcal{A}}(T,\Omega^\ell T)=0$ for any integer $\ell\neq0$, and hence we have $\underline{D}(\mathcal{A})(\bigoplus^m_{i=1}\Omega^{-a_i}T[-a_i],\,\Omega_{cp}^\ell\bigoplus^{m}_{i=1}\Omega^{-a_i}T[-a_i])=0$ for any integer $\ell\neq0$.\\
    \indent Next, we show that $\bigoplus^m_{i=1}\Omega^{-a_i}T[-a_i]$ generates $\underline{D}^\mathcal{S}(\mathcal{A})$ as a thick subcategory. Since $\Omega^{-a_i}T\in\underline{\mathcal{A}}$ is tilting for each $i$, each direct summand $\Omega^{-a_i}T[-a_i]$ generates $\underline{\mathcal{A}}[-a_i]$. Thus, by Proposition \ref{prop:sod}, $\bigoplus^m_{i=1}\Omega^{-a_i}T[-a_i]$ generates $\underline{D}^\mathcal{S}(\mathcal{A})$.\\
    \indent From the above, $\bigoplus^m_{i=1}\Omega^{-a_i}T[-a_i]\in\underline{D}^\mathcal{S}(\mathcal{A})$ is tilting.
\end{proof}

\begin{thm}\label{thm:main}
    Let $\mathcal{S}$ be a nonempty subset of $\mathbb{Z}$ consisting of $m$ integers. If the stable category $\underline{\mathcal{A}}$ admits a tilting object $T\in\underline{\mathcal{A}}$, then there exists a triangle equivalence
    $$\left(\underline{D}^\mathcal{S}(\mathcal{A})\right)^\natural\simeq K^b\left(\mathrm{proj}\,U_m\left(\mathrm{End}_{\underline{\mathcal{A}}}(T)\right)\right),$$
    where $\left(\underline{D}^\mathcal{S}(\mathcal{A})\right)^\natural$ denotes the idempotent completion of $\underline{D}^\mathcal{S}(\mathcal{A})$ and $U_m\left(\mathrm{End}_{\underline{\mathcal{A}}}(T)\right)$ is the $m\times m$ upper triangular matrix algebra over $\mathrm{End}_{\underline{\mathcal{A}}}(T)$, that is,
    $$U_m\left(\mathrm{End}_{\underline{\mathcal{A}}}(T)\right)=\begin{pmatrix}
        \mathrm{End}_{\underline{\mathcal{A}}}(T) & \mathrm{End}_{\underline{\mathcal{A}}}(T) & \cdots & \mathrm{End}_{\underline{\mathcal{A}}}(T) \\
         & \mathrm{End}_{\underline{\mathcal{A}}}(T) & \cdots & \mathrm{End}_{\underline{\mathcal{A}}}(T) \\
         & & \ddots & \vdots \\
        0 & & & \mathrm{End}_{\underline{\mathcal{A}}}(T)
    \end{pmatrix}.$$
\end{thm}
\begin{proof}
    The extended stable category $\underline{D}^\mathcal{S}(\mathcal{A})$ is algebraic since the extriangulated category $(D(\mathcal{A}),\mathbb{E},\mathfrak{s})$ is algebraic and the class of algebraic extriangulated categories is closed under
    \begin{itemize}
        \item forming relative extriangulated categories with respect to closed subbifunctors (\cite[Corollary 4.38]{X1}),
        \item forming ideal quotients by projective-injective objects (\cite[Remark 3.16]{X2}), and
        \item forming extension-closed subcategories (\cite[Remark 3.16]{X2}).
    \end{itemize}

    \indent Let $\mathcal{S}=\{a_1<a_2<\cdots<a_m\}$ and put $T_i=\Omega^{-a_i}T[-a_i]$ for $1\leq i\leq m$. By Proposition \ref{prop:tilt} and \cite[Theorem 3.8 (b)]{K}, it remains to show that
    \begin{align*}
        U_m\left(\mathrm{End}_{\underline{\mathcal{A}}}(T)\right)&\cong\mathrm{End}_{\underline{D}(\mathcal{A})}\left(\bigoplus^m_{i=1}\Omega^{-a_i}T[-a_i]\right) \\
        &=\begin{pmatrix}
            \underline{D}(\mathcal{A})(T_1,T_1) & \cdots & \underline{D}(\mathcal{A})(T_m,T_1) \\
             & \ddots & \vdots \\
            0 & & \underline{D}(\mathcal{A})(T_m,T_m)
        \end{pmatrix},
    \end{align*}
    where the second equality holds since $\underline{D}(\mathcal{A})(\Omega^{-a_i}T[-a_i],\Omega^{-a_j}T[-a_j])=0$ if $i<j$. In the setting of Lemma \ref{lem:hom}, an isomorphism $\underline{D}(\mathcal{A})(A,B)\cong\underline{D}(\mathcal{A})(A,\Omega_{cp}B[1])$ is given by composing with a morphism $f_B\in\underline{D}(\mathcal{A})(B,\Omega_{cp} B[1])$. Moreover, by the commutative diagram (\ref{eq:comm}), the following diagram commutes for any morphism $g\in\underline{D}(\mathcal{A})(B,B)$:
    $$
    \begin{tikzcd}
        B \rar["f_B"] \dar["g"] & \Omega_{cp}B[1] \dar{\Omega_{cp}g[1]} \\
        B \rar["f_B"] & \Omega_{cp}B[1].
    \end{tikzcd}
    $$
    \noindent For any integers $i\leq j$, we define a morphism $f_{ij}\in\underline{D}(\mathcal{A})(\Omega^iT[i],\Omega^jT[j])$ by
    $$f_{ij}=\begin{cases}
        \hspace{23mm}\mathrm{id}_{\Omega^iT[i]} & (i=j), \\
        f_{\Omega^{j-1}T[j-1]}\circ\cdots\circ f_{\Omega^{i+1}T[i+1]}\circ f_{\Omega^{i}T[i]} & (i<j),
    \end{cases}$$
    and consider an isomorphism
    $$\gamma_{ij}:\mathrm{End}_{\underline{\mathcal{A}}}(T)\cong\underline{D}(\mathcal{A})(\Omega^iT[i],\Omega^iT[i])\xrightarrow{f_{ij}\circ-}\underline{D}(\mathcal{A})(\Omega^iT[i],\Omega^jT[j]).$$
    Note that $\gamma_{ij}(g)=f_{ij}\circ\Omega^ig[i]=\Omega^jg[j]\circ f_{ij}$ holds for any $g\in\mathrm{End}_{\underline{\mathcal{A}}}(T)$ since the following diagram commutes:
    $$
    \begin{tikzcd}[column sep=17mm]
        \Omega^iT[i] \rar{f_{\Omega^iT[i]}} \dar{\Omega^ig[i]} & \Omega^{i+1}T[i+1] \rar{f_{\Omega^{i+1}T[i+1]}} \dar{\Omega^{i+1}g[i+1]} & \cdots \rar{f_{\Omega^{j-1}T[j-1]}} & \Omega^jT[j] \dar{\Omega^jg[j]} \\
        \Omega^iT[i] \rar{f_{\Omega^iT[i]}} & \Omega^{i+1}T[i+1] \rar{f_{\Omega^{i+1}T[i+1]}} & \cdots \rar{f_{\Omega^{j-1}T[j-1]}} & \Omega^jT[j].
    \end{tikzcd}
    $$
    For any integers $i\leq j\leq\ell$ and any morphisms $g,h\in\mathrm{End}_{\underline{\mathcal{A}}}(T)$, we have $\gamma_{j\ell}(h)\circ\gamma_{ij}(g)=\gamma_{i\ell}(hg)$ because the following diagram commutes:
    $$
    
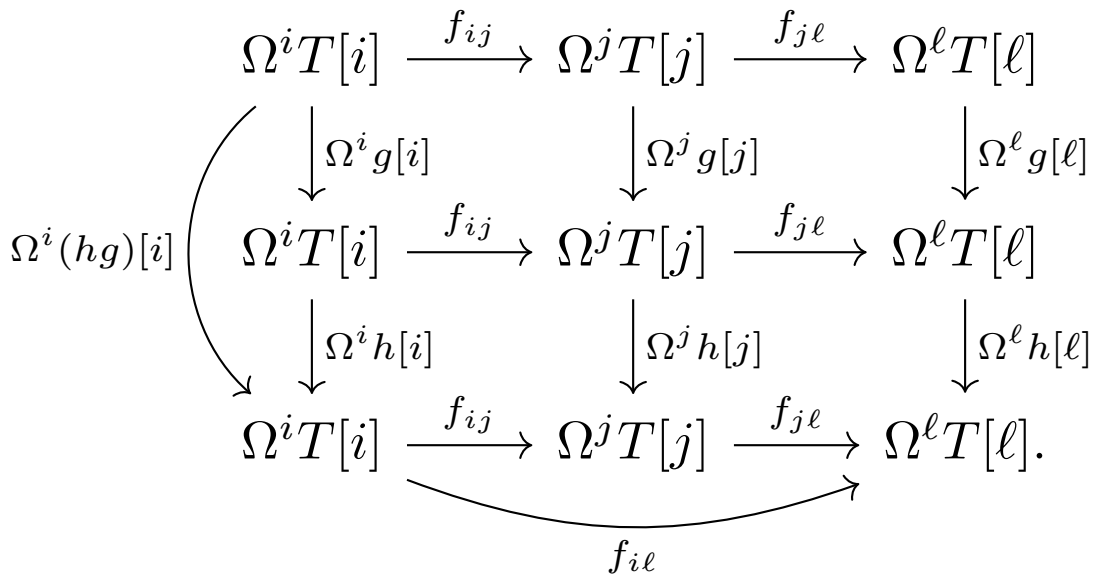
\begin{tikzcd}
        \Omega^iT[i] \rar{f_{ij}} \dar{\Omega^ig[i]} \ar[dd,bend right=50,"\Omega^i(hg){[i]}"'] & \Omega^jT[j] \rar{f_{j\ell}} \dar{\Omega^jg[j]} & \Omega^\ell T[\ell] \dar{\Omega^\ell g[\ell]} \\
        \Omega^iT[i] \rar{f_{ij}} \dar{\Omega^ih[i]} & \Omega^jT[j] \rar{f_{j\ell}} \dar{\Omega^jh[j]} & \Omega^\ell T[\ell] \dar{\Omega^\ell h[\ell]} \\
        \Omega^iT[i] \rar{f_{ij}} \ar[rr,bend right=20,"f_{i\ell}"'] & \Omega^jT[j] \rar{f_{j\ell}} & \Omega^\ell T[\ell].
    \end{tikzcd}
    $$
    Therefore, by gathering the isomorphisms
    $$\left\{\gamma_{-a_j,-a_i}:\mathrm{End}_{\underline{\mathcal{A}}}(T)\rightarrow\underline{D}(\mathcal{A})(\Omega^{-a_j}T[-a_j],\Omega^{-a_i}T[-a_i])\right\}_{1\leq i\leq j\leq m},$$ we obtain an isomorphism of rings $U_m\left(\mathrm{End}_{\underline{\mathcal{A}}}(T)\right)\cong\mathrm{End}_{\underline{D}(\mathcal{A})}\left(\bigoplus^m_{i=1}\Omega^{-a_i}T[-a_i]\right)$.
\end{proof}

\begin{rem}
    The right-hand side of the equivalence in Theorem \ref{thm:main} is known to be triangle equivalent to $K^b_{m+1}(\mathrm{proj}\,\mathrm{End}_{\underline{\mathcal{A}}}(T))$, the bounded homotopy category of $(m+1)$-complexes over $\mathrm{End}_{\underline{\mathcal{A}}}(T)$ (see \cite[Proposition 4.15]{IKM}).
\end{rem}

\indent We see the typical example of Theorem \ref{thm:main}. Let $k$ be a field, $D=\mathrm{Hom}_k(-,k)$ the $k$-dual, and $B$ a finite-dimensional $k$-algebra of finite global dimension. Its \emph{repetitive algebra} is the locally unital algebra
$$\widehat{B}=\bigoplus_{r\in\mathbb{Z}}(B_r\oplus (DB)_r),$$
where $B_r=B$ and $(DB)_r=DB$, with multiplication
$$((b_r),(f_r))_{r\in\mathbb{Z}}\cdot((c_r),(g_r))_{r\in\mathbb{Z}}=((b_rc_r),(b_{r+1}g_r+f_rc_r))_{r\in\mathbb{Z}}.$$
Here the products involving elements of $DB$ use its natural $B$-bimodule structure. Equivalently, $\widehat{B}$ can be written as the doubly infinite matrix algebra
$$\widehat{B}=\begin{pmatrix}
    \ddots & & & & \\
    \ddots & B_{r-1} & & & \\
     & (DB)_{r-1} & B_r & & \\
     & & (DB)_r & B_{r+1} & \\
     & & & \ddots & \ddots
\end{pmatrix}.$$
We write $\mathrm{mod}\,\widehat{B}$ for the category of finite-dimensional unitary $\widehat{B}$-modules, that is, modules $M$ satisfying $M\widehat{B}=M$. This is a Frobenius abelian category (see \cite[Section 1]{HKR}, for example). We also use $\widehat{B}$ for its repetitive category $\mathrm{proj}\,\widehat{B}$. Let $e_1,\ldots,e_t$ be a complete set of orthogonal primitive idempotents of $B$. For $1\leq i\leq t$ and $r\in\mathbb{Z}$, let $e_{i,r}\in\widehat{B}$ denote the element with $e_i$ in the $B_r$-component and zero in all other components. Then indecomposable objects of $\mathrm{proj}\,\widehat{B}$ are $P_{i,r}=e_{i,r}\widehat{B}$, and
$$\widehat{B}(P_{i,r},P_{j,s})=
\begin{cases}
 e_jBe_i & (s=r),\\
 D(e_iBe_j) & (s=r+1),\\
 0 & (\text{otherwise}).
\end{cases}$$

\begin{cor}[An $m$-extended version of Happel's theorem]\label{cor:extendedHappel}
    Let $B$ be a finite-dimensional $k$-algebra of finite global dimension and $\mathcal{S}$ a nonempty finite subset of $\mathbb{Z}$ of cardinality $m$. Then there exists a triangle equivalence
    $$\underline{D}^{\mathcal{S}}(\mathrm{mod}\,\widehat{B})\simeq D^b(\mathrm{mod}(B\otimes_k k\vec{A}_m)),$$
    where $\vec{A}_m$ is an equioriented quiver of type $A_m$.
\end{cor}
\begin{proof}
    Happel's equivalence $D^b(\mathrm{mod}\,B)\simeq\underline{\mathrm{mod}}\,\widehat{B}$ sends $B$ to a tilting object $T$ with stable endomorphism algebra $B$ (see \cite{HKR}, for example). Apply Theorem \ref{thm:main} to $\mathcal{A}=\mathrm{mod}\,\widehat{B}$. The category $D^b(\mathrm{mod}\,\widehat{B})$ is Hom-finite, as is seen using resolutions by finitely generated projectives, and idempotent complete by \cite[Corollary 2.10]{BS}. Thus, $D^{\mathcal{S}}(\mathrm{mod}\,\widehat{B})$ and $\underline{D}^{\mathcal{S}}(\mathrm{mod}\,\widehat{B})$ are Krull--Schmidt. Moreover, $U_m(B)\cong B\otimes_k k\vec{A}_m$ has finite global dimension since $\mathrm{gl.dim}(B\otimes_k k\vec{A}_m)=\mathrm{gl.dim}\,B+\mathrm{gl.dim}\,k\vec{A}_m<\infty$. Therefore, we obtain the desired equivalence.
\end{proof}

\subsection{Structure of 2-extended module categories}

\noindent In this subsection, we show that an ideal quotient of the 2-extended module category of $\mathcal{A}$ is equivalent to the category of finitely presented functors on $\underline{\mathcal{A}}$.\\
\indent For a skeletally small additive category $\mathcal{T}$, we denote by $\mathrm{mod}\,\mathcal{T}$ the category of contravariant functors $M:\mathcal{T}\rightarrow \mathrm{Mod}\,k$ admitting a presentation
$$\mathcal{T}(-,T_1)\longrightarrow\mathcal{T}(-,T_0)\longrightarrow M\longrightarrow0,$$
where $T_0,T_1\in\mathcal{T}$ and $\mathrm{Mod}\,k$ is the category of $k$-modules.\\
\indent Let $\mathrm{Mor}(\mathcal{T})$ denote the morphism category of an additive category $\mathcal{T}$, whose objects are morphisms in $\mathcal{T}$ and whose morphisms are commutative squares. We first prove the following description of $\mathrm{mod}\,\mathcal{T}$ when $\mathcal{T}$ is triangulated.

\begin{prop}\label{prop:morphismimagequotient}
    Let $\mathcal{T}$ be a skeletally small triangulated category and let $\mathcal{Z}$ be the subcategory of $\mathrm{Mor}(\mathcal{T})$ consisting of zero morphisms. The functor
    $$\Psi:\mathrm{Mor}(\mathcal{T})\longrightarrow\mathrm{mod}\,\mathcal{T},\qquad
    (a:A\rightarrow B)\longmapsto\mathrm{Im}\bigl(\mathcal{T}(-,a):\mathcal{T}(-,A)\rightarrow\mathcal{T}(-,B)\bigr)$$
    induces an equivalence
    $$\mathrm{Mor}(\mathcal{T})/[\mathcal{Z}]\simeq\mathrm{mod}\,\mathcal{T}.$$
\end{prop}
\begin{proof}
    Let $\Sigma$ denote the suspension functor of $\mathcal{T}$. For $A\in\mathcal{T}$, write $h_A=\mathcal{T}(-,A)$. Since $\mathcal{T}$ is triangulated, completing $a$ to a triangle $K\rightarrow A\xrightarrow{a}B\rightarrow \Sigma K$ gives a presentation
    $$h_K\longrightarrow h_A\longrightarrow\mathrm{Im}\,h_a\longrightarrow0.$$
    Thus, $\Psi(a)\in\mathrm{mod}\,\mathcal{T}$. Conversely, a presentation $h_A\xrightarrow{h_a}h_B\rightarrow M\rightarrow0$ and a triangle \linebreak$A\xrightarrow{a}B\xrightarrow{b}C\rightarrow \Sigma A$ give $M\cong\mathrm{Im}\,h_b$. This proves density.\\
    \indent To prove fullness, let $\eta:\mathrm{Im}\,h_a\rightarrow\mathrm{Im}\,h_{a'}$ be a natural transformation, where $a':A'\rightarrow B'$. Write $\pi_a:h_A\twoheadrightarrow\mathrm{Im}\,h_a$ and $\pi_{a'}:h_{A'}\twoheadrightarrow\mathrm{Im}\,h_{a'}$ for the canonical epimorphisms. Projectivity of $h_A$ lifts the composite $h_A\xrightarrow{\pi_a}\mathrm{Im}\,h_a\xrightarrow{\eta}\mathrm{Im}\,h_{a'}$ through $\pi_{a'}$. By Yoneda's lemma, the lift is $h_s$ for some $s:A\rightarrow A'$. If $c:K\rightarrow A$ precedes $a$ in a triangle, then $ac=0$, so $\pi_a h_c=0$. Hence,
    $$h_{a'sc}=h_{a'}h_sh_c=(h_K\xrightarrow{h_c}h_A\xrightarrow{\pi_a}\mathrm{Im}\,h_a\xrightarrow{\eta}\mathrm{Im}\,h_{a'}\hookrightarrow h_{B'})=0.$$
    Thus, we have $a'sc=0$ by Yoneda's lemma. Therefore, there exists $t:B\rightarrow B'$ such that $ta=a's$. The commutative square $(s,t)$ induces $\eta$, so $\Psi$ is full.
    $$
    
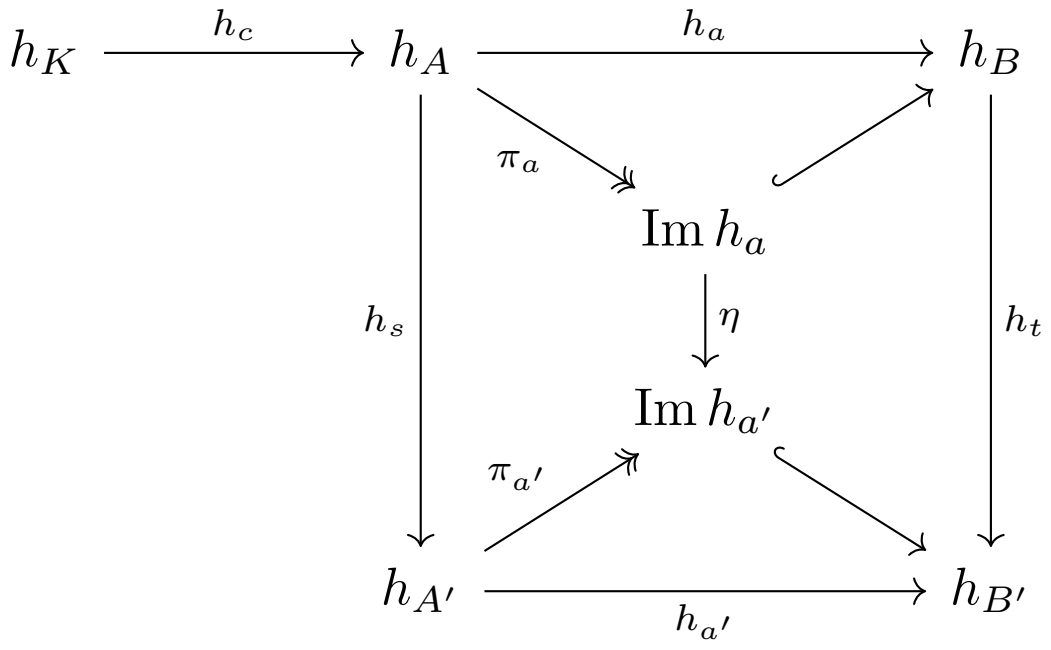
\begin{tikzcd}
        h_K \ar[rr,"h_c"] & & h_A \ar[ddd,"h_s"'] \ar[rd,two heads,"\pi_a"'] \ar[rr,"h_a"] & & h_B \ar[ddd,"h_t"] \\
         & & & \mathrm{Im}\,h_a \dar["\eta"] \ar[ru,hook] & \\
         & & & \mathrm{Im}\,h_{a'} \ar[rd,hook] & \\
         & & h_{A'} \ar[ru,two heads,"\pi_{a'}"] \ar[rr,"h_{a'}"'] & & h_{B'}
    \end{tikzcd}    
    $$
    \indent Finally, $\Psi(s,t)=0$ holds precisely when $ta=a's=0$. In this case, the following commutative diagram
    $$
    \begin{tikzcd}
        A \rar["a"] \dar["\mathrm{id}_A"'] & B \dar["t"] \\
        A \rar["0"] \dar["s"'] & B' \dar["\mathrm{id}_{B'}"] \\
        A' \rar["a'"'] & B'
    \end{tikzcd}
    $$
    shows that $(s,t)\in[\mathcal{Z}]$. Conversely, $\Psi$ vanishes on every zero morphism. Thus, $\mathrm{Ker}\,\Psi=[\mathcal{Z}]$, and $\Psi$ induces an equivalence $\mathrm{Mor}(\mathcal{T})/[\mathcal{Z}]\simeq\mathrm{mod}\,\mathcal{T}$.
\end{proof}

\begin{thm}\label{thm:twoextendedfunctorcategory}
    Assume that $\underline{\mathcal{A}}$ is skeletally small. Let $\mathcal{A}[1]\oplus\mathcal{A}$ be the subcategory of $D^{[-1,0]}(\mathcal{A})$ defined by
    $$\mathcal{A}[1]\oplus\mathcal{A}:=\{A[1]\oplus B\in D^{[-1,0]}(\mathcal{A})\mid A,B\in\mathcal{A}\}.$$
    Then there exists an equivalence
    $$D^{[-1,0]}(\mathcal{A})/[\mathcal{A}[1]\oplus\mathcal{A}]
    \simeq\mathrm{mod}\,\underline{\mathcal{A}}.$$
\end{thm}
\begin{proof}
    For $A\in D^{[-1,0]}(\mathcal{A})$, put $U_A=H^0(A)$ and $V_A=H^{-1}(A)$. The canonical triangle is
    $$V_A[1]\xrightarrow{\iota_A}A\xrightarrow{p_A}U_A\xrightarrow{\delta_A}V_A[2].$$
    Since $\mathcal{A}$ is Frobenius, we have a natural isomorphism
    \begin{equation}\label{eq:dimshifttruncation}
        D(\mathcal{A})(U_A,V_A[2])=\mathrm{Ext}^2_{\mathcal{A}}(U_A,V_A)\cong\underline{\mathcal{A}}(\Omega^2U_A,V_A).
    \end{equation}
    Denote the morphism corresponding to $\delta_A$ by $\alpha_A:\Omega^2U_A\rightarrow V_A$. The naturality of $\delta_A$ and the isomorphism \eqref{eq:dimshifttruncation} yields a functor
    $$\Phi:D^{[-1,0]}(\mathcal{A})\longrightarrow\mathrm{Mor}(\underline{\mathcal{A}}),\qquad
    A\longmapsto\alpha_A,\qquad
    f\longmapsto(\Omega^2H^0(f),H^{-1}(f)).$$
    \indent We first show that $\Phi$ is full and dense. Any morphism from $\alpha_A$ to $\alpha_B$ in $\mathrm{Mor}(\underline{\mathcal{A}})$ can be written as $(\Omega^2a,b)$ for $a\in\mathcal{A}(U_A,U_B)$ and $b\in\mathcal{A}(V_A,V_B)$.
    $$
    \begin{tikzcd}
        \Omega^2U_A \dar["\Omega^2a"] \rar["\alpha_A"] & V_A \dar["b"] \\
        \Omega^2U_B \rar["\alpha_B"] & V_B
    \end{tikzcd}
    $$
    By the natural isomorphism \eqref{eq:dimshifttruncation}, we have $b[2]\circ\delta_A=\delta_B\circ a$. Hence, we obtain the following map between two triangles in $D(\mathcal{A})$
    $$
    \begin{tikzcd}
        V_A[1] \dar["{b[1]}"] \rar & A \dar["f"] \rar & U_A \dar["a"] \rar["\delta_A"] & V_A[2] \dar["{b[2]}"] \\
        V_B[1] \rar & B \rar & U_B \rar["\delta_B"] & V_B[2],
    \end{tikzcd}
    $$
    where $f$ induces $a$ and $b$ on cohomology. Thus, $\Phi$ is full. For density, any morphism $\alpha$ in $\underline{\mathcal{A}}$ can be written as $\alpha:\Omega^2U\rightarrow V$. Realize the corresponding element of $\mathrm{Ext}^2_{\mathcal{A}}(U,V)$ by a triangle
    $$V[1]\longrightarrow A\longrightarrow U\longrightarrow V[2].$$
    Then it follows that $A\in D^{[-1,0]}(\mathcal{A})$ and $\Phi(A)\cong\alpha$.\\
    \indent Let $\mathcal{Z}\subseteq\mathrm{Mor}(\underline{\mathcal{A}})$ be the subcategory consisting of zero morphisms. Since for $U,V\in\mathcal{A}$,
    $$\Phi(U)=(\Omega^2U\longrightarrow0),\qquad
    \Phi(V[1])=(0\longrightarrow V),$$
    the objects of $\mathcal{Z}$ are precisely the images of the objects of $\mathcal{A}[1]\oplus\mathcal{A}$. Hence, $\Phi$ induces a full and dense functor
    $$D^{[-1,0]}(\mathcal{A})/[\mathcal{A}[1]\oplus\mathcal{A}]\to\mathrm{Mor}(\underline{\mathcal{A}})/[\mathcal{Z}].$$
    To prove this functor is an equivalence, we show that
    \begin{equation}\label{eq:twoextendedkernel}
        \Phi^{-1}([\mathcal{Z}])\subseteq[\mathcal{A}[1]\oplus\mathcal{A}].
    \end{equation}
    Take $f\in D(\mathcal{A})(A,B)$ such that $\Phi(f)\in[\mathcal{Z}]$. Since $\Phi$ is full and $\Phi(\mathcal{A}[1]\oplus\mathcal{A})=\mathcal{Z}$, there exist $C\in\mathcal{A}[1]\oplus\mathcal{A}$, $s\in D(\mathcal{A})(A,C)$ and $t\in D(\mathcal{A})(C,B)$ such that
    $$\Phi(f)=(\Phi(A)\xrightarrow{\Phi(s)}\Phi(C)\xrightarrow{\Phi(t)}\Phi(B)).$$ 
    Hence, we can assume that $\Phi(f)=0$ by replacing $f$ by $f-ts$. Then $H^0(f)$ factors as \linebreak$U_A\xrightarrow{u}P\xrightarrow{v}U_B$ for some $P\in\mathcal{P}$. Since $D(\mathcal{A})(P,V_B[2])\cong\mathrm{Ext}^2_{\mathcal{A}}(P,V_B)=0$, there exists $\widetilde{v}:P\rightarrow B$ such that $p_B\widetilde{v}=v$.
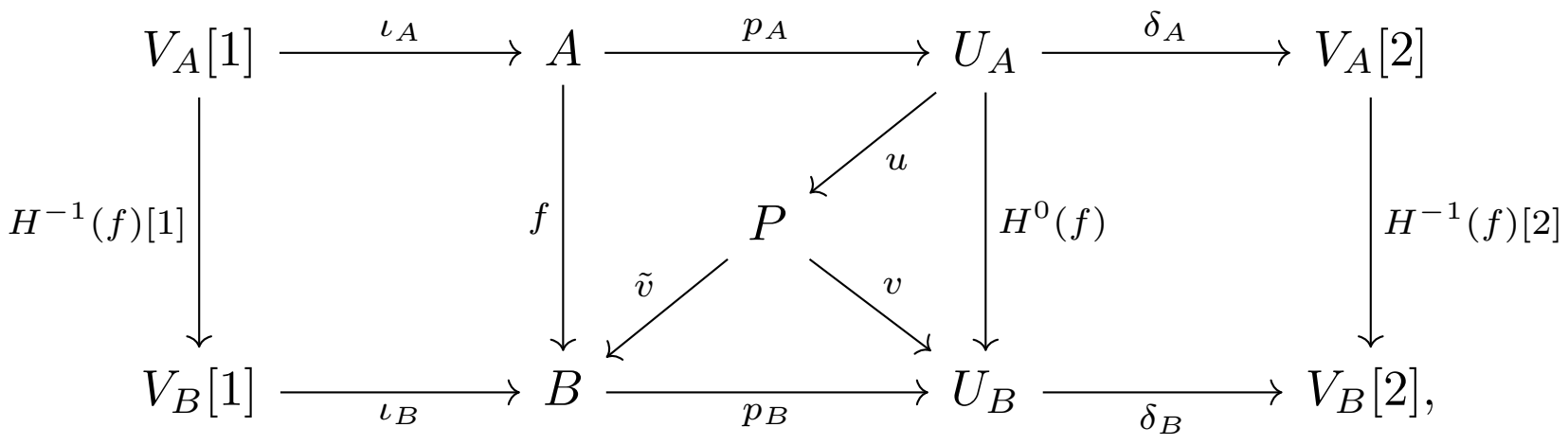
    $$
    \begin{tikzcd}
        V_A[1] \ar[dd,"{H^{-1}(f)[1]}"'] \ar[rr,"\iota_A"] & & A \ar[dd,"f"'] \ar[rr,"p_A"] & & U_A \ar[dd,"H^0(f)"] \ar[rr,"\delta_A"] \ar[ld,"u"] & & V_A[2] \ar[dd,"{H^{-1}(f)[2]}"] \\
         & & & P \ar[ld,"\tilde{v}"'] \ar[rd,"v"] & & & \\
        V_B[1] \ar[rr,"\iota_B"'] & & B \ar[rr,"p_B"'] & & U_B \ar[rr,"\delta_B"'] & & V_B[2],
    \end{tikzcd}
    $$
    Since $p_B(f-\widetilde{v}up_A)=p_Bf-H^0(f)p_A=0$, $f-\widetilde{v}up_A$ factors through $V_B[1]$. Since $\widetilde{v}up_A$ factors through $U_A$, we have $f\in[\mathcal{A}[1]\oplus\mathcal{A}]$. Hence, the inclusion \eqref{eq:twoextendedkernel} holds, and $\Phi$ induces an equivalence
    $$D^{[-1,0]}(\mathcal{A})/[\mathcal{A}[1]\oplus\mathcal{A}]\simeq\mathrm{Mor}(\underline{\mathcal{A}})/[\mathcal{Z}].$$
    \indent Applying Proposition \ref{prop:morphismimagequotient} to the triangulated category $\underline{\mathcal{A}}$ proves the theorem.
\end{proof}

\section{$G$-precoverings and Auslander--Reiten components}

\noindent In this section, we first recall the notion of a $G$-precovering introduced in \cite{A2}. We then show that exact and $G$-precovering functors between extriangulated categories preserve almost split extensions and Auslander--Reiten components under suitable assumptions.\\
\indent Throughout this section, let $\mathcal{C}$ and $\mathcal{D}$ be additive categories, and let $G$ be a group acting on $\mathcal{C}$ by automorphisms. We denote the identity element of $G$ by $e$. For simplicity, we also write $g$ for the automorphism of $\mathcal{C}$ corresponding to $g\in G$.

\subsection{$G$-precoverings}

\noindent We recall $G$-precoverings and study the grading they induce on endomorphism algebras. We then show that, under suitable assumptions, their radicals are graded.

\begin{dfn}
    Let $F:\mathcal{C}\rightarrow\mathcal{D}$ be a functor. An \emph{invariance adjuster} of $F$ is a family $\phi=(\phi_g)_{g\in G}$ of natural isomorphisms $\phi_g:F\xrightarrow{\sim}F\circ g$ such that $\phi_{gh,X}=\phi_{g,hX}\circ\phi_{h,X}$ for any $g,h\in G$ and $X\in\mathcal{C}$. The pair $(F,\phi)$ is called a \emph{$G$-invariant functor}.
    $$
    \begin{tikzcd}
        FX \rar["\phi_{h,X}"] \ar[rd,"\phi_{gh,X}"'] & FhX \dar["\phi_{g,hX}"] \\
         & FghX
    \end{tikzcd}
    $$
\end{dfn}

\begin{rem}\label{rem:adj}
    If the pair $(F,\phi)$ is a $G$-invariant functor, then we have
    $$\phi_{e,X}=1_{FX},\qquad\phi^{-1}_{g,X}=\phi_{g^{-1},gX}$$
    for any $g\in G$ and $X\in\mathcal{C}$ (see \cite[Remark 1.2]{A2}).
\end{rem}

\indent Let $(F,\phi)$ be a $G$-invariant functor. For any $X,Y\in\mathcal{C}$, we define $k$-linear maps
\begin{align*}
    F^{(1)}_{X,Y}:\bigoplus_{g\in G}\mathcal{C}(gX,Y)&\longrightarrow\mathcal{D}(FX,FY),\\
    (f_g)_{g\in G}&\longmapsto\sum_{g\in G}F(f_g)\circ\phi_{g,X},\\
    F^{(2)}_{X,Y}:\bigoplus_{g\in G}\mathcal{C}(X,gY)&\longrightarrow\mathcal{D}(FX,FY),\\
    (f_g)_{g\in G}&\longmapsto\sum_{g\in G}\phi_{g,Y}^{-1}\circ F(f_g).
\end{align*}
The isomorphism $\bigoplus_{g\in G}\mathcal{C}(X,gY)\xrightarrow{\sim}\bigoplus_{g\in G}\mathcal{C}(gX,Y)$ sending $f_g\in\mathcal{C}(X,gY)$ to $g^{-1}f_g\in\mathcal{C}(g^{-1}X,Y)$ in the $g^{-1}$-component identifies $F^{(2)}_{X,Y}$ with $F^{(1)}_{X,Y}$. Thus, one is an isomorphism if and only if the other is an isomorphism (see \cite[Proposition 1.6]{A2}).

\begin{dfn}\label{dfn:Gprecovering}
    A $G$-invariant functor $(F,\phi):\mathcal{C}\rightarrow\mathcal{D}$ is called a \emph{$G$-precovering} if $F^{(1)}_{X,Y}$ is an isomorphism for any $X,Y\in\mathcal{C}$. If, in addition, $F$ is dense, then $(F,\phi)$ is called a \emph{$G$-covering}.
\end{dfn}

\noindent In the rest of this subsection, let $(F,\phi)$ be a $G$-precovering. For $f:gX\rightarrow Y$, we write$$f^{\downarrow}:=F(f)\circ\phi_{g,X}.$$
We put
$$R_X:=\mathrm{End}_{\mathcal{D}}(FX),\qquad (R_X)_g:=\{a^{\downarrow}\mid a\in\mathcal{C}(gX,X)\}.$$
Then the $G$-precovering property gives a direct sum decomposition $R_X=\bigoplus_{g\in G}(R_X)_g$.

\begin{prop}\label{prop:gradedendomorphismalgebra}
    The above decomposition makes $R_X$ a $G$-graded $k$-algebra, that is, $(R_X)_g(R_X)_h\subseteq(R_X)_{gh}$ for any $g,h\in G$.
\end{prop}
\begin{proof}
    For $a:gX\rightarrow X$ and $b:hX\rightarrow X$, naturality of $\phi_g$ and the defining condition of an invariance adjuster give
    \begin{align*}
        a^{\downarrow}\circ b^{\downarrow}
        &=F(a)\circ\phi_{g,X}\circ F(b)\circ\phi_{h,X}\\
        &=F(a)\circ F(gb)\circ\phi_{g,hX}\circ\phi_{h,X}\\
        &=F(a\circ gb)\circ\phi_{gh,X}\\
        &=(a\circ gb)^{\downarrow}\in(R_X)_{gh}.
    \end{align*}
    Therefore, the assertion follows.
\end{proof}

\begin{prop}\label{prop:radicalgraded}
    Assume that $R_X$ is finitely generated as a $k$-module and local, and that $G$ is torsion-free. Then the Jacobson radical $\mathrm{rad}\,R_X$ is a graded ideal of $R_X$.
\end{prop}
\begin{proof}
    Since $R_X=\bigoplus_{g\in G}(R_X)_g$ is finitely generated as a $k$-module, there exist only finitely many $g\in G$ such that $(R_X)_g\neq0$. For $g\neq e$ and $r_g\in(R_X)_g$, we have $r_g^n\in(R_X)_{g^n}$ for any positive integer $n$. Since $G$ is torsion-free, the elements $g,g^2,g^3,\ldots$ are pairwise distinct. Thus, $r_g^n=0$ for $n\gg0$, and hence $r_g$ is nilpotent. Therefore, $r_g\in\mathrm{rad}\,R_X$ since $R_X$ is local.\\
    \indent Let $a=\sum_{g\in G}r_g\in\mathrm{rad}\,R_X$, where $r_g\in(R_X)_g$. By the above argument, we have $r_g\in\mathrm{rad}\,R_X$ for any $g\neq e$. Hence,
    $$r_e=a-\sum_{g\neq e}r_g\in\mathrm{rad}\,R_X.$$
    Thus, each homogeneous component of $a$ belongs to $\mathrm{rad}\,R_X$, which proves the assertion.
\end{proof}

\subsection{Exact and $G$-precovering functors}

\noindent We study exact and $G$-precovering functors between extriangulated categories and show that those preserving projective objects induce triangle and $G$-precovering functors on stable categories in the Frobenius case.\\
\indent We now assume that $(\mathcal{C},\mathbb{E}_{\mathcal{C}},\mathfrak{s}_{\mathcal{C}})$ and $(\mathcal{D},\mathbb{E}_{\mathcal{D}},\mathfrak{s}_{\mathcal{D}})$ are extriangulated categories. We still only assume that $G$ acts on the underlying category $\mathcal{C}$ by automorphisms. Let $F:\mathcal{C}\to\mathcal{D}$ be an exact and $G$-precovering functor. We write $(F,\phi)$ for the $G$-precovering and $(F,\Gamma)$ for the exact functor, where $\Gamma$ is a $k$-linear natural transformation
$$\Gamma_{X,Y}:\mathbb{E}_{\mathcal{C}}(X,Y)\longrightarrow\mathbb{E}_{\mathcal{D}}(FX,FY).$$

\begin{lem}\label{lem:pullbackdecomposition}
    Assume that $F:\mathcal{C}\to\mathcal{D}$ is an exact and $G$-precovering functor. Then $\Gamma_{X,Y}$ is injective for any $X,Y\in\mathcal{C}$.
\end{lem}
\begin{proof}
    Suppose that $\Gamma_{X,Y}(\delta)=0$ and choose a conflation $Y\to B\xrightarrow{v}X$ realizing $\delta$. Then $Fv$ is a retraction. Choose $s:FX\to FB$ such that $Fv\circ s=1_{FX}$ and write
    $$s=\sum_{g\in G}F(s_g)\circ\phi_{g,X},\qquad s_g:gX\to B.$$
    Since $\phi_{e,X}=1_{FX}$, comparison of the $e$-components in
    $$\sum_{g\in G}F(vs_g)\circ\phi_{g,X}=Fv\circ s=1_{FX}$$
    gives $vs_e=1_X$. Thus, $v$ is a retraction, so $\delta=0$.
\end{proof}

\begin{prop}\label{prop:stableprecovering}
    Let $\mathcal{C}$ and $\mathcal{D}$ be Frobenius extriangulated categories, and let $F:\mathcal{C}\to\mathcal{D}$ be an exact and $G$-precovering functor that preserves projective objects. Write $\mathcal{P}_{\mathcal{C}}$ and $\mathcal{P}_{\mathcal{D}}$ for their subcategories of projective-injective objects, and their stable categories are denoted by $\underline{\mathcal{C}}:=\mathcal{C}/[\mathcal{P}_{\mathcal{C}}]$ and $\underline{\mathcal{D}}:=\mathcal{D}/[\mathcal{P}_{\mathcal{D}}]$. Then the $G$-action on $\mathcal{C}$ induces an action on $\underline{\mathcal{C}}$, and $F$ induces a triangle and $G$-precovering functor $\underline{F}:\underline{\mathcal{C}}\longrightarrow\underline{\mathcal{D}}$.
\end{prop}
\begin{proof}
    By Lemma \ref{lem:pullbackdecomposition}, $\Gamma_{X,Y}$ is injective, so $F$ reflects projective objects. For $P\in\mathcal{P}_{\mathcal{C}}$ and $g\in G$, the object $F(gP)\cong FP$ is projective, and hence $gP$ is projective. Thus, $G$ preserves $\mathcal{P}_{\mathcal{C}}$ and acts on $\underline{\mathcal{C}}$. Since $F$ is exact and preserves projective-injective objects, $F$ and $\phi$ descend to a triangle functor $\underline{F}$ and an invariance adjuster $\underline{\phi}$.\\
    \indent We show that $F^{(1)}_{X,Y}$ restricts to an isomorphism
    $$\bigoplus_{g\in G}[\mathcal{P}_{\mathcal{C}}](gX,Y)\xrightarrow{\sim}[\mathcal{P}_{\mathcal{D}}](FX,FY).$$
    The image is contained in the right-hand side since $F$ preserves projective objects. Conversely, take an arbitrary morphism $f\in[\mathcal{P}_{\mathcal{D}}](FX,FY)$. Choose a conflation $K\to P\xrightarrow{q}Y$ with $P\in\mathcal{P}_{\mathcal{C}}$. Since $Fq$ is a deflation, $f:FX\to FY$ factors through $Fq$. Write $f=Fq\circ t$ with $t\in\mathcal{D}(FX,FP)$ and decompose
    $$t=\sum_{g\in G}F(t_g)\circ\phi_{g,X},\qquad t_g:gX\to P.$$
    Then
    $$f=\sum_{g\in G}F(qt_g)\circ\phi_{g,X},$$
    and every $qt_g$ factors through $P$. This proves the claimed isomorphism. Taking quotients gives an isomorphism
    $$\bigoplus_{g\in G}\underline{\mathcal{C}}(gX,Y)\xrightarrow{\sim}\underline{\mathcal{D}}(FX,FY),$$
    so $\underline{F}$ is a triangle and $G$-precovering functor with invariance adjuster $\underline{\phi}$.
\end{proof}

\subsection{Preservation of almost split extensions}

\noindent We give a criterion for an exact and $G$-precovering functor to preserve almost split extensions.\\
\indent From now on, we assume that $\mathcal{C}$ and $\mathcal{D}$ are Krull--Schmidt. Following \cite[Section 2]{INP}, we recall the definitions of almost split extensions and the associated Auslander--Reiten translations. A nonzero extension $\delta\in\mathbb{E}_{\mathcal{C}}(C,A)$ is \emph{almost split} if $u_*\delta=0$ for every morphism $u:A\rightarrow X$ which is not a section and $v^*\delta=0$ for every morphism $v:X\rightarrow C$ which is not a retraction. A conflation realizing an almost split extension is called an \emph{almost split conflation}. Note that if there exists an almost split extension $\delta\in\mathbb{E}_\mathcal{C}(C,A)$, then $A$ and $C$ are indecomposable (see \cite[Proposition 2.5]{INP}). We say that \emph{$\mathcal{C}$ has almost split extensions} if there exists an almost split extension ending at each indecomposable non-projective object and one starting at each indecomposable non-injective object. We denote the corresponding translations by $\tau_{\mathcal{C}}$ and $\tau_{\mathcal{C}}^{-}$. More precisely, if $\mathcal{C}$ has almost split extensions, then for each non-projective indecomposable object $C\in\mathcal{C}$ (resp. non-injective indecomposable object $A\in\mathcal{C}$), we can uniquely (up to isomorphism) take the indecomposable object $\tau_\mathcal{C}(C)\in\mathcal{C}$ (resp. $\tau^-_\mathcal{C}(A)\in\mathcal{C}$) such that there exists an almost split extension $\delta\in\mathbb{E}_\mathcal{C}(C,\tau_\mathcal{C}(C))$ (resp. $\delta\in\mathbb{E}_\mathcal{C}(\tau^-_\mathcal{C}(A),A)$). In particular, these extensions exist if $k$ is a field and $\mathcal{C}$ is Ext-finite and has an Auslander--Reiten--Serre duality (see \cite[Theorem 3.6]{INP}).

\noindent For $C,A\in\mathcal{C}$, we regard $\mathbb{E}_{\mathcal{C}}(C,A)$ as a right $\mathrm{End}_{\mathcal{C}}(C)$-module by pullback, writing $\xi a:=a^*\xi$ for $\xi\in\mathbb{E}_{\mathcal{C}}(C,A)$ and $a\in\mathrm{End}_{\mathcal{C}}(C)$. We use the same convention for $\mathcal{D}$.

\begin{lem}\label{lem:ASsocle}
    Let $\delta\in\mathbb{E}_{\mathcal{C}}(C,A)$ be an almost split extension and put $R:=\mathrm{End}_{\mathcal{C}}(C)$. Then the socle of the right $R$-module $\mathbb{E}_{\mathcal{C}}(C,A)$ is simple, and its nonzero elements are precisely the almost split extensions in $\mathbb{E}_{\mathcal{C}}(C,A)$.
\end{lem}
\begin{proof}
    Since $C$ is indecomposable and $\mathcal{C}$ is Krull--Schmidt, $R$ is local. By the definition of the almost split extension, we have $\delta\,\mathrm{rad}\,R=0$. Thus, $\delta R$ is a nonzero simple submodule of $\mathbb{E}_{\mathcal{C}}(C,A)$. For any nonzero $\varepsilon\in\mathbb{E}_{\mathcal{C}}(C,A)$, \cite[Lemma 2.13 (1)(a)]{INP} gives $c\in R$ such that $\delta=\varepsilon c$. If $\varepsilon$ belongs to the socle, then $c\notin\mathrm{rad}\,R$, since otherwise $\varepsilon c=0$. Hence, $c$ is invertible and $\varepsilon=\delta c^{-1}$ is almost split. This also shows that the socle equals $\delta R$. Conversely, every almost split extension is annihilated by $\mathrm{rad}\,R$ and hence belongs to the socle.
\end{proof}

\noindent If $F:\mathcal{C}\to\mathcal{D}$ is an exact and $G$-precovering functor, then $\Gamma_{X,Y}$ is injective by Lemma \ref{lem:pullbackdecomposition}. Hence, $F$ reflects projective and injective objects. In particular, $F$ sends non-projective (resp.~non-injective) objects to non-projective (resp.~non-injective) objects.

\begin{lem}\label{lem:radicalcomponents}
    Assume that $FX\neq0$ and $\mathrm{rad}\,R_X$ is graded. For $a\in\mathrm{rad}\,R_X$, write $a=\sum_{g\in G}a_g^{\downarrow}$ with $a_g:gX\rightarrow X$. Then $a_g$ is not a retraction for any $g\in G$.
\end{lem}
\begin{proof}
    By the assumption, every $a_g^{\downarrow}$ belongs to $\mathrm{rad}\,R_X$. If $a_g$ were a retraction, then $a_g^{\downarrow}=F(a_g)\circ\phi_{g,X}$ would also be a retraction. Thus, $a_g^{\downarrow}b=1_{FX}$ for some $b\in R_X$. This contradicts $a_g^{\downarrow}\in\mathrm{rad}\,R_X$.
\end{proof}

\begin{prop}\label{prop:preserveASextension}
    Let $F:\mathcal{C}\to\mathcal{D}$ be an exact and $G$-precovering functor. Let $\delta\in\mathbb{E}_{\mathcal{C}}(C,A)$ be an almost split extension and put $R_C:=\mathrm{End}_{\mathcal{D}}(FC)$ with the grading from Proposition \ref{prop:gradedendomorphismalgebra}. Assume that $\mathrm{rad}\,R_C$ is graded and that $\mathbb{E}_{\mathcal{D}}(FC,FA)$ contains an almost split extension. Then $\Gamma_{C,A}(\delta)$ is an almost split extension.
\end{prop}
\begin{proof}
    Put $\overline{\delta}:=\Gamma_{C,A}(\delta)$. By Lemma \ref{lem:pullbackdecomposition}, we have $\overline{\delta}\neq0$. For $a\in\mathrm{rad}\,R_C$, write $a=\sum_{g\in G}a_g^{\downarrow}$, where $a_g:gC\to C$. Since $\mathrm{rad}\,R_C$ is graded, Lemma \ref{lem:radicalcomponents} shows that no $a_g$ is a retraction. Thus, $a_g^*\delta=0$ for every $g\in G$. By additivity of pullback and naturality of $\Gamma$, we obtain
    \begin{align*}
        \overline{\delta}a=a^*\overline{\delta}
        &=\sum_{g\in G}(\phi_{g,C})^*(F(a_g))^*\Gamma_{C,A}(\delta)\\
        &=\sum_{g\in G}(\phi_{g,C})^*\Gamma_{gC,A}(a_g^*\delta)=0.
    \end{align*}
    The existence of an almost split extension in $\mathbb{E}_{\mathcal{D}}(FC,FA)$ implies that $R_C$ is local. Hence, $\overline{\delta}$ belongs to the socle of the right $R_C$-module $\mathbb{E}_{\mathcal{D}}(FC,FA)$. By Lemma \ref{lem:ASsocle} and $\overline{\delta}\neq0$, the extension $\overline{\delta}$ is almost split.
\end{proof}

\begin{cor}\label{cor:preserveARconflation}
    Under the assumptions of Proposition \ref{prop:preserveASextension}, let $A\xrightarrow{u}B\xrightarrow{v}C$ realize $\delta$. Then $FA\xrightarrow{F(u)}FB\xrightarrow{F(v)}FC$ is an almost split conflation in $\mathcal{D}$. In particular, $F(u)$ is a source morphism and $F(v)$ is a sink morphism (see \cite[Definition 2.8]{INP} for the definition of source and sink morphisms).
\end{cor}
\begin{proof}
    By exactness of $(F,\Gamma)$, the second sequence realizes the image of the extension associated to the first sequence. Thus, the second sequence is an almost split conflation by Proposition \ref{prop:preserveASextension}. The latter assertion follows from \cite[Theorem 2.9]{INP}.
\end{proof}

\subsection{Preservation of Auslander--Reiten components}

\noindent We use preservation of almost split extensions, together with conditions on sink morphisms at projectives and source morphisms at injectives, to show that the image of an Auslander--Reiten component is an Auslander--Reiten component.\\
\indent For a Krull--Schmidt category $\mathcal{B}$, we denote by $\mathrm{AR}(\mathcal{B})$ its Auslander--Reiten quiver. Its vertices are the isomorphism classes of indecomposable objects, and there exists an arrow $X\rightarrow Y$ if
$$\mathrm{Irr}_{\mathcal{B}}(X,Y):=\mathrm{rad}_{\mathcal{B}}(X,Y)/\mathrm{rad}_{\mathcal{B}}^2(X,Y)\neq0.$$
An \emph{Auslander--Reiten component} means a connected component of the underlying graph of $\mathrm{AR}(\mathcal{B})$. If $v:E\rightarrow X$ is a sink morphism with $X$ indecomposable, then the isomorphism classes of indecomposable direct summands of $E$ are precisely the predecessors of $X$ in $\mathrm{AR}(\mathcal{B})$. This holds over an arbitrary commutative ring (see \cite[Propositions 3.10, 3.11, 3.14 and 3.15]{Sh}, for example).

\begin{thm}\label{thm:imageARcomponent}
    Assume that $\mathcal{C}$ and $\mathcal{D}$ have almost split extensions and that $\mathcal{D}$ is Hom-finite. Let $G$ be torsion-free and let $F:\mathcal{C}\to\mathcal{D}$ be an exact and $G$-precovering functor. Assume the following conditions:
    \begin{enumerate}
        \item $F$ preserves indecomposable objects.
        \item For every indecomposable non-projective object $C\in\mathcal{C}$, $F(\tau_{\mathcal{C}}C)\cong\tau_{\mathcal{D}}(FC)$.
        \item For every indecomposable projective object $P\in\mathcal{C}$, there exists a sink morphism $v:E\rightarrow P$, and $F(v)$ is a sink morphism in $\mathcal{D}$.
        \item For every indecomposable injective object $I\in\mathcal{C}$, there exists a source morphism $u:I\rightarrow E$, and $F(u)$ is a source morphism in $\mathcal{D}$.
    \end{enumerate}
    Then, for every Auslander--Reiten component $\mathcal{R}$ of $\mathcal{C}$, the full subquiver of $\mathrm{AR}(\mathcal{D})$ with vertices $\{[FX]\mid[X]\in\mathcal{R}\}$ is an Auslander--Reiten component of $\mathcal{D}$.
\end{thm}
\begin{proof}
    Let $A\to B\to C$ be an almost split conflation. Then $C$ is indecomposable and non-projective, and $A\cong\tau_{\mathcal{C}}C$. By (a) and Hom-finiteness of $\mathcal{D}$, $R_C:=\mathrm{End}_{\mathcal{D}}(FC)$ is local and finitely generated as a $k$-module. Proposition \ref{prop:radicalgraded} shows that $\mathrm{rad}\,R_C$ is graded. By (b), $FA\cong\tau_{\mathcal{D}}(FC)$, so $\mathbb{E}_{\mathcal{D}}(FC,FA)$ contains an almost split extension. Thus, Proposition \ref{prop:preserveASextension} and Corollary \ref{cor:preserveARconflation} show that $F$ sends every almost split conflation to an almost split conflation. In particular, each indecomposable non-projective object has a sink morphism whose image is a sink morphism. For an indecomposable non-injective object $A$, choose an almost split conflation $A\rightarrow B\rightarrow C$. Then $C$ is non-projective and $A\cong\tau_{\mathcal{C}}C$, so the same corollary applied to $C$ shows that $FA\rightarrow FB$ is a source morphism. Together with (c) and (d), this shows that, for each indecomposable object $X\in\mathcal{C}$, there exist a sink morphism $v:E\to X$ and a source morphism $u:X\to E'$ such that $F(v)$ is a sink morphism and $F(u)$ is a source morphism.\\
    \indent Let $\mathcal{S}$ be the full subquiver of $\mathrm{AR}(\mathcal{D})$ with vertices $\{[FX]\mid[X]\in\mathcal{R}\}$. We first show that $\mathcal{S}$ is connected. If $X\rightarrow Y$ is an arrow in $\mathcal{R}$, then $X$ is isomorphic to an indecomposable summand of the domain $E$ of a sink morphism $E\rightarrow Y$ whose image is a sink morphism. Its image $FE\rightarrow FY$ is a sink morphism, and $FX$ is an indecomposable summand of $FE$ by (a). Thus, there exists an arrow $FX\rightarrow FY$. Every path in $\mathcal{R}$ therefore gives a path between its images, proving connectedness of $\mathcal{S}$.\\
    \indent Next, suppose that $Z\rightarrow FX$ is an arrow, where $[X]\in\mathcal{R}$. Choose a sink morphism $E\rightarrow X$ whose image is a sink morphism, and write $E=\bigoplus_{i=1}^rE_i$ with $E_i$ indecomposable. Then $Z$ is isomorphic to an indecomposable summand of $FE=\bigoplus_{i=1}^rFE_i$. By (a) and the Krull--Schmidt property, $Z\cong FE_i$ for some $i$. Since there exists an arrow $E_i\rightarrow X$ in $\mathrm{AR}(\mathcal{C})$, we have $[E_i]\in\mathcal{R}$, and hence $[Z]\in\mathcal{S}$. The same argument with a source morphism at $X$ shows that an arrow $FX\rightarrow Z$ also implies $[Z]\in\mathcal{S}$.\\
    \indent Thus, $\mathcal{S}$ is connected and closed under predecessors and successors. Therefore, $\mathcal{S}$ is a connected component of $\mathrm{AR}(\mathcal{D})$.
\end{proof}

\begin{cor}\label{cor:triangulatedARcomponents}
    Assume that $\mathcal{C}$ and $\mathcal{D}$ are triangulated categories admitting almost split extensions, that $\mathcal{D}$ is Hom-finite, and that $G$ is torsion-free. Let $F:\mathcal{C}\rightarrow\mathcal{D}$ be a triangle and $G$-precovering functor. If $F$ preserves indecomposable objects and $F(\tau_{\mathcal{C}}X)\cong\tau_{\mathcal{D}}(FX)$ for every indecomposable $X$, then the image of every Auslander--Reiten component of $\mathcal{C}$ is an Auslander--Reiten component of $\mathcal{D}$.
\end{cor}
\begin{proof}
    Since $F$ is a triangle functor, it is exact for the extriangulated structures induced by the triangulations. There exist no nonzero projective or injective objects in these extriangulated categories, so conditions (c) and (d) of Theorem \ref{thm:imageARcomponent} are vacuous. Thus, the assertion follows from Theorem \ref{thm:imageARcomponent}.
\end{proof}

\section{$G$-precoverings and indecomposable-finiteness of extended module categories}

\noindent Throughout this section, let $k$ be a field, $D=\mathrm{Hom}_k(-,k)$ the $k$-dual, $\mathcal{C}$ a skeletally small locally bounded Krull--Schmidt category and $G$ a group acting admissibly on $\mathcal{C}$ by automorphisms. Here, we say that $\mathcal{C}$ is \emph{locally bounded} if
$$\sum_{y\in\mathrm{ind}\,\mathcal{C}}\dim_k\mathcal{C}(x,y)<\infty,
\qquad
\sum_{y\in\mathrm{ind}\,\mathcal{C}}\dim_k\mathcal{C}(y,x)<\infty$$
for every $x\in\mathrm{ind}\,\mathcal{C}$. Following \cite[Section 2.3]{DI}, we say that the action of a group $G$ on $\mathcal{C}$ is \emph{admissible} if $gx\not\cong x$ for every indecomposable $x$ and every $g\neq e$.\\
\indent We first show that push-down functors are exact and $G$-precovering functors on extended module categories, and induce triangle and $G$-precovering functors on extended stable categories. We then apply these constructions to repetitive categories and give criteria for indecomposable-finiteness of extended module categories.

\subsection{Orbit categories and derived push-down functors}\label{subsec:pushdownderived}

\noindent In this subsection, we recall orbit categories and push-down functors and obtain a triangle and $G$-precovering functor on bounded derived categories.\\
\indent We use the following model of the orbit category (see \cite[Section 2]{A2}). The \emph{orbit category} $\mathcal{C}/G$ has the same objects as $\mathcal{C}$ and morphism spaces
$$(\mathcal{C}/G)(x,y):=\bigoplus_{g\in G}\mathcal{C}(gx,y).$$
For homogeneous morphisms $a_g:gx\rightarrow y$ and $b_h:hy\rightarrow z$, their composite is represented by $b_h\circ ha_g:hgx\rightarrow z$ in the $hg$-component, and composition is extended linearly. The canonical functor $p:\mathcal{C}\rightarrow\mathcal{C}/G$ is the identity on objects and sends morphisms into the $e$-component. For each $g\in G$, the identity $1_{gx}\in\mathcal{C}(gx,gx)$ in the $g$-component represents an isomorphism
$$\psi_{g,x}:px\xrightarrow{\sim}p(gx).$$
These isomorphisms are natural in $x$ and satisfy $\psi_{g,hx}\circ\psi_{h,x}=\psi_{gh,x}$. Thus, $(p,\psi)$ is a $G$-invariant functor.

\begin{rem}
    If $\alpha$ is an autoequivalence of $\mathcal{C}$, then let $i:\mathcal{C}'\to\mathcal{C}$ be the inclusion of a skeleton and $q$ a quasi-inverse. Then $q\alpha i$ is an automorphism of $\mathcal{C}'$. The orbit category of $\alpha$ can thus be formed by using the $\mathbb{Z}$-action on $\mathcal{C}'$ generated by $q\alpha i$ (see \cite[Remark 3.8 and Section 7]{A2}).
\end{rem}

\begin{prop}\label{prop:orbitcategory}
    The following statements hold.
    \begin{enumerate}
        \item The orbit category $\mathcal{C}/G$ is locally bounded and Krull--Schmidt.
        \item The canonical functor $p:\mathcal{C}\to\mathcal{C}/G$ preserves indecomposable objects.
        \item For $x,y\in\mathrm{ind}\,\mathcal{C}$, we have $px\cong py$ if and only if $x\cong gy$ for some $g\in G$.
        \item The functor $p$ induces a bijection of sets of indecomposable isoclasses
        \begin{equation}\label{eq:baseorbitbijection}
            (\mathrm{ind}\,\mathcal{C})/G\xrightarrow{\sim}\mathrm{ind}(\mathcal{C}/G),\qquad G[x]\longmapsto[px],
        \end{equation}
        where the left-hand side is the set of $G$-orbits of $\mathrm{ind}\,\mathcal{C}$.
    \end{enumerate}
\end{prop}
\begin{proof}
    (a) It follows from \cite[Lemmas 3.1 (a) and 3.6 (a)]{DI}.\\
    (b) It follows from \cite[Lemma 3.6 (a)]{DI}.\\
    (c) By \cite[Lemma 3.6 (a)]{DI}, the direct sum description of morphisms in $\mathcal{C}/G$ gives
    \begin{equation}\label{eq:orbitrads}
        \mathrm{rad}_{\mathcal{C}/G}(px,py)=\bigoplus_{g\in G}\mathrm{rad}_{\mathcal{C}}(gx,y)
    \end{equation}
    for all $x,y\in\mathcal{C}$. Suppose that $x\not\cong gy$ for every $g\in G$. Then $gx\not\cong y$ for every $g\in G$, so \eqref{eq:orbitrads} gives $(\mathcal{C}/G)(px,py)=\mathrm{rad}_{\mathcal{C}/G}(px,py)$. Hence, $px\not\cong py$. Conversely, if $x\cong gy$ for some $g\in G$, then $px\cong p(gy)\cong py$.\\
    (d) The map \eqref{eq:baseorbitbijection} is well-defined and injective by (b) and (c). Every object of $\mathcal{C}/G$ is the image under $p$ of an object of $\mathcal{C}$, which is a finite direct sum of indecomposable objects. By (b), each of their images is indecomposable. Thus, every indecomposable object of $\mathcal{C}/G$ is isomorphic to $px$ for some $x\in\mathrm{ind}\,\mathcal{C}$, proving surjectivity.
\end{proof}

\indent For a skeletally small, locally bounded Krull--Schmidt category $\mathcal{A}$, we denote by $\mathrm{Mod}\,\mathcal{A}$ the category of all contravariant functors from $\mathcal{A}$ to the category of $k$-vector spaces, and by $\mathrm{mod}\,\mathcal{A}$ its subcategory of finitely presented functors. Since $\mathcal{A}$ is locally bounded, a module $M\in\mathrm{Mod}\,\mathcal{A}$ is finitely presented if and only if it is finite-dimensional, that is, $\sum_{x\in\mathrm{ind}\,\mathcal{A}}\dim_kM(x)<\infty$. Hence, $\mathrm{mod}\,\mathcal{A}$ is an abelian category with enough projectives and injectives. Moreover, $\mathrm{mod}\,\mathcal{A}$ is Krull--Schmidt since it is abelian and Hom-finite. We write $\mathrm{proj}\,\mathcal{A}$ (resp. $\mathrm{inj}\,\mathcal{A}$) for the subcategory of $\mathrm{mod}\,\mathcal{A}$ consisting of projective (resp. injective) modules. Note that every indecomposable projective (resp. injective) module over $\mathcal{A}$ is isomorphic to $\mathcal{A}(-,x)$ (resp. $D\mathcal{A}(x,-)$) for some $x\in\mathrm{ind}\,\mathcal{A}$. We define the \emph{Nakayama functor} $\nu:\mathrm{mod}\,\mathcal{A}\to\mathrm{mod}\,\mathcal{A}$ by
$$(\nu M)(x):=D\mathrm{Hom}_\mathcal{A}(M,\mathcal{A}(-,x)).$$
This functor is right exact and satisfies $\nu\mathcal{A}(-,x)\cong D\mathcal{A}(x,-)$. It restricts to an equivalence $\mathrm{proj}\,\mathcal{A}\xrightarrow{\sim}\mathrm{inj}\,\mathcal{A}$. The action of $G$ on a module $M$ is given by $gM=M\circ g^{-1}$ for $g\in G$ and extends termwise to complexes.\\
\indent  We recall some definitions and basic facts of restriction functors and push-down functors (see \cite[Section 3.2]{BG}, \cite[Section 6, especially Proposition 6.4 and Theorem 6.5]{BL} and \cite[Lemma 3.5]{DI}). The \emph{restriction functor} along $p$ is the functor
$$p^*:\mathrm{Mod}(\mathcal{C}/G)\longrightarrow\mathrm{Mod}\,\mathcal{C},\qquad L\longmapsto L\circ p.$$
Its left adjoint $p_*:\mathrm{Mod}\,\mathcal{C}\rightarrow\mathrm{Mod}(\mathcal{C}/G)$ is called the \emph{push-down functor}. Note that $(p_*M)(px):=\bigoplus_{g\in G}M(gx)$ for $M\in\mathrm{Mod}\,\mathcal{C}$ and $x\in\mathcal{C}$. It restricts to finitely presented modules, whereas $p^*$ need not. The functor $p_*$ is exact and admits the canonical invariance adjuster $\phi$ obtained by reindexing the direct sums. For $N\in\mathrm{Mod}\,\mathcal{C}$, there exists a natural isomorphism $p^*p_* N\cong\bigoplus_{g\in G}gN$ in $\mathrm{Mod}\,\mathcal{C}$. Hence, for $M,N\in\mathrm{mod}\,\mathcal{C}$, the adjunction gives the canonical isomorphisms
\begin{equation}\label{eq:modulecovering}
\begin{aligned}
    \bigoplus_{g\in G}\mathrm{Hom}_{\mathcal{C}}(gM,N)
    &\xrightarrow{\sim}\mathrm{Hom}_{\mathcal{C}/G}(p_* M,p_* N),\\
    \bigoplus_{g\in G}\mathrm{Hom}_{\mathcal{C}}(M,gN)
    &\xrightarrow{\sim}\mathrm{Hom}_{\mathcal{C}/G}(p_* M,p_* N).
\end{aligned}
\end{equation}
Moreover, we have $p_*\mathcal{C}(-,x)\cong(\mathcal{C}/G)(-,px)$ and $p_*D\mathcal{C}(x,-)\cong D(\mathcal{C}/G)(px,-)$ for $x\in\mathcal{C}$.

\begin{prop}\label{prop:pushdownprojectives}
    The push-down functor $p_*:\mathrm{mod}\,\mathcal{C}\to\mathrm{mod}(\mathcal{C}/G)$ preserves and reflects projective modules, and its restriction $\mathrm{proj}\,\mathcal{C}\to\mathrm{proj}(\mathcal{C}/G)$ is dense.
\end{prop}
\begin{proof}
    Since $p_*\mathcal{C}(-,x)\cong(\mathcal{C}/G)(-,px)$ for every $x\in\mathcal{C}$, the functor $p_*$ preserves projectives. By Proposition \ref{prop:orbitcategory} (d), every indecomposable projective $\mathcal{C}/G$-module is isomorphic to $(\mathcal{C}/G)(-,px)$ for some indecomposable $x\in\mathcal{C}$. Hence, the restriction to projectives is dense. To see that $p_*$ reflects projectives, let $M\in\mathrm{mod}\,\mathcal{C}$ be such that $p_*M$ is projective. For each $N\in\mathrm{mod}\,\mathcal{C}$, the isomorphism in \cite[Lemma 3.5 (b)]{DI} gives
    $$0=\mathrm{Ext}^1_{\mathcal{C}/G}(p_*M,p_*N)\cong\bigoplus_{g\in G}\mathrm{Ext}^1_{\mathcal{C}}(M,gN).$$
    Taking the $e$-component gives $\mathrm{Ext}^1_{\mathcal{C}}(M,N)=0$. Thus, $M$ is projective.
\end{proof}

\indent For $\mathcal{A}=\mathcal{C}$ or $\mathcal{C}/G$, the category $D^b(\mathrm{mod}\,\mathcal{A})$ is Hom-finite and Krull--Schmidt. Indeed, Hom-finiteness can be shown by taking a projective resolution, and by \cite[Corollary 2.10]{BS}, the bounded derived category of an abelian category is idempotent complete. Thus, for every nonempty finite subset $\mathcal{S}$ of $\mathbb{Z}$, its subcategories $D^{\mathcal{S}}(\mathrm{mod}\,\mathcal{A})$, which are closed under direct summands, are also Hom-finite and Krull--Schmidt. Since $p_*$ is exact, its derived functor is computed termwise and restricts to the bounded derived category. By abuse of notation, we use the same symbol $p_*:D^b(\mathrm{mod}\,\mathcal{C})\to D^b(\mathrm{mod}(\mathcal{C}/G))$. Bautista and Liu show that this derived push-down functor $p_*$ is a triangle and $G$-precovering functor.

\begin{prop}[{\cite[Theorem 6.7 (2)]{BL}}]\label{prop:derivedpushdown}
    For the derived push-down functor $p_*:D^b(\mathrm{mod}\,\mathcal{C})\to D^b(\mathrm{mod}(\mathcal{C}/G))$, the following statements hold.
    \begin{enumerate}
        \item The functor $p_*$ is a triangle and $G$-precovering functor with the induced invariance adjuster $\phi$.
        \item If $G$ is torsion-free, then $p_*$ preserves indecomposable objects, and for indecomposable $X,Y\in D^b(\mathrm{mod}\,\mathcal{C})$, we have $p_*X\cong p_*Y$ if and only if $X\cong gY$ for some $g\in G$.
    \end{enumerate}
\end{prop}

\subsection{Precoverings of extended module and stable categories}\label{subsec:extendedpushdown}

\noindent In this subsection, we show that, assuming the existence of the Serre functor, the push-down functor is an exact and $G$-precovering functor on extended module categories, and induces a triangle and $G$-precovering functor on extended stable categories.\\
\indent We now assume that $\mathcal{C}$ has a \emph{Serre functor}, that is, an autoequivalence $\mathbb{S}$ with natural isomorphisms $D\mathcal{C}(x,y)\cong\mathcal{C}(y,\mathbb{S} x)$. We denote the Nakayama functor for $\mathcal{C}$ and $\mathcal{C}/G$ by $\nu$ and $\overline{\nu}$, respectively. The two functors $\nu$ and $\mathbb{S}$ are related by $\nu\mathcal{C}(-,x)\cong\mathcal{C}(-,\mathbb{S}x)$.

\begin{lem}\label{lem:pushdownmodules}
    The orbit category $\mathcal{C}/G$ has a Serre functor $\overline{\mathbb{S}}$ such that $\overline{\mathbb{S}}(px)= p(\mathbb{S} x)$ for $x\in\mathcal{C}$. Thus, $\mathrm{mod}\,\mathcal{C}$ and $\mathrm{mod}(\mathcal{C}/G)$ are Frobenius abelian categories.
\end{lem}
\begin{proof}
    We have the natural isomorphisms
    $$D(\mathcal{C}/G)(px,-)\cong p_*D\mathcal{C}(x,-)\cong p_*\mathcal{C}(-,\mathbb{S} x)\cong(\mathcal{C}/G)(-,p\mathbb{S} x).$$
    Set $\overline{\mathbb{S}}(px)=p\mathbb{S} x$. For a morphism $a:px\rightarrow px'$ in $\mathcal{C}/G$, Yoneda's lemma identifies the natural transformation
    $$(\mathcal{C}/G)(-,p\mathbb{S} x)\cong D(\mathcal{C}/G)(px,-)\xrightarrow{D(-\circ a)}D(\mathcal{C}/G)(px',-)\cong(\mathcal{C}/G)(-,p\mathbb{S} x')$$
    with a unique morphism $\overline{\mathbb{S}}(a):p\mathbb{S} x\rightarrow p\mathbb{S} x'$. Therefore, it defines a functor with natural isomorphisms $D(\mathcal{C}/G)(px,py)\cong(\mathcal{C}/G)(py,\overline{\mathbb{S}} px)$. For $x,y\in\mathcal{C}$, we have the isomorphisms
    \begin{align*}
        (\mathcal{C}/G)(\overline{\mathbb{S}} px,\overline{\mathbb{S}} py)&\cong\mathrm{Hom}_{\mathcal{C}/G}\bigl((\mathcal{C}/G)(-,\overline{\mathbb{S}} px),(\mathcal{C}/G)(-,\overline{\mathbb{S}} py)\bigr) \\
        &\cong\mathrm{Hom}_{\mathcal{C}/G}\bigl(D(\mathcal{C}/G)(px,-),D(\mathcal{C}/G)(py,-)\bigr)\\
        &\cong\mathrm{Hom}_{(\mathcal{C}/G)^{\mathrm{op}}}\bigl((\mathcal{C}/G)(py,-),(\mathcal{C}/G)(px,-)\bigr)\\
        &\cong (\mathcal{C}/G)(px,py).
    \end{align*}
    Thus, $\overline{\mathbb{S}}$ is fully faithful. Moreover, since $\mathbb{S}$ is dense, so is $\overline{\mathbb{S}}$. Therefore, $\overline{\mathbb{S}}$ is an autoequivalence, and hence a Serre functor.\\
    \indent Since the Serre functors are dense, the isomorphisms $D\mathcal{C}(x,-)\cong\mathcal{C}(-,\mathbb{S}x)$ and their analogues for $\mathcal{C}/G$ show that projective and injective modules coincide in both module categories. Since these categories have enough projectives and enough injectives, they are Frobenius.
\end{proof}

\indent Let $\mathcal{S}$ be a nonempty finite subset of $\mathbb{Z}$. We define bifunctors $\mathbb{E}_{\mathcal{C}}$ and $\mathbb{F}_{\mathcal{C}}$ on $D^{\mathcal{S}}(\mathrm{mod}\,\mathcal{C})$ by
$$\mathbb{E}_{\mathcal{C}}(X,Y)=D^b(\mathrm{mod}\,\mathcal{C})(X,Y[1]),\qquad
\mathbb{F}_{\mathcal{C}}(X,Y)=\{\delta\in\mathbb{E}_{\mathcal{C}}(X,Y)\mid H^i(\delta)=0\text{ for all }i\}.$$
The analogous notation will be used for $\mathcal{C}/G$. Let $\mathcal{P}^\mathcal{S}_{\mathbb{F}_\mathcal{C}}$ be the subcategory consisting of objects isomorphic to finite direct sums of $P[-i]$ with $P\in\mathrm{proj}\,\mathcal{C}$ and $i\in\mathcal{S}$.
The objects of $\mathcal{P}^\mathcal{S}_{\mathbb{F}_\mathcal{C}}$ are precisely the projective-injective objects for the relative structure defined by $\mathbb{F}_\mathcal{C}$. By Section 2, the corresponding stable category is $\underline{D}^{\mathcal{S}}(\mathrm{mod}\,\mathcal{C})$. We use $p_*$ also for its restriction to $D^{\mathcal{S}}$, and write $\underline{p_*}$ for the induced functor on the stable quotient constructed below.

\begin{thm}\label{thm:extendedpushdown}
    Let $\mathcal{S}\subset\mathbb{Z}$ be a nonempty finite subset. Then the push-down functor restricts to a $G$-precovering
    $$p_*:D^{\mathcal{S}}(\mathrm{mod}\,\mathcal{C})
    \to D^{\mathcal{S}}(\mathrm{mod}(\mathcal{C}/G))$$
    which is exact for both the usual extriangulated structures defined by $\mathbb{E}$ and the relative structures defined by $\mathbb{F}$. It also induces a triangle and $G$-precovering functor
    $$\underline{p_*}:\underline{D}^{\mathcal{S}}(\mathrm{mod}\,\mathcal{C})
    \to\underline{D}^{\mathcal{S}}(\mathrm{mod}(\mathcal{C}/G)).$$
\end{thm}
\begin{proof}
    Since $H^ip_*\cong p_*H^i$, the functor $p_*$ restricts to the indicated extended module categories. By $G$-stability of the subcategory $D^\mathcal{S}(\mathrm{mod}\,\mathcal{C})$ and Proposition \ref{prop:derivedpushdown} (a), the functor $p_*$ is a $G$-precovering functor. Since $p_*$ is a triangle functor and the subcategories are extension-closed, its restriction is exact for the usual extriangulated structures. For $\delta\in\mathbb{F}_{\mathcal{C}}(X,Y)$, we have $H^i(p_*\delta)=p_*H^i(\delta)=0$ for every $i$. Thus, $p_*$ sends $\mathbb{F}_{\mathcal{C}}$-extensions to $\mathbb{F}_{\mathcal{C}/G}$-extensions and is also exact for the relative structures.\\
    \indent By Proposition \ref{prop:pushdownprojectives}, $p_*$ preserves projective modules. Since it commutes with shifts, it preserves the projective-injective objects for the relative structures defined by $\mathbb{F}$. Therefore, by Proposition \ref{prop:stableprecovering}, it induces a triangle and $G$-precovering functor on the extended stable categories.
\end{proof}

\subsection{Auslander--Reiten components under push-down functors}

\noindent We verify the hypotheses of Theorem \ref{thm:imageARcomponent} for push-down functors on extended module categories and extended stable categories. For extended module categories, we use the usual extriangulated structures to describe the Auslander--Reiten translations and sink and source morphisms.\\
\indent The arguments of \cite{Z} and \cite{MP} carry over to the present setting and yield the following proposition.

\begin{prop}\label{prop:extendedARcalculation}
    Let $\mathcal{A}$ be a skeletally small locally bounded Krull--Schmidt category. Then the $m$-extended module category $D^{[-m+1,0]}(\mathrm{mod}\,\mathcal{A})$ has the following properties.
    \begin{enumerate}
        \item (\cite[Theorem 3.12]{Z} and \cite[Theorem 1.2 and Corollary 1.3]{MP}) It has almost split extensions.
        \item (\cite[Lemma 3.1]{Z} and \cite[Corollary 2.3]{MP}) It has enough projective objects $\mathrm{proj}\,\mathcal{A}$ and enough injective objects $(\mathrm{inj}\,\mathcal{A})[m-1]$.
        \item (\cite[Definition 3.7 and Theorem 3.12]{Z}) For a non-projective indecomposable object $X$, take a minimal projective resolution $P_X^\bullet\to X$, with $P_X^i=0$ for $i>0$, and let $P_X^{[-m,0]}$ be its stupid truncation, that is,
        $$P_X^{[-m,0]}:=(\cdots\to0\to P_X^{-m}\xrightarrow{d^{-m}}\cdots\xrightarrow{d^{-2}}P_X^{-1}\xrightarrow{d^{-1}}P_X^0\to0\to\cdots).$$ Then, we have
        \begin{equation}\label{eq:extendedARtruncation}
            \tau X\cong\sigma^{\leq0}\bigl(\nu P_X^{[-m,0]}[-1]\bigr),
        \end{equation}
        where $\nu$ is the Nakayama functor applied termwise, and $\sigma^{\leq0}$ is the canonical truncation.
        \item (\cite[Propositions 3.7 and 3.8]{MP}) For indecomposable $P\in\mathrm{proj}\,\mathcal{A}$ and $I\in\mathrm{inj}\,\mathcal{A}$, the canonical morphisms
        $$\mathrm{rad}\,P\longrightarrow P,\qquad I[m-1]\longrightarrow(I/\mathrm{soc}\,I)[m-1]$$
        are a sink morphism and a source morphism, respectively.
    \end{enumerate}
\end{prop}

\begin{prop}\label{prop:pushdownARcomponents}
     Assume that $G$ is torsion-free. Then the push-down functor
     $$p_*:D^{[-m+1,0]}(\mathrm{mod}\,\mathcal{C})
    \to D^{[-m+1,0]}(\mathrm{mod}(\mathcal{C}/G))$$
    satisfies all the assumptions of Theorem \ref{thm:imageARcomponent}. Consequently, the image of every Auslander--Reiten component is an Auslander--Reiten component.
\end{prop}
\begin{proof}
    Both categories are Hom-finite and Krull--Schmidt by Subsection \ref{subsec:pushdownderived}, and have almost split extensions by Proposition \ref{prop:extendedARcalculation}. Theorem \ref{thm:extendedpushdown} shows that $p_*$ is exact and a $G$-precovering, and $p_*$ preserves indecomposables by Proposition \ref{prop:derivedpushdown} (b).\\
    \indent For $x\in\mathrm{ind}\,\mathcal{C}$, put $P_x=\mathcal{C}(-,x)$. Since $(\mathrm{rad}\,P_x)(y)=\mathrm{rad}_{\mathcal{C}}(y,x)$ and $p_*P_x\cong (\mathcal{C}/G)(-,px)$, \eqref{eq:orbitrads} gives
    $$\bigl(p_*(\mathrm{rad}\,P_x)\bigr)(py)=\bigoplus_{g\in G}\mathrm{rad}_{\mathcal{C}}(gy,x)\cong\mathrm{rad}_{\mathcal{C}/G}(py,px)\cong\mathrm{rad}(p_*P_x)(py).$$
    Hence, we have $p_*(\mathrm{rad}\,P_x)\cong\mathrm{rad}(p_*P_x)$ as submodules of $p_*P_x$. Since $p_*$ is exact and preserves the radicals of projectives, it also preserves the tops of projectives. Dually, it preserves the socles of injectives and their socle quotients. Thus, Proposition \ref{prop:extendedARcalculation} verifies the assumptions (c) and (d) in Theorem \ref{thm:imageARcomponent}.\\
    \indent Since
    $$p_*\nu P_x\cong p_*(D\mathcal{C}(x,-))\cong D(\mathcal{C}/G)(px,-)\cong \overline{\nu}(\mathcal{C}/G)(-,px)\cong\overline{\nu}p_*P_x,$$
    and these isomorphisms are natural in $x$, it follows that $p_*\nu\cong\overline{\nu}p_*$ on projectives. Preservation of tops of projectives implies that $p_*$ takes a minimal projective resolution to a minimal projective resolution. Since $p_*$ also commutes with the canonical truncation, applying (\ref{eq:extendedARtruncation}) gives $p_*(\tau X)\cong\tau(p_*X)$.
\end{proof}

\begin{prop}\label{prop:stablepushdownARcomponents}
    Assume that $G$ is torsion-free. Then the push-down functor
    $$\underline{p_*}:\underline{D}^{[-m+1,0]}(\mathrm{mod}\,\mathcal{C})
    \to\underline{D}^{[-m+1,0]}(\mathrm{mod}(\mathcal{C}/G))$$
    satisfies all the assumptions of Corollary \ref{cor:triangulatedARcomponents}. Consequently, the image of every Auslander--Reiten component is an Auslander--Reiten component.
\end{prop}
\begin{proof}
    Let $\mathcal{A}$ be either $\mathcal{C}$ or $\mathcal{C}/G$. For an indecomposable object $X$ of $D^{[-m+1,0]}(\mathrm{mod}\,\mathcal{A})$ that is not cohomology-projective, the proof of \cite[Proposition 5.10]{INP} shows that the almost split extension in $\mathbb{E}_\mathcal{A}(X,\tau X)$ belongs to the relative subfunctor $\mathbb{F}_\mathcal{A}(X,\tau X)$. By \cite[Proposition 5.11]{INP}, its image in the stable quotient is an almost split extension. The dual argument gives an almost split extension starting at $X$. In particular, $\underline{D}^{[-m+1,0]}(\mathrm{mod}\,\mathcal{A})$ has the almost split extensions, and its Auslander--Reiten translation is given by the image of the usual Auslander--Reiten translation $\tau$.\\
    \indent Since $p_*$ reflects cohomology-projectives, Proposition 4.8 and its proof show that $\underline{p_*}$ preserves indecomposable objects and commutes with the Auslander--Reiten translations. Both stable categories are Hom-finite and Krull--Schmidt, so the assertion follows from Theorem 4.6 and Corollary 3.13.
\end{proof}

\subsection{Criteria for indecomposable-finiteness of extended module categories}\label{subsec:finiteorbitcriteria}

\noindent In this subsection, we give criteria for the extended module category $D^\mathcal{S}(\mathrm{mod}(\mathcal{C}/G))$ to be indecomposable-finite or indecomposable-infinite. 

\begin{lem}\label{lem:finitenessandorbits}
    Let $\mathcal{S}\subset\mathbb{Z}$ be a nonempty finite subset. The following statements hold.
    \begin{enumerate}
        \item If $\mathrm{proj}\,\mathcal{C}$ is indecomposable-finite, then
        $$\#\mathrm{ind}\,\underline{D}^\mathcal{S}(\mathrm{mod}\,\mathcal{C})<\infty\Longleftrightarrow\#\mathrm{ind}\,D^\mathcal{S}(\mathrm{mod}\,\mathcal{C})<\infty.$$
        \item For any positive integers $m>n$,
        $$\#\mathrm{ind}\,D^{[-m+1,0]}(\mathrm{mod}\,\mathcal{C})<\infty\Longrightarrow\#\mathrm{ind}\,D^{[-n+1,0]}(\mathrm{mod}\,\mathcal{C})<\infty.$$
        \item If $G$ is torsion-free, then $p_*$ preserves indecomposable objects in $D^{\mathcal{S}}(\mathrm{mod}\,\mathcal{C})$, and $p_*X\cong p_*Y$ for indecomposable $X,Y$ if and only if $X\cong gY$ for some $g\in G$. Moreover, $p_*$ induces an injection
        $$\bigl(\mathrm{ind}\,D^{\mathcal{S}}(\mathrm{mod}\,\mathcal{C})\bigr)/G\hookrightarrow\mathrm{ind}\,D^{\mathcal{S}}(\mathrm{mod}(\mathcal{C}/G)),$$
        where the left-hand side denotes the set of $G$-orbits of $\mathrm{ind}\,D^{\mathcal{S}}(\mathrm{mod}\,\mathcal{C})$ . Moreover, this injection becomes a bijection if $p_*$ is dense.
        \item If $G$ is torsion-free, then $\underline{p_*}$ preserves indecomposable objects in $\underline{D}^{\mathcal{S}}(\mathrm{mod}\,\mathcal{C})$, and $\underline{p_*}X\cong\underline{p_*}Y$ for indecomposable $X,Y$ if and only if $X\cong gY$ for some $g\in G$. Moreover, $\underline{p_*}$ induces an injection
        $$\bigl(\mathrm{ind}\,\underline{D}^{\mathcal{S}}(\mathrm{mod}\,\mathcal{C})\bigr)/G\hookrightarrow\mathrm{ind}\,\underline{D}^{\mathcal{S}}(\mathrm{mod}(\mathcal{C}/G)),$$
        where the left-hand side denotes the set of $G$-orbits of $\mathrm{ind}\,\underline{D}^{\mathcal{S}}(\mathrm{mod}\,\mathcal{C})$. Moreover, this injection becomes a bijection if $\underline{p_*}$ is dense.
    \end{enumerate}
\end{lem}
\begin{proof}
    (a) It follows from the fact that the quotient by cohomology-projectives gives a bijection from the indecomposables of $D^{\mathcal{S}}(\mathrm{mod}\,\mathcal{C})$ other than the stalk projectives $P[-i]$, with $P\in\mathrm{ind}(\mathrm{proj}\,\mathcal{C})$ and $i\in\mathcal{S}$, to those of $\underline{D}^{\mathcal{S}}(\mathrm{mod}\,\mathcal{C})$.\\
    \noindent (b) It follows from the fully faithful embedding $D^{[-n+1,0]}(\mathrm{mod}\,\mathcal{C})\subseteq D^{[-m+1,0]}(\mathrm{mod}\,\mathcal{C})$.\\
    \noindent (c) It follows from Proposition \ref{prop:derivedpushdown} (b).\\
    \noindent (d) It follows by (c) since the functor $p_*$ reflects projective modules by Proposition \ref{prop:pushdownprojectives}, and hence reflects cohomology-projectives.
\end{proof}

\begin{lem}\label{lem:Homfiniteorbits}
    Let $\mathcal{X}$ and $\mathcal{Y}$ be additive categories and $G$ a group acting on $\mathcal{X}$ by automorphisms. Assume that $\mathcal{Y}$ is Hom-finite and let $F:\mathcal{X}\rightarrow\mathcal{Y}$ be a $G$-precovering. Then, for any $X,Y\in\mathcal{X}$, there exist only finitely many $g\in G$ such that $\mathcal{X}(X,gY)\neq0$. In particular, if $G=\langle\phi\rangle\cong\mathbb{Z}$, then no nonzero object $X\in\mathcal{X}$ is isomorphic to $\phi^rX$ for some $r\neq0$.
\end{lem}
\begin{proof}
    The direct sum $\bigoplus_{g\in G}\mathcal{X}(X,gY)$ is isomorphic to the finite-dimensional space $\mathcal{Y}(FX,FY)$, and hence the assertions hold.
\end{proof}

\begin{lem}\label{lem:Dynkinfiniteorbits}
    Let $Q$ be a Dynkin quiver and $\theta$ a triangle autoequivalence of $D^b(\mathrm{mod}\,kQ)$. If no nonzero object is periodic under $\theta$, then $\mathrm{ind}\,D^b(\mathrm{mod}\,kQ)$ has only finitely many $\langle\theta\rangle$-orbits.
\end{lem}
\begin{proof}
    Since $\mathrm{mod}\,kQ$ is representation-finite, we can take a complete set of representatives $M_1,\ldots,M_t$ of $\mathrm{ind}(\mathrm{mod}\,kQ)$. Then, since $kQ$ is hereditary, every indecomposable object of $D^b(\mathrm{mod}\,kQ)$ is isomorphic to $M_i[j]$ for some $1\leq i\leq t$ and $j\in\mathbb{Z}$. The functor $\theta$ permutes the finitely many shift orbits of these objects. Hence, there exist $r\in\mathbb{Z}_{>0}$ and $d_1,\ldots,d_t\in\mathbb{Z}$ such that $\theta^rM_i\cong M_i[d_i]$ for every $i$. Each $d_i$ is nonzero by the non-periodicity assumption. Then, every indecomposable is in the $\langle\theta^r\rangle$-orbit of one of the finitely many objects $M_i[j]$ with $0\leq j<|d_i|$. Therefore, the assertion follows.
\end{proof}

\begin{prop}\label{prop:Dynkinpushdowndense}
    Assume that $\mathcal{C}$ has a Serre functor and that $G\cong\mathbb{Z}$ acts admissibly on $\mathcal{C}$ with finitely many orbits on $\mathrm{ind}\,\mathcal{C}$. If there exists a triangle equivalence
    $$\underline{D}^{[-m+1,0]}(\mathrm{mod}\,\mathcal{C})\simeq D^b(\mathrm{mod}\,kQ)$$
    for a Dynkin quiver $Q$, then the push-down functor
    $$p_*:D^{[-m+1,0]}(\mathrm{mod}\,\mathcal{C})
    \to D^{[-m+1,0]}(\mathrm{mod}(\mathcal{C}/G))$$
    is dense and $D^{[-m+1,0]}(\mathrm{mod}(\mathcal{C}/G))$ is indecomposable-finite.
\end{prop}
\begin{proof}
    By applying Lemma \ref{lem:Homfiniteorbits} to the $G$-precovering functor
    $$\underline{p_*}:\underline{D}^{[-m+1,0]}(\mathrm{mod}\,\mathcal{C})\to\underline{D}^{[-m+1,0]}(\mathrm{mod}(\mathcal{C}/G)),$$
    it follows that the induced action on $D^b(\mathrm{mod}\,kQ)$ has no nonzero periodic objects. Lemma \ref{lem:Dynkinfiniteorbits} shows that there exist only finitely many $G$-orbits of $\mathrm{ind}\,\underline{D}^{[-m+1,0]}(\mathrm{mod}\,\mathcal{C})$. These are identified with the $G$-orbits of indecomposables of $D^{[-m+1,0]}(\mathrm{mod}\,\mathcal{C})$ that are not cohomology-projective. The remaining indecomposables are $P[i]$, where $P\in\mathrm{ind}(\mathrm{proj}\,\mathcal{C})$ and $0\leq i<m$, which have only finitely many $G$-orbits as well. Thus, by Lemma \ref{lem:finitenessandorbits} (c), the image of $p_*$ has only finitely many isoclasses of indecomposable objects.\\
    \indent Proposition \ref{prop:pushdownARcomponents} shows that this image in $\mathrm{ind}\,D^{[-m+1,0]}(\mathrm{mod}(\mathcal{C}/G))$ forms a finite union of Auslander--Reiten components. Moreover, every indecomposable cohomology-projective over $\mathcal{C}/G$ lies in the essential image of $p_*$ by Proposition \ref{prop:pushdownprojectives}, since $p_*$ commutes with shifts. By (\ref{eq:baseorbitbijection}), the finite orbit assumption implies that $\mathrm{mod}(\mathcal{C}/G)$ is equivalent to the module category of a finite-dimensional selfinjective algebra. Each component in the union is bounded, since it has only finitely many vertices. Therefore, by \cite[Theorem 3.19]{MP}, every indecomposable in $D^{[-m+1,0]}(\mathrm{mod}(\mathcal{C}/G))$ lies in the image, proving both density and indecomposable-finiteness.
\end{proof}

\begin{prop}\label{prop:pushdowninfinite}
    Assume that $\mathcal{C}$ has a Serre functor and that $G$ is torsion-free. Let $\mathcal{S}$ be a nonempty finite subset of $\mathbb{Z}$. Suppose that there exists a triangle equivalence
    $$\underline{D}^{\mathcal{S}}(\mathrm{mod}\,\mathcal{C})\simeq D^b(\mathrm{mod}\,\Lambda)$$
    for a representation-infinite finite-dimensional $k$-algebra $\Lambda$. Then $D^{\mathcal{S}}(\mathrm{mod}(\mathcal{C}/G))$ is indecomposable-infinite.
\end{prop}
\begin{proof}
    Transport the $G$-action through the given equivalence. For every nonzero $\Lambda$-module $M$, we have
    $$D^b(\mathrm{mod}\,\Lambda)(\Lambda,M)=\mathrm{Hom}_\Lambda(\Lambda,M)\cong M\neq0.$$
    Hence, by applying Lemma \ref{lem:Homfiniteorbits} to the $G$-precovering functor
    $$\underline{p_*}:\underline{D}^\mathcal{S}(\mathrm{mod}\,\mathcal{C})\to\underline{D}^\mathcal{S}(\mathrm{mod}(\mathcal{C}/G)),$$
    we can deduce that each $G$-orbit in $D^b(\mathrm{mod}\,\Lambda)$ contains only finitely many isoclasses of $\Lambda$-modules. Since $\Lambda$ is representation-infinite, $\mathrm{ind}\,D^b(\mathrm{mod}\,\Lambda)$ has infinitely many $G$-orbits, and so does $\mathrm{ind}\,\underline{D}^{\mathcal{S}}(\mathrm{mod}\,\mathcal{C})$. Thus, $\underline{D}^{\mathcal{S}}(\mathrm{mod}(\mathcal{C}/G))$ is indecomposable-infinite by Lemma \ref{lem:finitenessandorbits} (d). Therefore, $D^{\mathcal{S}}(\mathrm{mod}(\mathcal{C}/G))$ is also indecomposable-infinite.
\end{proof}

\section{Indecomposable-finiteness of $m$-extended module categories of finite-dimensional selfinjective algebras}

In this section, we determine when $\#\mathrm{ind}\,D^{[-m+1,0]}(\mathrm{mod}\,\Lambda)<\infty$ for $m\in\mathbb{Z}_{\geq1}$ and a finite-dimensional selfinjective algebra $\Lambda$ over an algebraically closed field $k$. By considering the block decomposition, we may assume that $\Lambda$ is connected, and we may omit the semisimple case, which is immediate. First, we see that derived equivalences imply equivalences of $m$-extended stable categories.

\begin{prop}\label{prop:dereq}
    Let $\Lambda$ and $\Gamma$ be selfinjective algebras and $\mathcal{S}$ a nonempty finite subset of $\mathbb{Z}$. If $\Lambda$ and $\Gamma$ are derived equivalent, then $\underline{D}^\mathcal{S}(\mathrm{mod}\,\Lambda)$ and $\underline{D}^\mathcal{S}(\mathrm{mod}\,\Gamma)$ are triangle equivalent.
\end{prop}
\begin{proof}
    The proof is obtained by applying the argument of \cite[Lemma 12.35, Theorem 12.37 and Corollary 12.38]{B}.
\end{proof}

\noindent Therefore, we have only to examine representatives of derived equivalence classes of finite-dimensional selfinjective algebras.

\subsection{Case: $m=1,2$}

\noindent We first consider the case $m=1$, that is, the classification of derived equivalence classes of finite-dimensional representation-finite selfinjective algebras. This classification was obtained by Asashiba \cite[Theorem 2.2]{A1}. We now consider the case $m=2$. We assume that $\Lambda$ is representation-finite since if not, then $D^{[-1,0]}(\mathrm{mod}\,\Lambda)$ is indecomposable-infinite. Let $M$ be the basic additive generator of $\underline{\mathrm{mod}}\,\Lambda$. The algebra $\mathrm{End}_{\underline{\mathrm{mod}}\,\Lambda}(M)$ is called the \emph{stable Auslander algebra} of $\Lambda$. By Theorem \ref{thm:twoextendedfunctorcategory}, the 2-extended module category $D^{[-1,0]}(\mathrm{mod}\,\Lambda)$ is indecomposable-finite if and only if $\mathrm{mod}(\underline{\mathrm{mod}}\,\Lambda)\simeq \mathrm{mod}\,\mathrm{End}_{\underline{\mathrm{mod}}\,\Lambda}(M)$ is indecomposable-finite if and only if the stable Auslander algebra of $\Lambda$ is representation-finite. The following proposition gives a criterion for this.

\begin{prop}\label{prop:stAusrepfin}
    The stable Auslander algebra of $\Lambda$ is representation-finite if and only if the tree type of the stable Auslander--Reiten quiver of $\Lambda$ is $A_1,A_2,A_3$ or $A_4$.
\end{prop}
\begin{proof}
    By \cite[Theorem 7.8]{HM}, the assertion holds when $\Lambda$ is standard. When $\Lambda$ is nonstandard, we know that the characteristic of $k$ is 2, the stable Auslander--Reiten quiver of $\Lambda$ is $\mathbb{Z}D_{3r}/\langle\tau^{2r-1}\rangle$ for $r\in\mathbb{Z}_{\geq2}$, and $\mathrm{ind}(\underline{\mathrm{mod}}\,\Lambda)$ is not equivalent to its mesh category $\mathcal{M}:=k(\mathbb{Z}D_{3r}/\langle\tau^{2r-1}\rangle)$ (see \cite[Theorem (a)]{R}). Put $\mathcal{T}=\mathrm{ind}(\underline{\mathrm{mod}}\,\Lambda)$. The descriptions of the relations give an equivalence $$\mathcal{T}/\mathrm{rad}_\mathcal{T}^3\simeq \mathcal{M}/\mathrm{rad}_\mathcal{M}^3,$$
    where $\mathrm{rad}_\mathcal{T}$ and $\mathrm{rad}_\mathcal{M}$ are the radicals of $\mathcal{T}$ and $\mathcal{M}$, respectively (see \cite[Section 3.3]{R}). The category $\mathcal{M}/\mathrm{rad}_\mathcal{M}^3$ has an ideal quotient $R$ given by the following quiver with relations
    $$
    
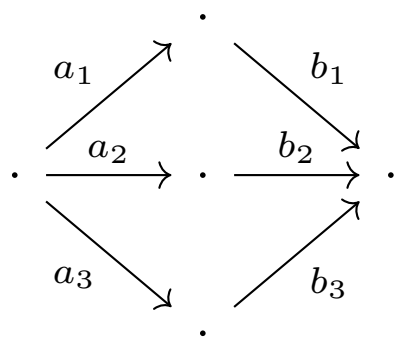
\begin{tikzcd}
         & \cdot \ar[rd,"b_1"] & \\
        \cdot \ar[ru,"a_1"] \rar["a_2"] \ar[rd,"a_3"'] & \cdot \rar["b_2"] & \cdot \\
         & \cdot \ar[ru,"b_3"'] & 
    \end{tikzcd}
    \qquad (b_1a_1+b_2a_2+b_3a_3=0).
    $$
    We can construct a 1-parameter family of pairwise nonisomorphic indecomposable $R$-modules as follows
    $$
    
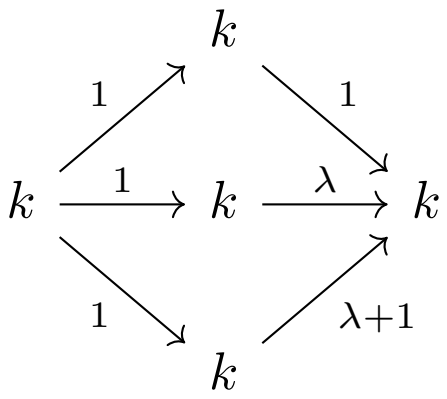
\begin{tikzcd}
         & k \ar[rd,"1"] & \\
        k \ar[ru,"1"] \rar["1"] \ar[rd,"1"'] & k \rar["\lambda"] & k \\
         & k \ar[ru,"\lambda+1"'] & 
    \end{tikzcd}
    \qquad (\lambda\in k).
    $$
    Inflation along these quotient functors, together with the displayed equivalence, gives a fully faithful functor $\mathrm{mod}\,R\rightarrow\mathrm{mod}\,\mathcal{T}$. Thus, $\mathrm{mod}\,\mathcal{T}\simeq\mathrm{mod}(\underline{\mathrm{mod}}\,\Lambda)$ is indecomposable-infinite, which means that the stable Auslander algebra of $\Lambda$ is representation-infinite.
\end{proof}

\begin{prop}\label{prop:2extfinite}
    The number of isoclasses of indecomposable objects of $D^{[-1,0]}(\mathrm{mod}\,\Lambda)$ is finite if and only if the tree type of the stable Auslander--Reiten quiver of $\Lambda$ is $A_1,A_2,A_3$ or $A_4$.
\end{prop}
\begin{proof}
    By Theorem \ref{thm:twoextendedfunctorcategory}, we have an equivalence 
    $$D^{[-1,0]}(\mathrm{mod}\,\Lambda)/[\mathrm{mod}\,\Lambda[1]\oplus\mathrm{mod}\,\Lambda]\simeq\mathrm{mod}(\underline{\mathrm{mod}}\,\Lambda).$$
    Since $D^{[-1,0]}(\mathrm{mod}\,\Lambda)$ is Krull--Schmidt and $\Lambda$ is representation-finite, $D^{[-1,0]}(\mathrm{mod}\,\Lambda)$ is\linebreak indecomposable-finite if and only if $D^{[-1,0]}(\mathrm{mod}\,\Lambda)/[\mathrm{mod}\,\Lambda[1]\oplus\mathrm{mod}\,\Lambda]\simeq\mathrm{mod}(\underline{\mathrm{mod}}\,\Lambda)$ is\linebreak indecomposable-finite. Therefore, Proposition \ref{prop:stAusrepfin} proves the assertion.
\end{proof}

\subsection{Case: $m\geq3$}

\noindent To treat the case $m\geq3$, we can assume that the tree type of the stable Auslander--Reiten quiver of $\Lambda$ is $A_1,A_2,A_3$ or $A_4$ by Proposition \ref{prop:2extfinite}. In this case, $\Lambda$ is derived equivalent to an orbit algebra $\widehat{kQ}/\langle\phi\rangle$, where $Q$ is a quiver of type $A_1,A_2,A_3$ or $A_4$ and $\langle\phi\rangle\cong\mathbb{Z}$ acts admissibly with finitely many orbits on $\mathrm{ind}\,\widehat{kQ}$ (see \cite[Theorem 2.2 and Subsections 2.4.1 and 2.5]{A1}). Moreover, the tree type of the stable Auslander--Reiten quiver of $\Lambda$ is the same as that of $Q$ (see \cite[Section 2.5]{A1}). By Proposition \ref{prop:dereq} and Lemma \ref{lem:finitenessandorbits} (a), for every $m\geq1$ we have
\begin{equation}\label{eq:derivedinvariancefiniteness}
\begin{aligned}
    \#\mathrm{ind}\,D^{[-m+1,0]}(\mathrm{mod}\,\Lambda)<\infty
    \quad\Longleftrightarrow\quad
    \#\mathrm{ind}\,D^{[-m+1,0]}(\mathrm{mod}\,\widehat{kQ}/\langle\phi\rangle)<\infty.
\end{aligned}
\end{equation}

\noindent By Corollary \ref{cor:extendedHappel}, for any orientation of a quiver $Q$ of type $A_n$, there exist triangle equivalences
\begin{equation}\label{eq:orientationextendedHappel}
    \underline{D}^{[-m+1,0]}(\mathrm{mod}\,\widehat{kQ})\simeq D^b(\mathrm{mod}(kQ\otimes_k k\vec{A}_m))\simeq D^b(\mathrm{mod}\,R_{n,m}),
\end{equation}

\noindent where $R_{n,m}$ denotes the tensor product $k\vec{A}_n\otimes_k k\vec{A}_m$. Thus, by Propositions \ref{prop:Dynkinpushdowndense} and \ref{prop:pushdowninfinite}, we can determine when $D^{[-m+1,0]}(\mathrm{mod}\,\Lambda)$ is indecomposable-finite from the representation theory of $R_{n,m}$.

\begin{prop}\label{prop:rectangularderivedtypes}
    The following statements hold.
    \begin{enumerate}
        \item For $m=1,2,3,4$, the algebra $R_{2,m}$ is derived equivalent to a path algebra of a Dynkin quiver of type $A_2,D_4,E_6,E_8$, respectively.
        \item If $n\geq2$ and $m\geq5$, or if $n,m\geq3$, then $R_{n,m}$ is representation-infinite.
    \end{enumerate}
\end{prop}
\begin{proof}
    (a) It follows from \cite[Proposition 5.1 (iv), Theorem 6.1 and Table 3]{KLM}.\\
    (b) The case $n=2$, $m\geq5$ follows from \cite[Corollary 3.2]{MW}, and the case $n,m\geq3$ follows from \cite[Theorem 3.11 (3)]{MW}, for example.
\end{proof}

\begin{prop}\label{prop:mgeq3fin}
    Let $\Delta$ be the tree type of the stable Auslander--Reiten quiver of $\Lambda$. Then the following hold.
    \begin{enumerate}
        \item If $\Delta=A_1$, then $D^{[-m+1,0]}(\mathrm{mod}\,\Lambda)$ is indecomposable-finite for all $m\geq1$.
        \item If $\Delta=A_2$, then $D^{[-m+1,0]}(\mathrm{mod}\,\Lambda)$ is indecomposable-finite for $1\leq m\leq4$.
    \end{enumerate}
\end{prop}
\begin{proof}
    By (\ref{eq:derivedinvariancefiniteness}), we may replace $\Lambda$ by $\widehat{kQ}/\langle\phi\rangle$. If $Q$ has type $A_1$, then $R_{1,m}=k\vec{A}_m$. If $Q$ has type $A_2$ and $1\leq m\leq4$, then, by Proposition \ref{prop:rectangularderivedtypes} (a), the bounded derived category $D^b(\mathrm{mod}\,R_{2,m})$ is equivalent to that of a Dynkin path algebra. Thus, by applying Proposition \ref{prop:Dynkinpushdowndense} to the equivalence (\ref{eq:orientationextendedHappel}) and $G=\langle\phi\rangle$, the assertions follow.
\end{proof}

\begin{prop}\label{prop:mgeq3inf}
    Let $\Delta$ be the tree type of the stable Auslander--Reiten quiver of $\Lambda$. Then the following hold.
    \begin{enumerate}
        \item If $\Delta=A_2$, then $D^{[-m+1,0]}(\mathrm{mod}\,\Lambda)$ is indecomposable-infinite for all $m\geq5$.
        \item If $\Delta=A_3,\,A_4$, then $D^{[-m+1,0]}(\mathrm{mod}\,\Lambda)$ is indecomposable-infinite for $m\geq3$.
    \end{enumerate}
\end{prop}
\begin{proof}
    By (\ref{eq:derivedinvariancefiniteness}), it suffices to consider $\widehat{kQ}/\langle\phi\rangle$. Assume that a quiver $Q$ has type $A_n$. In either case, $R_{n,m}$ is representation-infinite by Proposition \ref{prop:rectangularderivedtypes} (b). Therefore, by applying Proposition \ref{prop:pushdowninfinite} to the equivalence (\ref{eq:orientationextendedHappel}) and $G=\langle\phi\rangle$, the assertions follow.
\end{proof}

\begin{thm}\label{thm:classification}
Let $\Lambda$ be a finite-dimensional connected non-semisimple selfinjective algebra over an algebraically closed field, and let $m\geq2$. Then $D^{[-m+1,0]}(\mathrm{mod}\,\Lambda)$ is indecomposable-finite if and only if $\Lambda$ is representation-finite and its stable Auslander--Reiten quiver has one of the following tree types:
\begin{center}
\begin{tabular}{c|c}
$m$ & Tree type \\ \hline
$2$ & $A_1,A_2,A_3,A_4$ \\
$3,4$ & $A_1,A_2$ \\
$m\geq5$ & $A_1$
\end{tabular}
\end{center}
\end{thm}
\begin{proof}
    If $D^{[-m+1,0]}(\mathrm{mod}\,\Lambda)$ is indecomposable-finite, then $\Lambda$ is representation-finite by Lemma \ref{lem:finitenessandorbits} (b) since $\mathrm{mod}\,\Lambda$ is identified with the 1-extended module category $D^{\{0\}}(\mathrm{mod}\,\Lambda)$. Therefore, the assertion follows from Propositions \ref{prop:2extfinite}, \ref{prop:mgeq3fin} and \ref{prop:mgeq3inf}.
\end{proof}

\begin{rem}
    Rundsveen \cite[Theorem 5.10]{Run} determined when the $m$-extended module category of a selfinjective Nakayama algebra is indecomposable-finite. The proof uses computations of cohomological dimension vectors for linear Nakayama algebras and transfers the resulting classification to the cyclic case via coverings. Theorem \ref{thm:classification} extends this classification to finite-dimensional selfinjective algebras using an extended version of Happel's equivalence (Corollary \ref{cor:extendedHappel}) and covering techniques.
\end{rem}

\subsection{Examples}

We conclude with some examples illustrating our results. In the following figures, the repetitive algebra $\widehat{k\vec{A}_n}$ is identified with $k[\cdots\xrightarrow{a}-1\xrightarrow{a}0\xrightarrow{a}1\xrightarrow{a}\cdots]/(a^{n+1})$. The cohomology-projectives are written in red, and the rightmost term of each complex is in degree zero.\\

\newsavebox{\quiverreferencebox}
\sbox{\quiverreferencebox}{%
\begin{tikzpicture}[
    x=1.1cm,
    y=2cm,
    obj/.style={
        font=\Large,
        inner sep=1.2pt
    },
    arr/.style={
        -{Stealth[length=2.0mm,width=1.4mm]},
        line width=.55pt
    }
]

\node[obj] (U1) at (2,7) {$\textcolor{red}{\vct{5\\6\\7\\8}[1]}$};
\node[obj] (U2) at (22,7) {$\textcolor{red}{\vct{0\\1\\2\\3}}$};
\node[obj] (U3) at (26,7) {$\textcolor{red}{\vct{3\\4\\5\\6}[1]}$};
\node[obj] at (0,7) {$\cdots$};
\node[obj] at (24,7) {$\cdots$};

\node[obj] (A0) at (0,6) {};
\node[obj] (A1) at (4,6) {$\vct{5\\6\\7}[1]$};
\node[obj] (A2) at (8,6) {$3$};
\node[obj] (A3) at (12,6) {$\mobj{\vct{3\\4\\5\\6}}{\vct{2\\3\\4\\5}}$};
\node[obj] (A4) at (16,6) {$5[1]$};
\node[obj] (A5) at (20,6) {$\vct{1\\2\\3}$};
\node[obj] (A6) at (24,6) {$\mobj{\vct{3\\4\\5\\6}}{\vct{0\\1\\2\\3}}$};
\node[obj] (A7) at (28,6) {$\vct{3\\4\\5}[1]$};

\node[obj] at (2,6) {$\cdots$};
\node[obj] at (6,6)  {$\cdots$};
\node[obj] at (10,6)  {$\cdots$};
\node[obj] at (14,6) {$\cdots$};
\node[obj] at (18,6) {$\cdots$};
\node[obj] at (22,6) {$\cdots$};
\node[obj] at (26,6) {$\cdots$};
\node[obj] at (30,6) {$\cdots$};

\node[obj] (B1) at (2,5) {$\mobj{\vct{5\\6\\7}}{\vct{2\\3\\4\\5}}$};
\node[obj] (B2) at (6,5) {$\mobj{\vct{4\\5\\6\\7}}{\vct{3\\4}}$};
\node[obj] (B3) at (10,5) {$\mobj{\vct{4\\5\\6}}{\vct{2\\3\\4\\5}}$};
\node[obj] (B4) at (14,5) {$\mobj{\vct{3\\4\\5\\6}}{\vct{2\\3\\4}}$};
\node[obj] (B5) at (18,5) {$\mobj{\vct{4\\5}}{\vct{1\\2\\3\\4}}$};
\node[obj] (B6) at (22,5) {$\mobj{\vct{3\\4\\5\\6}}{\vct{1\\2\\3}}$};
\node[obj] (B7) at (26,5) {$\mobj{\vct{3\\4\\5}}{\vct{0\\1\\2\\3}}$};
\node[obj] (B8) at (30,5) {};

\node[obj] at (0,5)  {$\cdots$};
\node[obj] at (4,5)  {$\cdots$};
\node[obj] at (8,5)  {$\cdots$};
\node[obj] at (12,5) {$\cdots$};
\node[obj] at (16,5) {$\cdots$};
\node[obj] at (20,5) {$\cdots$};
\node[obj] at (24,5) {$\cdots$};
\node[obj] at (28,5) {$\cdots$};

\node[obj] (C0) at (0,4) {};
\node[obj] (C1) at (4,4) {$\mobj{\vct{4\\5\\6\\7}}{\vct{2\\3\\4\\5}\oplus\vct{3\\4}}$};
\node[obj] (C2) at (8,4) {$\mobj{\vct{4\\5\\6\\7}\oplus\vct{5\\6}}{\vct{2\\3\\4\\5}}$};
\node[obj] (C3) at (12,4) {$\mobj{\vct{4\\5\\6}}{\vct{2\\3\\4}}$};
\node[obj] (C4) at (16,4) {$\mobj{\vct{3\\4\\5\\6}}{\vct{1\\2\\3\\4}\oplus\vct{2\\3}}$};
\node[obj] (C5) at (20,4) {$\mobj{\vct{3\\4\\5\\6}\oplus\vct{4\\5}}{\vct{1\\2\\3\\4}}$};
\node[obj] (C6) at (24,4) {$\mobj{\vct{3\\4\\5}}{\vct{1\\2\\3}}$};
\node[obj] (C7) at (28,4) {$\mobj{\vct{2\\3\\4\\5}}{\vct{0\\1\\2\\3}\oplus\vct{1\\2}}$};

\node[obj] at (2,4) {$\cdots$};
\node[obj] at (6,4)  {$\cdots$};
\node[obj] at (10,4)  {$\cdots$};
\node[obj] at (14,4) {$\cdots$};
\node[obj] at (18,4) {$\cdots$};
\node[obj] at (22,4) {$\cdots$};
\node[obj] at (26,4) {$\cdots$};
\node[obj] at (30,4) {$\cdots$};

\node[obj] (D1) at (2,3) {$\vct{3\\4}$};
\node[obj] (D2) at (6,3) {$\mobj{\vct{4\\5\\6\\7}}{\vct{2\\3\\4\\5}}$};
\node[obj] (D3) at (10,3) {$\vct{5\\6}[1]$};
\node[obj] (D4) at (14,3) {$\vct{2\\3}$};
\node[obj] (D5) at (18,3) {$\mobj{\vct{3\\4\\5\\6}}{\vct{1\\2\\3\\4}}$};
\node[obj] (D6) at (22,3) {$\vct{4\\5}[1]$};
\node[obj] (D7) at (26,3) {$\vct{1\\2}$};
\node[obj] (D8) at (30,3) {};

\node[obj] at (0,3)  {$\cdots$};
\node[obj] at (4,3)  {$\cdots$};
\node[obj] at (8,3)  {$\cdots$};
\node[obj] at (12,3) {$\cdots$};
\node[obj] at (16,3) {$\cdots$};
\node[obj] at (20,3) {$\cdots$};
\node[obj] at (24,3) {$\cdots$};
\node[obj] at (28,3) {$\cdots$};

\node[obj] (E1) at (2,2) {$\mobj{\vct{4\\5\\6\\7}}{\vct{3\\4\\5}}$};
\node[obj] (E2) at (6,2) {$\mobj{\vct{5\\6}}{\vct{2\\3\\4\\5}}$};
\node[obj] (E3) at (10,2) {$\mobj{\vct{4\\5\\6\\7}}{\vct{2\\3\\4}}$};
\node[obj] (E4) at (14,2) {$\mobj{\vct{4\\5\\6}}{\vct{1\\2\\3\\4}}$};
\node[obj] (E5) at (18,2) {$\mobj{\vct{3\\4\\5\\6}}{\vct{2\\3}}$};
\node[obj] (E6) at (22,2) {$\mobj{\vct{3\\4\\5}}{\vct{1\\2\\3\\4}}$};
\node[obj] (E7) at (26,2) {$\mobj{\vct{2\\3\\4\\5}}{\vct{1\\2\\3}}$};
\node[obj] (E8) at (30,2) {};

\node[obj] at (0,2)  {$\cdots$};
\node[obj] at (4,2)  {$\cdots$};
\node[obj] at (8,2)  {$\cdots$};
\node[obj] at (12,2) {$\cdots$};
\node[obj] at (16,2) {$\cdots$};
\node[obj] at (20,2) {$\cdots$};
\node[obj] at (24,2) {$\cdots$};
\node[obj] at (28,2) {$\cdots$};

\node[obj] (F0) at (0,1) {};
\node[obj] (F1) at (4,1) {$6[1]$};
\node[obj] (F2) at (8,1) {$\vct{2\\3\\4}$};
\node[obj] (F3) at (12,1) {$\mobj{\vct{4\\5\\6\\7}}{\vct{1\\2\\3\\4}}$};
\node[obj] (F4) at (16,1) {$\vct{4\\5\\6}[1]$};
\node[obj] (F5) at (20,1) {$2$};
\node[obj] (F6) at (24,1) {$\mobj{\vct{2\\3\\4\\5}}{\vct{1\\2\\3\\4}}$};
\node[obj] (F7) at (28,1) {$4[1]$};

\node[obj] at (2,1) {$\cdots$};
\node[obj] at (6,1)  {$\cdots$};
\node[obj] at (10,1)  {$\cdots$};
\node[obj] at (14,1) {$\cdots$};
\node[obj] at (18,1) {$\cdots$};
\node[obj] at (22,1) {$\cdots$};
\node[obj] at (26,1) {$\cdots$};
\node[obj] at (30,1) {$\cdots$};

\node[obj] (L1) at (10,0) {$\textcolor{red}{\vct{1\\2\\3\\4}}$};
\node[obj] (L2) at (14,0) {$\textcolor{red}{\vct{4\\5\\6\\7}[1]}$};

\node[obj] at (12,0)  {$\cdots$};

\draw[arr, shorten <= 6mm] (A0) -- (U1);
\draw[arr] (U1) -- (A1);
\draw[arr] (A5) -- (U2);
\draw[arr] (U2) -- (A6);
\draw[arr] (A6) -- (U3);
\draw[arr] (U3) -- (A7);

\draw[arr, shorten <= 6mm] (A0) -- (B1);
\draw[arr] (B1) -- (A1);
\draw[arr] (A1) -- (B2);
\draw[arr] (B2) -- (A2);
\draw[arr] (A2) -- (B3);
\draw[arr] (B3) -- (A3);
\draw[arr] (A3) -- (B4);
\draw[arr] (B4) -- (A4);
\draw[arr] (A4) -- (B5);
\draw[arr] (B5) -- (A5);
\draw[arr] (A5) -- (B6);
\draw[arr] (B6) -- (A6);
\draw[arr] (A6) -- (B7);
\draw[arr] (B7) -- (A7);
\draw[arr, shorten >= 6mm] (A7) -- (B8);

\draw[arr, shorten <= 6mm] (C0) -- (B1);
\draw[arr] (B1) -- (C1);
\draw[arr] (C1) -- (B2);
\draw[arr] (B2) -- (C2);
\draw[arr] (C2) -- (B3);
\draw[arr] (B3) -- (C3);
\draw[arr] (C3) -- (B4);
\draw[arr] (B4) -- (C4);
\draw[arr] (C4) -- (B5);
\draw[arr] (B5) -- (C5);
\draw[arr] (C5) -- (B6);
\draw[arr] (B6) -- (C6);
\draw[arr] (C6) -- (B7);
\draw[arr] (B7) -- (C7);
\draw[arr, shorten >= 6mm] (C7) -- (B8);

\draw[arr, shorten <= 6mm] (C0) -- (D1);
\draw[arr] (D1) -- (C1);
\draw[arr] (C1) -- (D2);
\draw[arr] (D2) -- (C2);
\draw[arr] (C2) -- (D3);
\draw[arr] (D3) -- (C3);
\draw[arr] (C3) -- (D4);
\draw[arr] (D4) -- (C4);
\draw[arr] (C4) -- (D5);
\draw[arr] (D5) -- (C5);
\draw[arr] (C5) -- (D6);
\draw[arr] (D6) -- (C6);
\draw[arr] (C6) -- (D7);
\draw[arr] (D7) -- (C7);
\draw[arr, shorten >= 6mm] (C7) -- (D8);

\draw[arr, shorten <= 6mm] (C0) -- (E1);
\draw[arr] (E1) -- (C1);
\draw[arr] (C1) -- (E2);
\draw[arr] (E2) -- (C2);
\draw[arr] (C2) -- (E3);
\draw[arr] (E3) -- (C3);
\draw[arr] (C3) -- (E4);
\draw[arr] (E4) -- (C4);
\draw[arr] (C4) -- (E5);
\draw[arr] (E5) -- (C5);
\draw[arr] (C5) -- (E6);
\draw[arr] (E6) -- (C6);
\draw[arr] (C6) -- (E7);
\draw[arr] (E7) -- (C7);
\draw[arr, shorten >= 6mm] (C7) -- (E8);

\draw[arr, shorten <= 6mm] (F0) -- (E1);
\draw[arr] (E1) -- (F1);
\draw[arr] (F1) -- (E2);
\draw[arr] (E2) -- (F2);
\draw[arr] (F2) -- (E3);
\draw[arr] (E3) -- (F3);
\draw[arr] (F3) -- (E4);
\draw[arr] (E4) -- (F4);
\draw[arr] (F4) -- (E5);
\draw[arr] (E5) -- (F5);
\draw[arr] (F5) -- (E6);
\draw[arr] (E6) -- (F6);
\draw[arr] (F6) -- (E7);
\draw[arr] (E7) -- (F7);
\draw[arr, shorten >= 6mm] (F7) -- (E8);

\draw[arr] (F2) -- (L1);
\draw[arr] (L1) -- (F3);
\draw[arr] (F3) -- (L2);
\draw[arr] (L2) -- (F4);

\end{tikzpicture}
}
\pgfmathsetmacro{\quiverexamplescale}{1.5*(\the\paperwidth-4cm)/\the\wd\quiverreferencebox}

\begin{figure}[H]
\centering
\scalebox{\quiverexamplescale}{%
\begin{tikzpicture}[
    x=1cm,
    y=1.45cm,
    obj/.style={
        font=\Large,
        inner sep=1.2pt
    },
    arr/.style={
        -{Stealth[length=2.0mm,width=1.4mm]},
        line width=.55pt
    }
]

\node[obj] (U1) at (2,4) {$\textcolor{red}{\vct{3\\4}[1]}$};
\node[obj] (U2) at (10,4) {$\textcolor{red}{\vct{0\\1}}$};
\node[obj] (U3) at (14,4) {$\textcolor{red}{\vct{1\\2}[1]}$};
\node[obj] at (0,4) {$\cdots$};
\node[obj] at (12,4) {$\cdots$};

\node[obj] (A0) at (0,3) {};
\node[obj] (A1) at (4,3) {$3[1]$};
\node[obj] (A2) at (8,3) {$1$};
\node[obj] (A3) at (12,3) {$\mobj{\vct{1\\2}}{\vct{0\\1}}$};
\node[obj] (A4) at (16,3) {$1[1]$};

\node[obj] at (2,3) {$\cdots$};
\node[obj] at (6,3)  {$\cdots$};
\node[obj] at (10,3)  {$\cdots$};
\node[obj] at (14,3) {$\cdots$};
\node[obj] at (18,3) {$\cdots$};

\node[obj] (B1) at (2,2) {$2$};
\node[obj] (B2) at (6,2) {$\mobj{\vct{2\\3}}{\vct{1\\2}}$};
\node[obj] (B3) at (10,2) {$2[1]$};
\node[obj] (B4) at (14,2) {$0$};
\node[obj] (B5) at (18,2) {};

\node[obj] at (0,2)  {$\cdots$};
\node[obj] at (4,2)  {$\cdots$};
\node[obj] at (8,2)  {$\cdots$};
\node[obj] at (12,2) {$\cdots$};
\node[obj] at (16,2) {$\cdots$};

\node[obj] (L1) at (4,1) {$\textcolor{red}{\vct{1\\2}}$};
\node[obj] (L2) at (8,1) {$\textcolor{red}{\vct{2\\3}[1]}$};
\node[obj] (L3) at (16,1) {$\textcolor{red}{\vct{-1\\0}}$};

\node[obj] at (6,1)  {$\cdots$};
\node[obj] at (18,1)  {$\cdots$};

\draw[arr, shorten <= 6mm] (A0) -- (B1);
\draw[arr] (B1) -- (A1);
\draw[arr] (A1) -- (B2);
\draw[arr] (B2) -- (A2);
\draw[arr] (A2) -- (B3);
\draw[arr] (B3) -- (A3);
\draw[arr] (A3) -- (B4);
\draw[arr] (B4) -- (A4);
\draw[arr, shorten >= 6mm] (A4) -- (B5);

\draw[arr, shorten <= 6mm] (A0) -- (U1);
\draw[arr] (U1) -- (A1);
\draw[arr] (A2) -- (U2);
\draw[arr] (U2) -- (A3);
\draw[arr] (A3) -- (U3);
\draw[arr] (U3) -- (A4);

\draw[arr] (B1) -- (L1);
\draw[arr] (L1) -- (B2);
\draw[arr] (B2) -- (L2);
\draw[arr] (L2) -- (B3);
\draw[arr] (B4) -- (L3);
\draw[arr, shorten >= 6mm] (L3) -- (B5);

\end{tikzpicture}
}
\caption{The Auslander--Reiten quiver of $D^{[-1,0]}\left(\mathrm{mod}\,\widehat{kA_1}\right)$}
\end{figure}

\begin{figure}[H]
\centering
\scalebox{\quiverexamplescale}{%
\begin{tikzpicture}[
    x=.84cm,
    y=1.45cm,
    obj/.style={
        font=\Large,
        inner sep=1.2pt
    },
    arr/.style={
        -{Stealth[length=2.0mm,width=1.4mm]},
        line width=.55pt
    }
]

\node[obj] (U1) at (10,4) {$\textcolor{red}{\vct{0\\1}}$};
\node[obj] (U2) at (14,4) {$\textcolor{red}{\vct{1\\2}[1]}$};
\node[obj] (U3) at (18,4) {$\textcolor{red}{\vct{2\\3}[2]}$};
\node[obj] at (12,4) {$\cdots$};
\node[obj] at (16,4) {$\cdots$};

\node[obj] (A0) at (0,3) {};
\node[obj] (A1) at (4,3) {$4[2]$};
\node[obj] (A2) at (8,3) {$1$};
\node[obj] (A3) at (12,3) {$\mobj{\vct{1\\2}}{\vct{0\\1}}$};
\node[obj] (A4) at (16,3) {$\mobj{\vct{2\\3}}{\vct{1\\2}}[1]$};
\node[obj] (A5) at (20,3) {$2[2]$};

\node[obj] at (2,3) {$\cdots$};
\node[obj] at (6,3)  {$\cdots$};
\node[obj] at (10,3)  {$\cdots$};
\node[obj] at (14,3) {$\cdots$};
\node[obj] at (18,3) {$\cdots$};
\node[obj] at (22,3) {$\cdots$};

\node[obj] (B1) at (2,2) {$3[1]$};
\node[obj] (B2) at (6,2) {$\mobjj{\vct{3\\4}}{\vct{2\\3}}{\vct{1\\2}}$};
\node[obj] (B3) at (10,2) {$2[1]$};
\node[obj] (B4) at (14,2) {$\mobjj{\vct{2\\3}}{\vct{1\\2}}{\vct{0\\1}}$};
\node[obj] (B5) at (18,2) {$1[1]$};
\node[obj] (B6) at (22,2) {};

\node[obj] at (0,2)  {$\cdots$};
\node[obj] at (4,2)  {$\cdots$};
\node[obj] at (8,2)  {$\cdots$};
\node[obj] at (12,2) {$\cdots$};
\node[obj] at (16,2) {$\cdots$};
\node[obj] at (20,2) {$\cdots$};

\node[obj] (C0) at (0,1) {};
\node[obj] (C1) at (4,1) {$\mobj{\vct{2\\3}}{\vct{1\\2}}$};
\node[obj] (C2) at (8,1) {$\mobj{\vct{3\\4}}{\vct{2\\3}}[1]$};
\node[obj] (C3) at (12,1) {$3[2]$};
\node[obj] (C4) at (16,1) {$0$};
\node[obj] (C5) at (20,1) {$\mobj{\vct{0\\1}}{\vct{-1\\0}}$};

\node[obj] at (2,1) {$\cdots$};
\node[obj] at (6,1)  {$\cdots$};
\node[obj] at (10,1)  {$\cdots$};
\node[obj] at (14,1) {$\cdots$};
\node[obj] at (18,1) {$\cdots$};
\node[obj] at (22,1) {$\cdots$};

\node[obj] (L1) at (2,0) {$\textcolor{red}{\vct{1\\2}}$};
\node[obj] (L2) at (6,0) {$\textcolor{red}{\vct{2\\3}[1]}$};
\node[obj] (L3) at (10,0) {$\textcolor{red}{\vct{3\\4}[2]}$};

\node[obj] at (4,0)  {$\cdots$};
\node[obj] at (8,0)  {$\cdots$};

\draw[arr, shorten <= 6mm] (A0) -- (B1);
\draw[arr] (B1) -- (A1);
\draw[arr] (A1) -- (B2);
\draw[arr] (B2) -- (A2);
\draw[arr] (A2) -- (B3);
\draw[arr] (B3) -- (A3);
\draw[arr] (A3) -- (B4);
\draw[arr] (B4) -- (A4);
\draw[arr] (A4) -- (B5);
\draw[arr] (B5) -- (A5);
\draw[arr, shorten >= 6mm] (A5) -- (B6);

\draw[arr, shorten <= 6mm] (C0) -- (B1);
\draw[arr] (B1) -- (C1);
\draw[arr] (C1) -- (B2);
\draw[arr] (B2) -- (C2);
\draw[arr] (C2) -- (B3);
\draw[arr] (B3) -- (C3);
\draw[arr] (C3) -- (B4);
\draw[arr] (B4) -- (C4);
\draw[arr] (C4) -- (B5);
\draw[arr] (B5) -- (C5);
\draw[arr, shorten >= 6mm] (C5) -- (B6);

\draw[arr] (A2) -- (U1);
\draw[arr] (U1) -- (A3);
\draw[arr] (A3) -- (U2);
\draw[arr] (U2) -- (A4);
\draw[arr] (A4) -- (U3);
\draw[arr] (U3) -- (A5);

\draw[arr, shorten <= 6mm] (C0) -- (L1);
\draw[arr] (L1) -- (C1);
\draw[arr] (C1) -- (L2);
\draw[arr] (L2) -- (C2);
\draw[arr] (C2) -- (L3);
\draw[arr] (L3) -- (C3);

\end{tikzpicture}
}
\caption{The Auslander--Reiten quiver of $D^{[-2,0]}\left(\mathrm{mod}\,\widehat{kA_1}\right)$}
\end{figure}

\newgeometry{top=2cm,bottom=2cm,left=2cm,right=2cm}
\begin{landscape}

\begin{figure}
\centering
\scalebox{\quiverexamplescale}{%
\begin{tikzpicture}[
    x=1cm,
    y=1.45cm,
    obj/.style={
        font=\Large,
        inner sep=1.2pt
    },
    arr/.style={
        -{Stealth[length=2.0mm,width=1.4mm]},
        line width=.55pt
    }
]

\node[obj] (U1) at (15,4) {$\textcolor{red}{\vct{0\\1\\2}}$};
\node[obj] (U2) at (19,4) {$\textcolor{red}{\vct{2\\3\\4}[1]}$};
\node[obj] at (17,4) {$\cdots$};

\node[obj] (A1) at (1,3) {$3$};
\node[obj] (A2) at (5,3) {$\mobj{\vct{3\\4\\5}}{\vct{2\\3\\4}}$};
\node[obj] (A3) at (9,3) {$4[1]$};
\node[obj] (A4) at (13,3) {$\vct{1\\2}$};
\node[obj] (A5) at (17,3) {$\mobj{\vct{2\\3\\4}}{\vct{0\\1\\2}}$};
\node[obj] (A6) at (21,3) {$\vct{2\\3}[1]$};
\node[obj] (A7) at (25,3) {$0$};
\node[obj] (A8) at (29,3) {};

\node[obj] at (-1,3) {$\cdots$};
\node[obj] at (3,3)  {$\cdots$};
\node[obj] at (7,3)  {$\cdots$};
\node[obj] at (11,3) {$\cdots$};
\node[obj] at (15,3) {$\cdots$};
\node[obj] at (19,3) {$\cdots$};
\node[obj] at (23,3) {$\cdots$};
\node[obj] at (27,3) {$\cdots$};

\node[obj] (B0) at (-1,2) {};
\node[obj] (B1) at (3,2) {$\mobj{\vct{4\\5}}{\vct{2\\3\\4}}$};
\node[obj] (B2) at (7,2) {$\mobj{\vct{3\\4\\5}}{\vct{2\\3}}$};
\node[obj] (B3) at (11,2) {$\mobj{\vct{3\\4}}{\vct{1\\2\\3}}$};
\node[obj] (B4) at (15,2) {$\mobj{\vct{2\\3\\4}}{\vct{1\\2}}$};
\node[obj] (B5) at (19,2) {$\mobj{\vct{2\\3}}{\vct{0\\1\\2}}$};
\node[obj] (B6) at (23,2) {$\mobj{\vct{1\\2\\3}}{\vct{0\\1}}$};
\node[obj] (B7) at (27,2) {$\mobj{\vct{1\\2}}{\vct{-1\\0\\1}}$};

\node[obj] at (1,2)  {$\cdots$};
\node[obj] at (5,2)  {$\cdots$};
\node[obj] at (9,2)  {$\cdots$};
\node[obj] at (13,2) {$\cdots$};
\node[obj] at (17,2) {$\cdots$};
\node[obj] at (21,2) {$\cdots$};
\node[obj] at (25,2) {$\cdots$};
\node[obj] at (29,2) {$\cdots$};

\node[obj] (C1) at (1,1) {$\mobj{\vct{4\\5\\6}}{\vct{2\\3\\4}}$};
\node[obj] (C2) at (5,1) {$\vct{4\\5}[1]$};
\node[obj] (C3) at (9,1) {$2$};
\node[obj] (C4) at (13,1) {$\mobj{\vct{2\\3\\4}}{\vct{1\\2\\3}}$};
\node[obj] (C5) at (17,1) {$3[1]$};
\node[obj] (C6) at (21,1) {$\vct{0\\1}$};
\node[obj] (C7) at (25,1) {$\mobj{\vct{1\\2\\3}}{\vct{-1\\0\\1}}$};
\node[obj] (C8) at (29,1) {};

\node[obj] at (-1,1) {$\cdots$};
\node[obj] at (3,1)  {$\cdots$};
\node[obj] at (7,1)  {$\cdots$};
\node[obj] at (11,1) {$\cdots$};
\node[obj] at (15,1) {$\cdots$};
\node[obj] at (19,1) {$\cdots$};
\node[obj] at (23,1) {$\cdots$};
\node[obj] at (27,1) {$\cdots$};

\node[obj] (D1) at (1,0) {$5[1]$};
\node[obj] (D2) at (5,0) {$\vct{2\\3}$};
\node[obj] (D3) at (9,0) {$\mobj{\vct{3\\4\\5}}{\vct{1\\2\\3}}$};
\node[obj] (D4) at (13,0) {$\vct{3\\4}[1]$};
\node[obj] (D5) at (17,0) {$1$};
\node[obj] (D6) at (21,0) {$\mobj{\vct{1\\2\\3}}{\vct{0\\1\\2}}$};
\node[obj] (D7) at (25,0) {$2[1]$};
\node[obj] (D8) at (29,0) {};

\node[obj] at (-1,0)  {$\cdots$};
\node[obj] at (3,0)  {$\cdots$};
\node[obj] at (7,0)  {$\cdots$};
\node[obj] at (11,0) {$\cdots$};
\node[obj] at (15,0) {$\cdots$};
\node[obj] at (19,0) {$\cdots$};
\node[obj] at (23,0) {$\cdots$};
\node[obj] at (27,0) {$\cdots$};

\node[obj] (L0) at (-1,-1) {};
\node[obj] (L1) at (3,-1) {$\textcolor{red}{\vct{4\\5\\6}[1]}$};
\node[obj] (L2) at (7,-1) {$\textcolor{red}{\vct{1\\2\\3}}$};
\node[obj] (L3) at (11,-1) {$\textcolor{red}{\vct{3\\4\\5}[1]}$};
\node[obj] (L4) at (23,-1) {$\textcolor{red}{\vct{-1\\0\\1}}$};
\node[obj] (L5) at (27,-1) {$\textcolor{red}{\vct{1\\2\\3}[1]}$};

\node[obj] at (1,-1)  {$\cdots$};
\node[obj] at (9,-1)  {$\cdots$};
\node[obj] at (25,-1) {$\cdots$};

\draw[arr, shorten <= 6mm] (B0) -- (A1);
\draw[arr] (A1) -- (B1);
\draw[arr] (B1) -- (A2);
\draw[arr] (A2) -- (B2);
\draw[arr] (B2) -- (A3);
\draw[arr] (A3) -- (B3);
\draw[arr] (B3) -- (A4);
\draw[arr] (A4) -- (B4);
\draw[arr] (B4) -- (A5);
\draw[arr] (A5) -- (B5);
\draw[arr] (B5) -- (A6);
\draw[arr] (A6) -- (B6);
\draw[arr] (B6) -- (A7);
\draw[arr] (A7) -- (B7);
\draw[arr, shorten >= 6mm] (B7) -- (A8);

\draw[arr, shorten <= 6mm] (B0) -- (C1);
\draw[arr] (C1) -- (B1);
\draw[arr] (B1) -- (C2);
\draw[arr] (C2) -- (B2);
\draw[arr] (B2) -- (C3);
\draw[arr] (C3) -- (B3);
\draw[arr] (B3) -- (C4);
\draw[arr] (C4) -- (B4);
\draw[arr] (B4) -- (C5);
\draw[arr] (C5) -- (B5);
\draw[arr] (B5) -- (C6);
\draw[arr] (C6) -- (B6);
\draw[arr] (B6) -- (C7);
\draw[arr] (C7) -- (B7);
\draw[arr, shorten >= 6mm] (B7) -- (C8);

\draw[arr, shorten <= 6mm] (B0) -- (D1);
\draw[arr] (D1) -- (B1);
\draw[arr] (B1) -- (D2);
\draw[arr] (D2) -- (B2);
\draw[arr] (B2) -- (D3);
\draw[arr] (D3) -- (B3);
\draw[arr] (B3) -- (D4);
\draw[arr] (D4) -- (B4);
\draw[arr] (B4) -- (D5);
\draw[arr] (D5) -- (B5);
\draw[arr] (B5) -- (D6);
\draw[arr] (D6) -- (B6);
\draw[arr] (B6) -- (D7);
\draw[arr] (D7) -- (B7);
\draw[arr, shorten >= 6mm] (B7) -- (D8);

\draw[arr] (A4) -- (U1);
\draw[arr] (U1) -- (A5);
\draw[arr] (A5) -- (U2);
\draw[arr] (U2) -- (A6);

\draw[arr, shorten <= 6mm] (L0) -- (C1);
\draw[arr] (C1) -- (L1);
\draw[arr] (L1) -- (C2);
\draw[arr] (D2) -- (L2);
\draw[arr] (L2) -- (D3);
\draw[arr] (D3) -- (L3);
\draw[arr] (L3) -- (D4);
\draw[arr] (C6) -- (L4);
\draw[arr] (L4) -- (C7);
\draw[arr] (C7) -- (L5);
\draw[arr, shorten >= 6mm] (L5) -- (C8);

\end{tikzpicture}
}
\caption{The Auslander--Reiten quiver of $D^{[-1,0]}\left(\mathrm{mod}\,\widehat{kA_2}\right)$}
\end{figure}

\newpage

\begin{figure}
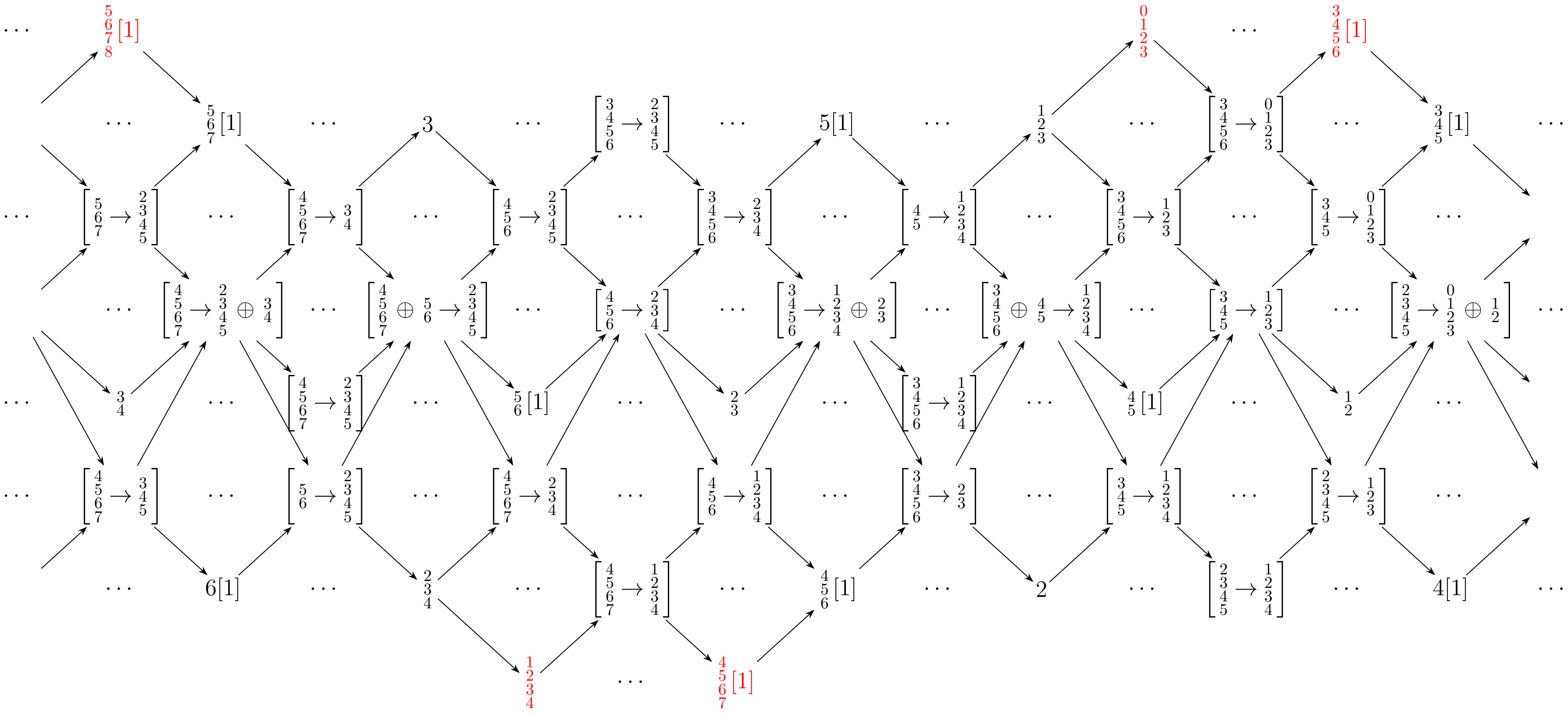

\centering
\scalebox{\quiverexamplescale}{%
\usebox{\quiverreferencebox}
}
\caption{The Auslander--Reiten quiver of $D^{[-1,0]}\left(\mathrm{mod}\,\widehat{k\vec{A}_3}\right)$}
\end{figure}

\end{landscape}
\restoregeometry

\section*{Acknowledgments}
The author thanks Professor Osamu Iyama for suggesting that $m$-extended stable categories might admit semiorthogonal decompositions, and Nao Mochizuki for discussions on $m$-extended module categories. This work was supported by JSPS KAKENHI Grant Number JP26K24496.


\begin{thebibliography}{99}
\bibitem[A1]{A1} H. Asashiba, \emph{The derived equivalence classification of representation-finite selfinjective algebras}, J. Algebra {\bf214} (1999), no. 1, 182--221.
\bibitem[A2]{A2} H. Asashiba, \emph{A generalization of Gabriel's Galois covering functors and derived equivalences}, J. Algebra {\bf 334} (2011), 109--149.
\bibitem[B]{B} A. Beligiannis, \emph{Relative homological algebra and purity in triangulated categories}, J. Algebra {\bf 227} (2000), no. 1, 268--361.
\bibitem[BG]{BG} K. Bongartz and P. Gabriel, \emph{Covering spaces in representation-theory}, Invent. Math. {\bf 65} (1982), no. 3, 331--378.
\bibitem[BL]{BL} R. Bautista and S. Liu, \emph{Covering theory for linear categories with application to derived categories}, J. Algebra {\bf 406} (2014), 173--225.
\bibitem[BS]{BS} P. Balmer and M. Schlichting, \emph{Idempotent completion of triangulated categories}, J. Algebra {\bf 236} (2001), no. 2, 819--834.
\bibitem[DI]{DI} E. Darpö and O. Iyama, \emph{$d$-representation-finite self-injective algebras}, Adv. Math. {\bf 362} (2020), Paper No. 106932.
\bibitem[G]{G} E. Gupta, \emph{On $d$-term silting objects, torsion classes, and cotorsion classes}, arXiv:2407.10562.
\bibitem[HM]{HM} R. Hafezi and E. Mahdavi, \emph{Covering theory, (mono)morphism categories and stable Auslander algebras}, arXiv:2011.08646.
\bibitem[HKR]{HKR} D. Happel, B. Keller and I. Reiten, \emph{Bounded derived categories and repetitive algebras}, J. Algebra {\bf 319} (2008), no. 4, 1611--1635.
\bibitem[HLN]{HLN} M. Herschend, Y. Liu and H. Nakaoka, \emph{$n$-exangulated categories (I): Definitions and fundamental properties}, J. Algebra {\bf 570} (2021), 531--586.
\bibitem[IKM]{IKM} O. Iyama, K. Kato and J. Miyachi, \emph{Derived categories of  $N$-complexes}, J. Lond. Math. Soc. (2) {\bf 96} (2017), no. 3, 687--716.
\bibitem[INP]{INP} O. Iyama, H. Nakaoka and Y. Palu, \emph{Auslander--Reiten theory in extriangulated categories}, Trans. Amer. Math. Soc. Ser. B {\bf 11} (2024), 248--305.
\bibitem[KKS]{KKS} J. Karmazyn, A. Kuznetsov and E. Shinder, \emph{Derived categories of singular surfaces}, J. Eur. Math. Soc. {\bf 24} (2022), 461--526.
\bibitem[K]{K} B. Keller, \emph{On differential graded categories}, International Congress of Mathematicians, Vol.~II, Eur. Math. Soc., Zürich, 2006, 151--190.
\bibitem[KLM]{KLM} D. Kussin, H. Lenzing and H. Meltzer, \emph{Triangle singularities, ADE-chains, and weighted projective lines}, Adv. Math. {\bf 237} (2013), 194--251.
\bibitem[MP]{MP} N. Mochizuki and M. Plogmann, \emph{On the Auslander--Reiten theory for extended hearts of proper connective dg algebras}, Bull. Lond. Math. Soc. {\bf 58} (2026), no. 7, Paper No. e70413.
\bibitem[MW]{MW} K. Miyamoto and Q. Wang, \emph{Representation-finite tensor product of simply connected algebras}, arXiv:2106.06423.
\bibitem[NP]{NP} H. Nakaoka and Y. Palu, \emph{Extriangulated categories, Hovey twin cotorsion pairs and model structures}, Cah. Topol. Géom. Différ. Catég. {\bf 60} (2019), no. 2, 117--193.
\bibitem[Ri]{R} C. Riedtmann, \emph{Representation-finite self-injective algebras of class $D_n$}, Compositio Math. {\bf49} (1983), no. 2, 231--282.
\bibitem[Ru]{Run} E. S. Rundsveen, \emph{A note on the $m$-extended module categories of Nakayama algebras}, arXiv:2601.14843v1.
\bibitem[Sh]{Sh} A. Shah, \emph{Auslander--Reiten theory in quasi-abelian and Krull--Schmidt categories}, J. Pure Appl. Algebra {\bf 224} (2020), no. 1, 98--124.
\bibitem[Sp]{Sp} N. Spaltenstein, \emph{Resolutions of unbounded complexes}, Compositio Math. {\bf 65} (1988), no. 2, 121--154.
\bibitem[Z]{Z} Y. Zhou, \emph{Tilting theory for extended module categories}, arXiv:2411.15473v1.
\bibitem[W1]{W1} W. Wheeler, \emph{The stable derived category}, J. Algebra {\bf 157} (1993), no. 2, 430--452.
\bibitem[W2]{W2} W. Wheeler, \emph{The triangulated structure of the stable derived category}, J. Algebra {\bf 165} (1994), no. 1, 23--40.
\bibitem[C1]{X1} X. Chen, \emph{Exact dg categories I: Foundations}, Adv. Math. {\bf 489} (2026), Paper No. 110809.
\bibitem[C2]{X2} X. Chen, \emph{Exact dg categories II: The embedding theorem}, J. Pure Appl. Algebra {\bf 230} (2026), no. 7, Paper No. 108298.
\end{thebibliography}
\end{document}